\documentclass[12pt,sort&compress]{elsarticle}
\usepackage{bm}
\usepackage{mathrsfs}
\usepackage{amsmath}
\usepackage{amsfonts}
\usepackage{amsthm}
\usepackage{color}
\usepackage{multirow}
\usepackage{booktabs}
\usepackage{arydshln}
\usepackage[export]{adjustbox}

\usepackage{caption}
\usepackage{subcaption}
\usepackage{tikz}
\usepackage{pgfplots}
\pgfplotsset{compat=1.18}
\definecolor{stvkcolor}{RGB}{36,85,164}
\definecolor{neocolor}{RGB}{195,54,67}
\definecolor{ogdencolor}{RGB}{34,134,90}

\usepackage{float}
\usepackage{url}
\usepackage{multicol}
\usepackage[top=1in,bottom=1in,left=1in,right=1in]{geometry}
\usepackage[pdfborder={0 0 0},colorlinks,allcolors=blue]{hyperref}
\usepackage{setspace}
\usepackage{enumitem}
\usepackage{lipsum}
\usepackage{gensymb}
\usepackage{newtxtext, newtxmath}

\usepackage{nth}

\usepackage{xfrac}

\theoremstyle{definition}

\graphicspath{{figures/}}

\allowdisplaybreaks

\def\thickness{H^\text{sh}_\text{th}}

\begin{document}
\begin{frontmatter}

\makeatletter
\Newlabel{cor}{1}
\makeatother

\title{A hyperelastic isogeometric formulation for prestrained cables: Application to chordae tendineae in heart valve dynamics}

\author[ut]{Keon Ho~Kim\corref{cor}}
\ead{kkeonho@utexas.edu}
\author[isu]{Monu Jaiswal}
\author[ut]{Michael~S.~Sacks}
\author[unibw]{Josef Kiendl}
\author[isu]{Ming-Chen~Hsu}

\cortext[cor]{Corresponding author}

\address[ut]{Oden Institute for Computational Engineering and Sciences, The University of Texas at Austin, \\ Austin, TX 78712, USA}
\address[isu]{Department of Mechanical Engineering, Iowa State University, Ames, IA 50011, USA}
\address[unibw]{Institute of Engineering Mechanics and Structural Analysis, University of the Bundeswehr Munich, \\ 85579 Neubiberg, Germany}

\begin{abstract}
The chordae tendineae of the atrioventricular heart valves are slender, tension-dominated structures that exhibit a strain-stiffening stress--stretch response and may be prestrained in vivo.
Isogeometric cable formulations provide a smooth, curvilinear centerline description well suited for such components.
However, they commonly treat the reference configuration as stress-free and adopt the St.~Venant--Kirchhoff (SVK) model, which cannot represent the full nonlinear, strain-stiffening behavior of the chordae.
In this work, we develop a hyperelastic isogeometric cable formulation in which the axial response follows from a general uniaxial strain-energy density.
The SVK, incompressible neo-Hookean, and Ogden models are expressed in a common energy, stress, and material-tangent framework, together with their tension-only forms for cables with negligible compressive resistance.
A multiplicative axial prestrain is introduced to distinguish the analysis reference configuration from the stress-free configuration, so that initial cable tension can be prescribed without modifying the reference centerline.
We verify the proposed formulation using three benchmark problems, for which the numerical results agree with the corresponding exact equilibrium solutions.
We then verify the prestrain method using static and dynamic benchmarks, in which the prestrained cable reproduces the response of an initially shorter stress-free cable stretched to the same current configuration.
Finally, we apply the Ogden cable model to a population-averaged mitral valve and simulate both closure and a full cardiac cycle with varying chordal prestrain, demonstrating its effect on leaflet coaptation and valve dynamics.

\end{abstract}


\end{frontmatter}

\newpage
\tableofcontents

\newpage
\section{Introduction}\label{s:intro}
Slender structural components, whose cross-sectional dimensions are small compared with their length, arise in a wide range of engineering and biological systems and may undergo large displacements and finite rotations. 
The chordae tendineae (CTs) of the atrioventricular heart valves are an important example.  These thin collagenous cords connect the valve leaflets to the papillary muscles and prevent leaflet prolapse during ventricular contraction, and their topology, attachment locations, and mechanical properties influence leaflet coaptation and the stress distribution throughout the valve apparatus~\cite{khalighi2017mitral,drach2018comprehensive,khalighi2019development}.  
Uniaxial tests further show that the CTs exhibit a highly nonlinear, strain-stiffening stress--stretch response under physiological loading~\cite{ritchie2006material, zuo2016characterization, ross2020mechanics}. 
Consequently, a computational valve model requires a chordal representation that accounts for both large deformation and nonlinear material behavior to reproduce physiological valve closure.
 
Resolving such structures with three-dimensional solid elements introduces a computational cost disproportionate to their principal mechanical function.  
Reduced-dimensional formulations instead describe thin structures by a surface or a centerline, which naturally leads to surface descriptions of the leaflets and centerline descriptions of the CTs in heart valve models.
Isogeometric analysis (IGA)~\cite{Hughes05a,CoHuBa09} is well suited to these formulations because its high-order continuity facilitates the evaluation of tangent and curvature measures, and it has enabled rotation-free formulations for shells, rods, beams, and cables~\cite{kiendl2009isogeometric, Kiendl15ez, Greco13co, bauer2016a, RAKNES2013127}.  
For cable structures, Raknes et al.~\cite{RAKNES2013127} developed an IGA cable formulation based on the St.~Venant--Kirchhoff (SVK) law, which is linear in the Green--Lagrange strain, with an optional bending contribution for static and dynamic analysis and coupling with shell structures.
IGA cable models have also been used to analyze ram-air and spacecraft parachutes~\cite{Takizawa2016RamAirParachute, Terahara2023SpacecraftParachutes}.
For the CTs, the formulation of Raknes et al.~\cite{RAKNES2013127} without its bending contribution was used in isogeometric atrioventricular valve models~\cite{kamensky2018a, JOHNSON2021113960}.
More broadly, cable or truss idealizations of the CTs are widely adopted in finite element valve models because they reproduce the primary load-transfer role of the chordae without resolving their three-dimensional collagen architecture~\cite{kunzelman1993finite, wang2013finite, lee2015effects, gaidulis2022patient}.

However, the SVK model prescribes a fixed polynomial dependence of the stress on the stretch and cannot represent the full nonlinear, strain-stiffening behavior measured for the CTs.
In addition, the reference centerline is typically treated as stress-free, whereas the CTs may be prestrained in vivo~\cite{pham2017finite, gaidulis2022patient, liu2023computational}.
This assumption is restrictive for in-vivo heart valve models, in which individual CTs cannot be fully resolved by clinical imaging~\cite{khalighi2019development, pham2017finite} and their centerlines are instead constructed from anatomical insertion and origin data within a loaded valve geometry.  
The constructed path determines neither the unloaded chordal length nor its initial tension, which must therefore be prescribed independently.  
Existing valve models typically introduce initial chordal tension by shortening the chordae or displacing their origins and iteratively adjusting the geometry until the simulated closure matches the imaged configuration~\cite{pham2017finite}, which alters the constructed configuration and requires repeated simulations.  
Alternatively, chordal prestrains have been calibrated iteratively, together with leaflet prestrains, until the simulated closure matched the imaged end-systolic geometry in patient-specific finite element models~\cite{liu2023computational}.

More generally, accounting for the stress present in a loaded geometry has been widely studied in patient-specific biomechanics, using inverse elastostatic and backward-displacement methods~\cite{govindjee1996computational, bols2013computational}, prestressing strategies~\cite{gee2009prestressing, gee2010computational, bazilevs2010computational, hsu2011blood}, and multiplicative prestrain decompositions~\cite{rodriguez1994stress, rausch2013effect, rausch2013mechanics}.
In arterial fluid--structure interaction, stress-free states have been estimated from loaded, image-derived geometries using element-based methods with finite element and non-uniform rational B-spline (NURBS) discretizations~\cite{Takizawa2014ArterialZeroStress, Takizawa2017AortaZeroStress} and an integration-point-based method with T-spline discretization~\cite{Sasaki2019AortaZeroStress}.
Despite these advances, these approaches have been developed primarily for continuum solids and membranes, and, to the best of our knowledge, their consistent incorporation into isogeometric cable formulations has received little attention.

In this work, we develop a hyperelastic IGA cable formulation in which the NURBS basis provides a smooth, curvilinear parameterization of the centerline, and focus on the nonlinear axial constitutive response and prestrain.
The SVK, incompressible neo-Hookean, and Ogden models are expressed in a common energy, stress, and material-tangent framework, together with their tension-only forms for components (e.g., the CTs) that have negligible load-carrying capacity in compression.
To account for the in-vivo state of such components, we further introduce a multiplicative axial prestrain that separates the constructed in-vivo configuration used for analysis from the stress-free configuration.  
The resulting stress and material tangent are referred to the analysis reference configuration, which allows the in-vivo chordal prestrain and initial tension to be prescribed without altering the constructed centerline or solving a separate prestressing problem.
In particular, for the axial response, the prestrained cable is mechanically equivalent to an initially shorter stress-free cable stretched to the same current configuration.
We assess the proposed formulation using static and dynamic benchmarks, which isolate its kinematic, constitutive, and prestrain components and are compared with analytical and exact equilibrium solutions.
The prestrain method is further verified against an explicitly modeled stress-free cable with a shorter natural length in both static and dynamic settings.  
Finally, we apply the tension-only Ogden cable model to the CTs of a population-averaged mitral valve (MV) and compare the closed configurations and the dynamic responses over a full cardiac cycle for a range of chordal prestrains.

This paper is organized as follows.  Sec.~\ref{s:cable} presents the hyperelastic isogeometric cable formulation, including the cable kinematics, hyperelastic constitutive models, prestrain method, variational formulation, discretization, and time integration.  Sec.~\ref{s:verification} evaluates the formulation through uniaxial-extension, V-cable, elastic-catenary, uniaxial-prestrain, and transverse-vibration benchmarks.  Sec.~\ref{s:valve-application} applies the proposed model to the CTs of a population-averaged MV.  Sec.~\ref{s:conclusions} concludes with final remarks and future directions.

\section{Hyperelastic isogeometric cable formulation}\label{s:cable}
We consider a displacement-based IGA cable formulation in which the cable is represented by its centerline curve and cross-sectional area.
The kinematic development through the strain measure follows the curvilinear description of the centerline~\cite{RAKNES2013127}.
The formulation includes the axial response derived from a hyperelastic strain-energy density, permits a prescribed finite axial prestrain, and neglects bending and torsion, consistent with the tension-dominated load transfer of the target applications.

\subsection{Cable kinematics}\label{s:cable-local-system}
The cable centerline is defined in a local curvilinear system and parameterized by the coordinate $\xi$.
The reference and current configurations of the centerline are denoted by $\mathring{\mathbf{x}}(\xi)$ and $\mathbf{x}(\xi)$, respectively, and the displacement is
\begin{equation}\label{eq:cable-displacement}
    \mathbf{d}\left(\mathring{\mathbf{x}}(\xi)\right)
    = \mathbf{x}(\xi)
    - \mathring{\mathbf{x}}(\xi)\text{ .}
\end{equation}
The covariant base vectors tangent to the centerline in the reference and current configurations are, respectively,
\begin{equation}\label{eq:cable-base-vectors}
    \mathring{\mathbf{g}}_1=\mathring{\mathbf{x}}_{\,,\,\xi}\text{ ,}
    \qquad
    \mathbf{g}_1=\mathbf{x}_{\,,\,\xi}\text{ ,}
\end{equation}
where the comma denotes differentiation.
The associated metric coefficients are $\mathring{g}_{11}=\mathring{\mathbf{g}}_1\cdot\mathring{\mathbf{g}}_1$ and $g_{11}=\mathbf{g}_1\cdot\mathbf{g}_1$, and the reference contravariant metric coefficient is $\mathring{g}^{11}=1/\mathring{g}_{11}$.
The index $1$ refers to the centerline coordinate $\xi$ throughout.

\subsection{Finite strain measures}\label{s:cable-strain-measure}
With bending and torsion neglected, the deformation of the cable is measured by the single Green--Lagrange strain component
\begin{equation}\label{eq:cable-fiber-strain}
    E_{11}
    =\frac{1}{2}\left(
    g_{11}-\mathring{g}_{11}
    \right)\text{ .}
\end{equation}
The associated axial stretch is
\begin{equation}\label{eq:cable-fiber-stretch}
    \lambda
    =\sqrt{g_{11}\mathring{g}^{11}}
    =\sqrt{1+2\mathring{g}^{11}E_{11}}\text{ .}
\end{equation}
Note that the admissible deformation must satisfy $\lambda>0$.

Let $\mathbf{w}$ denote a kinematically admissible structural test function, interpreted as a virtual displacement, that vanishes on the portion of the cable boundary where displacement is prescribed.
Then the corresponding strain variation is
\begin{equation}\label{eq:cable-fiber-strain-variation}
    \delta E_{11}
    =\mathbf{g}_1\cdot\mathbf{w}_{\,,\,\xi}\text{ .}
\end{equation}
Similarly, for a displacement increment $\Delta\mathbf{d}$, the strain increment and the linearized strain variation are, respectively,
\begin{align}
    \Delta E_{11}
    &=\mathbf{g}_1\cdot\Delta\mathbf{d}_{\,,\,\xi}\text{ ,}\\
    \Delta\delta E_{11}
    &=\mathbf{w}_{\,,\,\xi}\cdot\Delta\mathbf{d}_{\,,\,\xi}\text{ .}
\end{align}

\subsection{Hyperelastic constitutive response}\label{s:cable-constitutive-modeling}
The constitutive response is evaluated along the centerline using the stretch in Eq.~\eqref{eq:cable-fiber-stretch}.
The scalar framework admits either a directly specified one-dimensional strain-energy density or the uniaxial reduction of a three-dimensional energy.
For the incompressible neo-Hookean and Ogden models, the local traction-free uniaxial state has principal stretches
\begin{equation}\label{eq:cable-principal-stretches}
    \lambda_1=\lambda\text{ ,}
    \qquad
    \lambda_2=\lambda_3=\lambda^{-1/2}\text{ ,}
\end{equation}
which satisfy $\lambda_1\lambda_2\lambda_3=1$.
The traction-free transverse stretches in Eq.~\eqref{eq:cable-principal-stretches} constitute a local constitutive reduction and do not introduce transverse degrees of freedom or alter the centerline kinematics.
Substitution into a three-dimensional strain-energy density $\psi_\mathrm{3D}$ gives
\begin{equation}\label{eq:cable-reduced-energy}
    \psi\left(\lambda\right)
    =\psi_\mathrm{3D}\left(
    \lambda,
    \lambda^{-1/2},
    \lambda^{-1/2}
    \right)\text{ .}
\end{equation}
The nominal stress $P$ (i.e., the axial first Piola--Kirchhoff stress), the second Piola--Kirchhoff stress $S^{11}$ conjugate to $E_{11}$, and the material tangent $\mathbb{C}^{1111}$ are
\begin{align}
    P
    &=\frac{\partial\psi}{\partial\lambda}\text{ ,}
    \label{eq:cable-nominal-stress}\\
    S^{11}
    &=\frac{\partial\psi}{\partial E_{11}}
    =\mathring{g}^{11}\frac{P}{\lambda}\text{ ,}
    \label{eq:cable-second-piola}\\
    \mathbb{C}^{1111}
    &=\frac{\partial S^{11}}{\partial E_{11}}
    =\left(\mathring{g}^{11}\right)^2
    \frac{\lambda\,\partial P/\partial\lambda-P}
    {\lambda^3}\text{ .}
    \label{eq:cable-material-tangent}
\end{align}
The SVK relation gives
\begin{align}\label{eq:cable-stvk-model}
    \psi_{\mathrm{svk}}
    &=\frac{1}{2}E\left(\mathring{g}^{11}E_{11}\right)^2\text{ ,}\\
    S^{11}_{\mathrm{svk}}&=E\left(\mathring{g}^{11}\right)^2E_{11}\text{ ,}\\
    \mathbb{C}^{1111}_{\mathrm{svk}}&=E\left(\mathring{g}^{11}\right)^2\text{ ,}
\end{align}
where $E$ is Young's modulus. For an incompressible neo-Hookean material with shear modulus $\mu_\mathrm{nh}$,
\begin{align}
    \psi_\mathrm{nh}
    &=\frac{\mu_\mathrm{nh}}{2}\left(
    \lambda^2
    +2\lambda^{-1}-3
    \right)\text{ ,}
    \label{eq:cable-neo-hookean-energy}\\
    S^{11}_\mathrm{nh}
    &=\mu_\mathrm{nh}\,\mathring{g}^{11}\left(
    1-\lambda^{-3}
    \right)\text{ ,}
    \label{eq:cable-neo-hookean-stress}\\
    \mathbb{C}^{1111}_\mathrm{nh}
    &=3\mu_\mathrm{nh}\left(\mathring{g}^{11}\right)^2\lambda^{-5}\text{ .}
    \label{eq:cable-neo-hookean-tangent}
\end{align}
For the Ogden model with shear modulus $\mu_\mathrm{og}$ and material parameter $\alpha$, obtained from the same incompressible uniaxial reduction~\cite{holzapfel_nonlinear_2000},
\begin{align}
    \psi_\mathrm{og}
    &=\frac{2\mu_\mathrm{og}}{\alpha^2}
    \left(
    \lambda^{\alpha}
    +2\lambda^{-\alpha/2}-3
    \right)\text{ ,}
    \label{eq:cable-ogden-energy}\\
    S^{11}_\mathrm{og}
    &=\frac{2\mu_\mathrm{og}}{\alpha}
    \mathring{g}^{11}\left(
    \lambda^{\alpha-2}
    -\lambda^{-\alpha/2-2}
    \right)\text{ ,}
    \label{eq:cable-ogden-stress}\\
    \mathbb{C}^{1111}_\mathrm{og}
    &=\frac{2\mu_\mathrm{og}}{\alpha}
    \left(\mathring{g}^{11}\right)^2\left(
    (\alpha-2)\lambda^{\alpha-4}
    +\left(\frac{\alpha}{2}+2\right)
    \lambda^{-\alpha/2-4}
    \right)\text{ .}
    \label{eq:cable-ogden-tangent}
\end{align}
Choosing $\alpha=2$ and $\mu_\mathrm{og}=\mu_\mathrm{nh}$ recovers the neo-Hookean model.

Slender cables have limited capacity to transmit axial compression because they can buckle.
In the present membrane-only formulation, if a straight cable is allowed to carry compression, the compressive axial force gives a negative geometric contribution to the transverse tangent stiffness.
In the absence of bending stiffness, a small transverse perturbation can grow, and the straight configuration can become unstable.
Furthermore, in heart valve simulations, compressive forces in the CTs could also artificially resist leaflet opening during diastole. 
Therefore, to represent cables with negligible compressive resistance, we use the tension-only form of each constitutive model, which restricts the response to the tensile branch as follows:
\begin{align}
    \psi_+
    \left(\lambda\right)
    &=
    \begin{cases}
        0, & \lambda\leq 1\text{ ,}\\
        \psi
        \left(\lambda\right),
        & \lambda>1\text{ ,}
    \end{cases}
    \label{eq:cable-tension-only-energy}\\
    \left(P_+,
    S^{11}_+,
    \mathbb{C}^{1111}_+\right)
    &=
    \begin{cases}
        (0,0,0), & \lambda\leq 1\text{ ,}\\
        \left(P, S^{11}, \mathbb{C}^{1111}\right),
        & \lambda>1\text{ .}
    \end{cases}
    \label{eq:cable-tension-only-response}
\end{align}
The zero tangent at the transition is the active-set convention used in the present implementation.
When prestrain is prescribed, the same restriction is applied using the effective stretch $\lambda_\mathrm{eff}$ defined in Sec.~\ref{s:cable-prestrain}.

\subsection{Prestrain}\label{s:cable-prestrain}
The analysis reference configuration of a cable does not necessarily coincide with its natural, stress-free configuration.
A cable might carry an initial stress even when its geometric deformation relative to the reference configuration is zero.
To represent such a state, we introduce a prescribed axial prestrain stretch $\lambda_\mathrm{pre}$ that maps the stress-free configuration to the reference configuration.
The subsequent deformation from the reference configuration to the current configuration is composed multiplicatively with the prescribed prestrain, which allows the natural cable length and initial tension to be specified independently of the reference centerline geometry.
This construction enables us to model cables in a prestretched configuration, such as the CTs for an in-vivo heart valve geometry.

Since the cable kinematics retain only the axial stretch, the prescribed prestrain reduces to the scalar $\lambda_\mathrm{pre}$, and the effective stretch measured from the stress-free configuration is the multiplicative composition
\begin{equation}\label{eq:cable-effective-stretch}
    \lambda_\mathrm{eff}
    =\lambda_\mathrm{pre}\lambda\text{ .}
\end{equation}
Here, $\lambda_\mathrm{pre}>1$ means that the cable in the reference configuration is longer than its natural length and carries tensile prestrain.
We assume that the cable material is incompressible, such that the transverse stretches follow from the axial stretch as in Eq.~\eqref{eq:cable-principal-stretches}, and the cross-sectional area in the reference configuration is smaller than its natural, stress-free value.
Denoting the reference and natural areas by $A_0$ and $A_\mathrm{nat}$, respectively, the incompressibility condition gives
\begin{equation}\label{eq:cable-prestrain-area}
    A_0
    =\frac{A_\mathrm{nat}}
    {\lambda_\mathrm{pre}}\text{ ,}
\end{equation}
and the current cross-sectional area is
\begin{equation}\label{eq:cable-current-area}
    A
    =\frac{A_\mathrm{nat}}
    {\lambda_\mathrm{eff}}\text{ .}
\end{equation}
For a circular cross-section, the corresponding reference radius is $r_0=r_\mathrm{nat}/\sqrt{\lambda_\mathrm{pre}}$.
For the incompressible neo-Hookean and Ogden models, Eqs.~\eqref{eq:cable-prestrain-area} and \eqref{eq:cable-current-area} follow from the material response; for the SVK model, whose one-dimensional energy implies no transverse contraction, they constitute an additional geometric assumption.
The Green--Lagrange strain measured from the stress-free configuration is
\begin{equation}\label{eq:cable-effective-green-strain}
    E_\mathrm{eff}
    =\frac{1}{2}\left(
    \left(\lambda_\mathrm{eff}\right)^2-1
    \right)
    =\left(\lambda_\mathrm{pre}\right)^2
    \mathring{g}^{11}E_{11}
    +\frac{1}{2}\left(
    \left(\lambda_\mathrm{pre}\right)^2-1
    \right)\text{ .}
\end{equation}
Thus, the material models in Eqs.~\eqref{eq:cable-stvk-model}--\eqref{eq:cable-ogden-tangent} are evaluated at $\lambda_\mathrm{eff}$ rather than $\lambda$.
For the tension-only form in Eqs.~\eqref{eq:cable-tension-only-energy} and \eqref{eq:cable-tension-only-response}, the tensile branch is likewise selected using $\lambda_\mathrm{eff}$ rather than $\lambda$.

Since $\lambda_\mathrm{pre}$ is prescribed and independent of the current deformation,
\begin{align}\label{eq:cable-effective-strain-variations}
    \delta E_\mathrm{eff}
    & =\left(\lambda_\mathrm{pre}\right)^2
    \mathring{g}^{11}\,\delta E_{11}\text{ ,}\\
    \Delta E_\mathrm{eff}
    & =\left(\lambda_\mathrm{pre}\right)^2
    \mathring{g}^{11}\,\Delta E_{11}\text{ .}
\end{align}
The stress and material tangent conjugate to the strain measured from the reference configuration are therefore
\begin{align}
    S^{11}_\mathrm{pre}
    &=\frac{\partial\psi
    \left(\lambda_\mathrm{eff}\right)}
    {\partial E_{11}}
    =\left(\lambda_\mathrm{pre}\right)^2
    S^{11}\left(\lambda_\mathrm{eff}\right)
    =\mathring{g}^{11}
    \frac{\lambda_\mathrm{pre}}{\lambda}
    P\left(\lambda_\mathrm{eff}\right)\text{ ,}
    \label{eq:cable-prestrain-stress}\\
    \mathbb{C}^{1111}_\mathrm{pre}
    &=\frac{\partial S^{11}_\mathrm{pre}}
    {\partial E_{11}}
    =\left(\lambda_\mathrm{pre}\right)^4
    \mathbb{C}^{1111}\left(\lambda_\mathrm{eff}\right)\text{ ,}
    \label{eq:cable-prestrain-tangent}
\end{align}
where $S^{11}(\lambda_\mathrm{eff})$ and $\mathbb{C}^{1111}(\lambda_\mathrm{eff})$ denote Eqs.~\eqref{eq:cable-second-piola} and \eqref{eq:cable-material-tangent} with $\lambda$ replaced by $\lambda_\mathrm{eff}$.
The corresponding nominal stress referred to the reference configuration is
\begin{equation}\label{eq:cable-prestrain-nominal-stress}
    P_\mathrm{pre}
    =\frac{\partial\psi
    \left(\lambda_\mathrm{eff}\right)}
    {\partial\lambda}
    =\lambda_\mathrm{pre}
    P\left(\lambda_\mathrm{eff}\right)\text{ .}
\end{equation}
Note that $\lambda_\mathrm{pre}=1$ recovers the stress-free-reference formulation.

The prescribed stretch is assigned either uniformly to each cable or as a spatially varying field along the centerline.
In the reference configuration, the geometric stretch is $\lambda=1$.
However, the cable carries an initial stress since its effective stretch differs from unity $(\lambda_\mathrm{eff} = \lambda_\mathrm{pre} \neq 1)$.
The corresponding initial axial force is
\begin{equation}\label{eq:cable-initial-force-from-prestrain}
    T_0
    =A_0P_\mathrm{pre}(1)
    =A_\mathrm{nat}
    P
    \left(\lambda_\mathrm{pre}\right)\text{ ,}
\end{equation}
which directly relates the prescribed prestrain to the resulting initial axial force.

Because the strain is uniform over the cross-section, the second Piola--Kirchhoff axial stress resultant used in the total-Lagrangian virtual work is
\begin{equation}\label{eq:cable-stress-resultants}
    N=A_0 S^{11}_\mathrm{pre}\text{ .}
\end{equation}
Since $S^{11}_\mathrm{pre}$ is evaluated from the effective stretch $\lambda_\mathrm{eff}$, the resultant depends on the axial strain $E_{11}$ and the prescribed prestrain.

\subsection{Variational formulation}\label{s:cable-weak-form}
The variational form of the cable problem is
\begin{align}\label{eq:b2-cable}
\nonumber B\left(\mathbf{w},\mathbf{d}\right)
-F\left(\mathbf{w}\right)
=&\int_{\mathcal{L}_0} \mathbf{w}\cdot\rho \, A_0 \left.\frac{\partial^2\mathbf{d}}{\partial t^2}\right|_{\mathring{\mathbf{x}}} \,\mathrm{d}\mathcal{L}
+\int_{\mathcal{L}_0} \mathbf{w}\cdot c \, \rho \, A_0 \, \frac{\partial\mathbf{d}}{\partial t} \,\mathrm{d}\mathcal{L} \\
&-\int_{\mathcal{L}_0} \mathbf{w}\cdot\rho \, A_0 \, \mathbf{f} \,\mathrm{d}\mathcal{L}
-\int_{\mathcal{L}} \mathbf{w}\cdot\mathbf{h} \,\mathrm{d}\mathcal{L}
+\delta W_{\mathrm{int}}=0\text{ ,}
\end{align}
in which the internal virtual work is
\begin{align}\label{eq:cable-internal-virtual-work}
    \delta W_{\mathrm{int}}
    =\int_{\mathcal{L}_0} \delta E_{11}\,S^{11}_\mathrm{pre}\,A_0 \,\mathrm{d}\mathcal{L}
    =\int_{\mathcal{L}_0} \delta E_{11}\, N \,\mathrm{d}\mathcal{L}\text{ ,}
\end{align}
where $\mathcal{L}_0$ and $\mathcal{L}$ are the cable centerlines in reference and current configurations, respectively, $\rho$ is the reference mass density, $c$ is a mass-proportional damping coefficient, $\mathbf{f}$ is a body force, and $\mathbf{h}$ is a prescribed traction.
Here, $N$ is a material stress resultant conjugate to the Green--Lagrange strain rather than the current tensile force.
The physical axial force in the cable is
\begin{equation}\label{eq:cable-current-axial-force}
    T
    =\lambda\,\mathring{g}_{11}N
    =A_0P_\mathrm{pre}
    =A_\mathrm{nat}
    P\left(\lambda_\mathrm{eff}\right)\text{ .}
\end{equation}
The consistent linearization of the internal virtual work in the direction $\Delta\mathbf{d}$ is
\begin{equation}\label{eq:cable-consistent-linearization}
    D_{\mathbf{d}}\left(\delta W_{\mathrm{int}}\right)
    \left[\Delta\mathbf{d}\right]
    =\int_{\mathcal{L}_0}
    \left(
    \delta E_{11}\,\mathbb{C}^{1111}_\mathrm{pre}\,
    \Delta E_{11}
    +S^{11}_\mathrm{pre}\,\Delta\delta E_{11}
    \right)A_0\,\mathrm{d}\mathcal{L}\text{ .}
\end{equation}
The first term in Eq.~\eqref{eq:cable-consistent-linearization} is the material contribution and the second term is the geometric contribution.
For the underlying hyperelastic laws, the infinitesimal tensile modulus obtained in the limit $\lambda\rightarrow1^+$ is $E$ for the SVK model, $3\mu_\mathrm{nh}$ for the neo-Hookean model, and $3\mu_\mathrm{og}$ for the Ogden model.
At $\lambda=1$, the tension-only form assigns a zero tangent according to the active-set convention in Eq.~\eqref{eq:cable-tension-only-response}.
For a prestrained reference configuration with $\lambda=1$ and $\lambda_\mathrm{pre}>1$, the tensile branch is active, and the corresponding material tangent is $(\lambda_\mathrm{pre})^4\mathbb{C}^{1111}(\lambda_\mathrm{pre})$.

\subsection{Isogeometric discretization}\label{s:cable-discretization}
\begin{figure}[!t] \centering
    \begin{subfigure}[b]{0.485\textwidth} \centering
        \includegraphics[width = \linewidth]{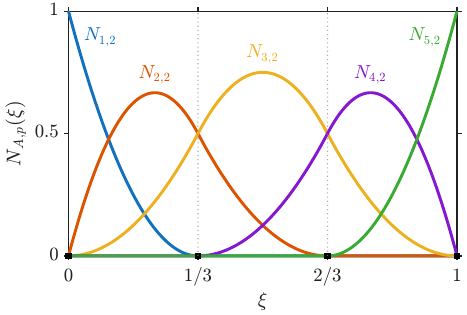}
        \caption{}
        \label{fig:basis-bspline}
    \end{subfigure}
    \hfill
    \begin{subfigure}[b]{0.485\textwidth}\centering
        \includegraphics[width =\linewidth]{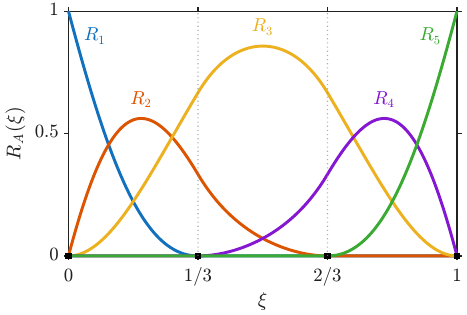}
        \caption{}
        \label{fig:basis-nurbs}
    \end{subfigure}
    \caption{ Quadratic (a) B-spline and (b) NURBS basis functions for knot vector $\Xi = \{0, 0, 0, 1/3, 2/3, 1, 1, 1\}$. The NURBS basis functions are obtained with $w_3 = 2$ and 1 for the others.}
    \label{fig:basis}
\end{figure}

In this study, the cable centerline geometry is represented by NURBS, which describe the constructed centerline exactly. 
Therefore, we employ IGA~\cite{Hughes05a,CoHuBa09}, which uses the same NURBS basis functions as the geometry, to discretize the variational problem~\eqref{eq:b2-cable}.
NURBS are also used in isogeometric Kirchhoff--Love shells~\cite{kiendl2009isogeometric,Kiendl15ez}, which facilitates the coupling of the chordae with the valve leaflets. 
Given a knot vector $\Xi = \{ \xi_1, \xi_2, \ldots, \xi_{n+p+1} \}$, a non-decreasing set of parametric coordinates, the B-spline basis functions are defined by the Cox--de~Boor formula~\cite{Cox71,deboor1972calculating}, for degree $p=0$,
\begin{align}
    N_{A,0}(\xi) = 
    \begin{cases}
    1, & \xi_A \le \xi < \xi_{A+1}\text{ ,} \\
    0, & \text{otherwise}\text{ ,}
  \end{cases}
\end{align}
and, for degree $p\geq 1$,
\begin{align}
    N_{A,p}(\xi) = \frac{\xi - \xi_A}{\xi_{A+p} - \xi_A}\, N_{A,p-1}(\xi)
  + \frac{\xi_{A+p+1} - \xi}{\xi_{A+p+1} - \xi_{A+1}}\, N_{A+1,p-1}(\xi)\text{ ,}
  \label{eq:bspline}
\end{align}
with the convention $0/0 = 0$. The NURBS basis functions are defined as
\begin{equation}\label{eq:cable-nurbs-basis}
    R_A(\xi)
    =\frac{N_{A,p}(\xi)w_A}
    {\displaystyle\sum_B N_{B,p}(\xi)w_B}\text{ ,}
\end{equation}
where $w_A$ is the corresponding weight, and $A=1,\ldots,n$ indexes the control points. NURBS basis functions of degree $p\geq2$ with appropriate internal-knot multiplicities provide a continuous tangent across element boundaries. Figure~\ref{fig:basis} illustrates examples of quadratic B-spline and NURBS basis functions.
The reference centerline, displacement, incremental displacement, and test function are approximated with the same basis, respectively,
\begin{align}
    \mathring{\mathbf{x}}^{h} &=\sum_A R_A\mathring{\mathbf{x}}_A\text{ ,}\quad\,\,\,\,\,
    \mathbf{d}^h =\sum_A R_A\mathbf{d}_A\text{ ,}\\
    \Delta\mathbf{d}^h &=\sum_A R_A\Delta\mathbf{d}_A\text{ ,}\quad
    \mathbf{w}^h=\sum_A R_A\mathbf{w}_A\text{ ,}
\end{align}
and the discrete current centerline follows from Eq.~\eqref{eq:cable-displacement} as $\mathbf{x}^h=\mathring{\mathbf{x}}^h+\mathbf{d}^h$.

\subsection{Time integration}\label{s:cable-time-integration}
For dynamic problems, we integrate the semidiscrete cable equations in time using the generalized-$\alpha$ method~\cite{Hul93}.
Let $\mathbf{d}_n^h$, $\dot{\mathbf{d}}_n^h$, and $\ddot{\mathbf{d}}_n^h$ denote the discrete displacement, velocity, and acceleration at time $t_n$, respectively.
The intermediate states used to evaluate the semidiscrete residual are
\begin{align}
    \mathbf{d}_{n+\alpha_f}^h
    &=(1-\alpha_f)\mathbf{d}_n^h
    +\alpha_f\mathbf{d}_{n+1}^h\text{ ,}
    \label{eq:cable-generalized-alpha-displacement}\\
    \dot{\mathbf{d}}_{n+\alpha_f}^h
    &=(1-\alpha_f)\dot{\mathbf{d}}_n^h
    +\alpha_f\dot{\mathbf{d}}_{n+1}^h\text{ ,}
    \label{eq:cable-generalized-alpha-velocity}\\
    \ddot{\mathbf{d}}_{n+\alpha_m}^h
    &=(1-\alpha_m)\ddot{\mathbf{d}}_n^h
    +\alpha_m\ddot{\mathbf{d}}_{n+1}^h\text{ .}
    \label{eq:cable-generalized-alpha-acceleration}
\end{align}
Accordingly, the inertial contribution in Eq.~\eqref{eq:b2-cable} is evaluated using $\ddot{\mathbf{d}}_{n+\alpha_m}^h$, while the internal, damping, and external-force contributions are evaluated using the corresponding quantities at $n+\alpha_f$.
The displacement and velocity at $t_{n+1}$ are related to the acceleration through the Newmark update formulas
\begin{align}
    \mathbf{d}_{n+1}^h
    &=\mathbf{d}_n^h
    +\Delta t\,\dot{\mathbf{d}}_n^h
    +\Delta t^2\left(
    \left(\frac{1}{2}-\beta\right)
    \ddot{\mathbf{d}}_n^h
    +\beta\ddot{\mathbf{d}}_{n+1}^h
    \right)\text{ ,}
    \label{eq:cable-newmark-displacement}\\
    \dot{\mathbf{d}}_{n+1}^h
    &=\dot{\mathbf{d}}_n^h
    +\Delta t\left(
    (1-\gamma)\ddot{\mathbf{d}}_n^h
    +\gamma\ddot{\mathbf{d}}_{n+1}^h
    \right)\text{ .}
    \label{eq:cable-newmark-velocity}
\end{align}
The algorithmic parameters are determined from the prescribed spectral radius at infinite frequency, $\rho_\infty\in[0,1]$, as
\begin{align}\label{eq:cable-generalized-alpha-parameters}
    \alpha_m &=\frac{2-\rho_\infty}{1+\rho_\infty}\text{ ,}\\
    \alpha_f &=\frac{1}{1+\rho_\infty}\text{ ,}\\
    \gamma &=\frac{1}{2}+\alpha_m-\alpha_f\text{ ,}\\
    \beta &=\frac{1}{4}\left(1+\alpha_m-\alpha_f\right)^2\text{ .}
\end{align}
At each time step, we solve for $\ddot{\mathbf{d}}_{n+1}^h$ using Newton iterations.
For an acceleration correction $\Delta\ddot{\mathbf{d}}_{n+1}^h$, Eqs.~\eqref{eq:cable-generalized-alpha-displacement}--\eqref{eq:cable-newmark-velocity} give
\begin{align}
    \Delta\mathbf{d}_{n+\alpha_f}^h
    &=\alpha_f\beta\Delta t^2
    \Delta\ddot{\mathbf{d}}_{n+1}^h\text{ ,}\\
    \Delta\dot{\mathbf{d}}_{n+\alpha_f}^h
    &=\alpha_f\gamma\Delta t
    \Delta\ddot{\mathbf{d}}_{n+1}^h\text{ ,}\\
    \Delta\ddot{\mathbf{d}}_{n+\alpha_m}^h
    &=\alpha_m
    \Delta\ddot{\mathbf{d}}_{n+1}^h\text{ .}
    \label{eq:cable-generalized-alpha-increments}
\end{align}
The resulting effective tangent matrix is
\begin{equation}\label{eq:cable-generalized-alpha-tangent}
    \mathbf{K}_\mathrm{eff}^h
    =\alpha_m\mathbf{M}^h
    +\alpha_f\gamma\Delta t\,\mathbf{C}^h
    +\alpha_f\beta\Delta t^2\mathbf{K}_\mathrm{t}^h\text{ ,}
\end{equation}
where $\mathbf{M}^h$ and $\mathbf{C}^h$ are the discrete mass and damping matrices, respectively, and $\mathbf{K}_\mathrm{t}^h$ is assembled using the consistent linearization in Eq.~\eqref{eq:cable-consistent-linearization}.
The parameter $\rho_\infty$ controls the numerical dissipation of the high-frequency response.
Note that $\rho_\infty=1$ gives $\alpha_m=\alpha_f=\gamma=1/2$ and $\beta=1/4$, corresponding to no high-frequency numerical damping.

\section{Verification benchmarks}\label{s:verification}
In this section, we verify the proposed hyperelastic IGA cable formulation.
The benchmark problems assess the finite-deformation axial, constitutive, and prestrain responses relevant to CT applications, in which chordal load transfer is modeled as tension-dominated.

\subsection{Uniaxial extension}\label{s:uniaxial_extension}
We consider a straight cable with reference length $L_0=1\,\mathrm{m}$ and radius $r_0=0.01\,\mathrm{m}$.  
One end is fixed, an axial force is applied at the other end, and transverse motion is constrained.  
The SVK, neo-Hookean, and Ogden models are assigned the same infinitesimal tensile modulus, $E=1\,\mathrm{MPa}$, with $\alpha=4$ for the Ogden model.  
For each material, the uniform-extension solution is defined as
\begin{equation}\label{eq:uniaxial-extension-exact}
    \frac{T}{E A_0}=\frac{P(\lambda)}{E}\text{ ,}
\end{equation}
where $T$ is the applied axial force and $P(\lambda)$ is the nominal stress of the selected constitutive model.
For the spatial discretization, we use a single cubic NURBS element.

\begin{figure}[!t]
    \centering
        \begin{tikzpicture}
            \begin{axis}[
            width=0.48\linewidth,
            height=0.3936\linewidth,
            axis line style={black!70},
            tick style={black!70},
            tick label style={font=\small},
            label style={font=\small},
            grid=major,
            grid style={black!10},
            legend style={font=\footnotesize, draw=none, fill=none,
                at={(1.02,0.02)}, anchor=south east,
                legend columns=1, cells={anchor=west}, row sep=-1pt},
            xmin=1, xmax=1.85,
            ymin=0, ymax=0.52,
            xlabel={Stretch},
            ylabel={Normalized axial force},
            ]
            \addlegendimage{stvkcolor, very thick, solid}
            \addlegendentry{Exact SVK}
            \addlegendimage{only marks, mark=o, mark size=1.8pt,
                stvkcolor, very thick}
            \addlegendentry{IGA SVK}
            \addlegendimage{neocolor, very thick, dashed}
            \addlegendentry{Exact neo-Hookean}
            \addlegendimage{only marks, mark=square, mark size=1.6pt,
                neocolor, very thick}
            \addlegendentry{IGA neo-Hookean}
            \addlegendimage{ogdencolor, very thick, dotted}
            \addlegendentry{Exact Ogden}
            \addlegendimage{only marks, mark=triangle, mark size=2.2pt,
                ogdencolor, very thick}
            \addlegendentry{IGA Ogden}
\addplot[stvkcolor, very thick]
                coordinates {
                    (1,0) (1.00985387337,0.01) (1.01943004249,0.02) (1.02874841324,0.03) (1.03782665411,0.04)
                    (1.0466805318,0.05) (1.0553241847,0.06) (1.063770348,0.07) (1.07203054031,0.08) (1.08011521966,0.09)
                    (1.08803391469,0.1) (1.09579533573,0.11) (1.10340746944,0.12) (1.11087765986,0.13) (1.1182126781,0.14)
                    (1.12541878276,0.15) (1.13250177228,0.16) (1.13946703073,0.17) (1.14631956785,0.18) (1.15306405431,0.19)
                    (1.15970485276,0.2) (1.16624604544,0.21) (1.17269145854,0.22) (1.17904468405,0.23) (1.18530909921,0.24)
                    (1.19148788395,0.25) (1.19758403655,0.26) (1.20360038773,0.27) (1.20953961345,0.28) (1.21540424633,0.29)
                    (1.22119668618,0.3) (1.22691920944,0.31) (1.23257397783,0.32) (1.23816304623,0.33) (1.24368836987,0.34)
                    (1.24915181092,0.35) (1.25455514453,0.36) (1.25990006438,0.37) (1.26518818778,0.38) (1.27042106037,0.39)
                    (1.27560016045,0.4) (1.280726903,0.41) (1.28580264335,0.42) (1.29082868067,0.43) (1.29580626111,0.44)
                    (1.30073658075,0.45) (1.30562078838,0.46) (1.31045998803,0.47) (1.31525524139,0.48) (1.32000756997,0.49)
                    (1.32471795724,0.5)
                };
            \addplot[only marks, mark=o, mark size=1.8pt, stvkcolor, very thick]
                coordinates {
                    (1,0) (1.04668053,0.05) (1.08803391,0.1) (1.12541878,0.15) (1.15970485,0.2)
                    (1.19148788,0.25) (1.22119669,0.3) (1.24915181,0.35) (1.27560016,0.4) (1.30073658,0.45)
                    (1.32471796,0.5)
                };
            \addplot[neocolor, very thick, dashed]
                coordinates {
                    (1,0) (1.0101006666,0.01) (1.02040533115,0.02) (1.03091798323,0.03) (1.04164259522,0.04)
                    (1.0525831129,0.05) (1.06374344553,0.06) (1.07512745546,0.07) (1.08673894717,0.08) (1.09858165593,0.09)
                    (1.11065923602,0.1) (1.12297524861,0.11) (1.13553314935,0.12) (1.14833627572,0.13) (1.16138783422,0.14)
                    (1.17469088753,0.15) (1.18824834164,0.16) (1.20206293318,0.17) (1.21613721687,0.18) (1.2304735534,0.19)
                    (1.24507409766,0.2) (1.25994078765,0.21) (1.27507533389,0.22) (1.29047920975,0.23) (1.30615364256,0.24)
                    (1.3220996058,0.25) (1.33831781227,0.26) (1.35480870846,0.27) (1.37157247019,0.28) (1.38860899949,0.29)
                    (1.40591792285,0.3) (1.42349859082,0.31) (1.44135007906,0.32) (1.45947119069,0.33) (1.47786046011,0.34)
                    (1.49651615808,0.35) (1.51543629819,0.36) (1.53461864442,0.37) (1.55406072004,0.38) (1.57375981741,0.39)
                    (1.59371300885,0.4) (1.61391715833,0.41) (1.63436893393,0.42) (1.65506482093,0.43) (1.67600113535,0.44)
                    (1.69717403795,0.45) (1.71857954846,0.46) (1.74021355992,0.47) (1.76207185313,0.48) (1.78415011093,0.49)
                    (1.80644393236,0.5)
                };
            \addplot[only marks, mark=square, mark size=1.6pt, neocolor, very thick]
                coordinates {
                    (1,0) (1.05258311,0.05) (1.11065924,0.1) (1.17469089,0.15) (1.2450741,0.2)
                    (1.32209961,0.25) (1.40591792,0.3) (1.49651616,0.35) (1.59371301,0.4) (1.69717404,0.45)
                    (1.80644393,0.5)
                };
            \addplot[ogdencolor, very thick, dotted]
                coordinates {
                    (1,0) (1.01004865262,0.01) (1.02018911747,0.02) (1.03041295277,0.03) (1.04071150306,0.04)
                    (1.0510759706,0.05) (1.06149748703,0.06) (1.07196718377,0.07) (1.08247625976,0.08) (1.09301604511,0.09)
                    (1.10357805972,0.1) (1.11415406594,0.11) (1.12473611469,0.12) (1.13531658461,0.13) (1.14588821428,0.14)
                    (1.15644412728,0.15) (1.16697785066,0.16) (1.177483327,0.17) (1.1879549206,0.18) (1.19838741851,0.19)
                    (1.20877602683,0.2) (1.21911636309,0.21) (1.22940444521,0.22) (1.23963667785,0.23) (1.24980983647,0.24)
                    (1.25992104989,0.25) (1.26996778164,0.26) (1.27994781061,0.27) (1.28985921132,0.28) (1.29970033423,0.29)
                    (1.30946978615,0.3) (1.31916641111,0.31) (1.32878927188,0.32) (1.33833763206,0.33) (1.34781093915,0.34)
                    (1.3572088083,0.35) (1.36653100712,0.36) (1.37577744135,0.37) (1.38494814143,0.38) (1.39404325005,0.39)
                    (1.40306301053,0.4) (1.41200775613,0.41) (1.42087790014,0.42) (1.42967392678,0.43) (1.43839638285,0.44)
                    (1.44704587007,0.45) (1.45562303811,0.46) (1.46412857821,0.47) (1.47256321736,0.48) (1.48092771307,0.49)
                    (1.48922284859,0.5)
                };
            \addplot[only marks, mark=triangle, mark size=2.2pt, ogdencolor, very thick]
                coordinates {
                    (1,0) (1.05107597,0.05) (1.10357806,0.1) (1.15644413,0.15) (1.20877603,0.2)
                    (1.25992105,0.25) (1.30946979,0.3) (1.35720881,0.35) (1.40306301,0.4) (1.44704587,0.45)
                    (1.48922285,0.5)
                };
            \end{axis}
        \end{tikzpicture} 
    \caption{Uniaxial extension benchmark under finite loading.  Lines denote the uniform-extension solutions, and open symbols denote the one-element IGA result.  The three material models have the same infinitesimal tensile modulus.}
    \label{fig:uniaxial-extension-finite}
\end{figure}
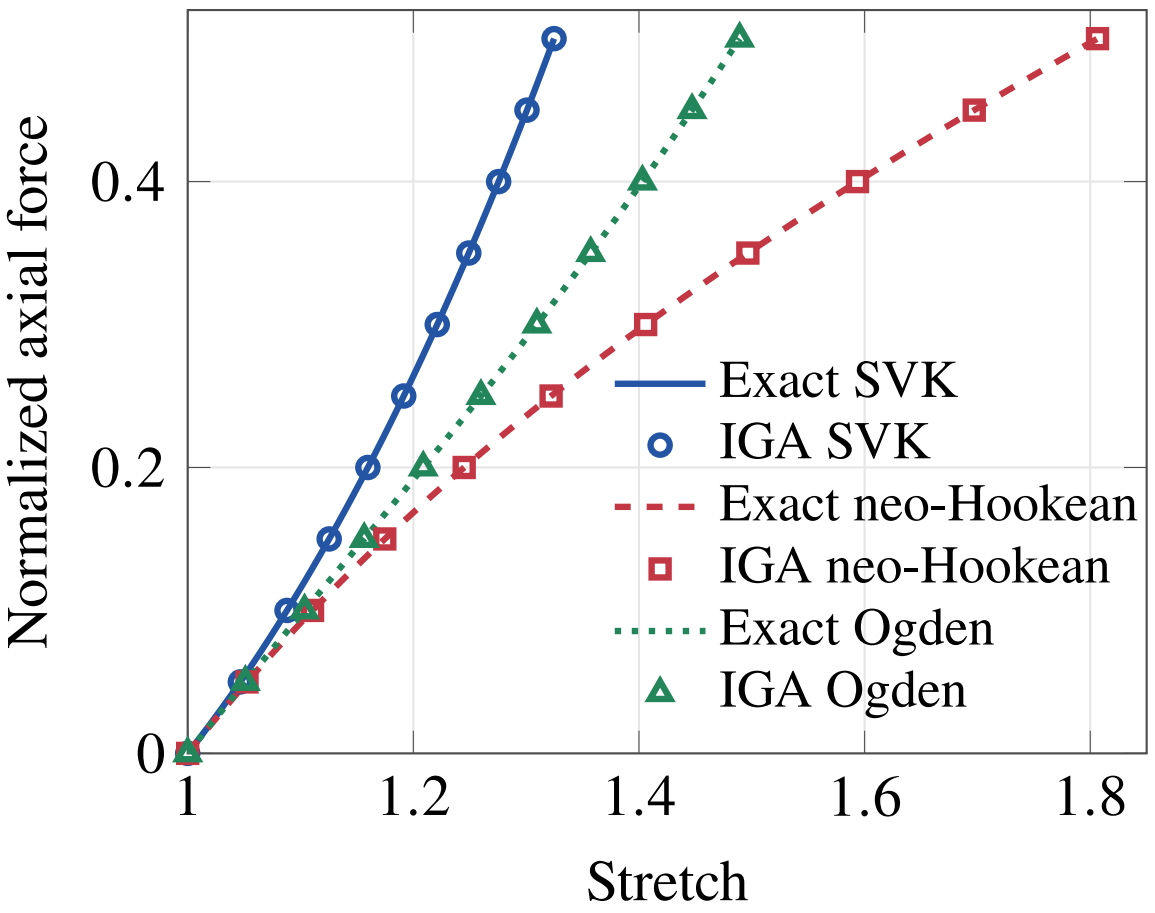

We apply a normalized axial force of up to $0.5$ to examine the finite-extension response shown in Figure~\ref{fig:uniaxial-extension-finite}.
The IGA solutions are in good agreement with the exact equilibrium solutions throughout the applied load range.
At the final load, the SVK, neo-Hookean, and Ogden models predict stretches of $1.32$, $1.81$, and $1.49$, respectively. 
The separation among the three curves demonstrates the influence of the constitutive law at finite extension.
Since the uniform-extension solution has an affine displacement field that a single element represents exactly, with sufficiently tight solver tolerances, the numerical solution agrees with the analytical solution to near machine precision.

\subsection{V-cable}
We consider a symmetric V-shaped cable with endpoints located at $(\pm 0.5,0)\,\mathrm{m}$ and an initial midpoint located at $(0,-0.1)\,\mathrm{m}$.  
Both endpoints are pinned, and a downward point load $F$ is applied at the midpoint.  
The cable uses the same cross-section and material parameters as the uniaxial-extension benchmark.
For the spatial discretization, we use one cubic NURBS element along each leg and constrain horizontal and out-of-plane motion to preserve the symmetric deformation mode.

We define $d_\mathrm{m}$ as the additional downward displacement of the midpoint from the initial V-shaped configuration.  
With the half-span $a=0.5\,\mathrm{m}$, initial sag $h_0=0.1\,\mathrm{m}$, and initial leg length $L_0$, the exact equilibrium solution is defined as
\begin{equation}
    F(d_\mathrm{m})=2A_0P\!\left(\lambda(d_\mathrm{m})\right)\frac{h_0+d_\mathrm{m}}{L(d_\mathrm{m})}\text{ ,}
    \label{eq:v-cable-exact}
\end{equation}
where $L(d_\mathrm{m}) = \sqrt{a^2+(h_0+d_\mathrm{m})^2}$ is the current leg length, $\lambda(d_\mathrm{m})=\frac{L(d_\mathrm{m})}{L_0}$ is the corresponding axial stretch, and $P(\lambda)$ is the nominal stress of the selected constitutive model.  
We evaluate Eq.~\eqref{eq:v-cable-exact} to obtain the exact force--displacement relations, while the IGA calculations prescribe the point load and solve for the midpoint displacement.

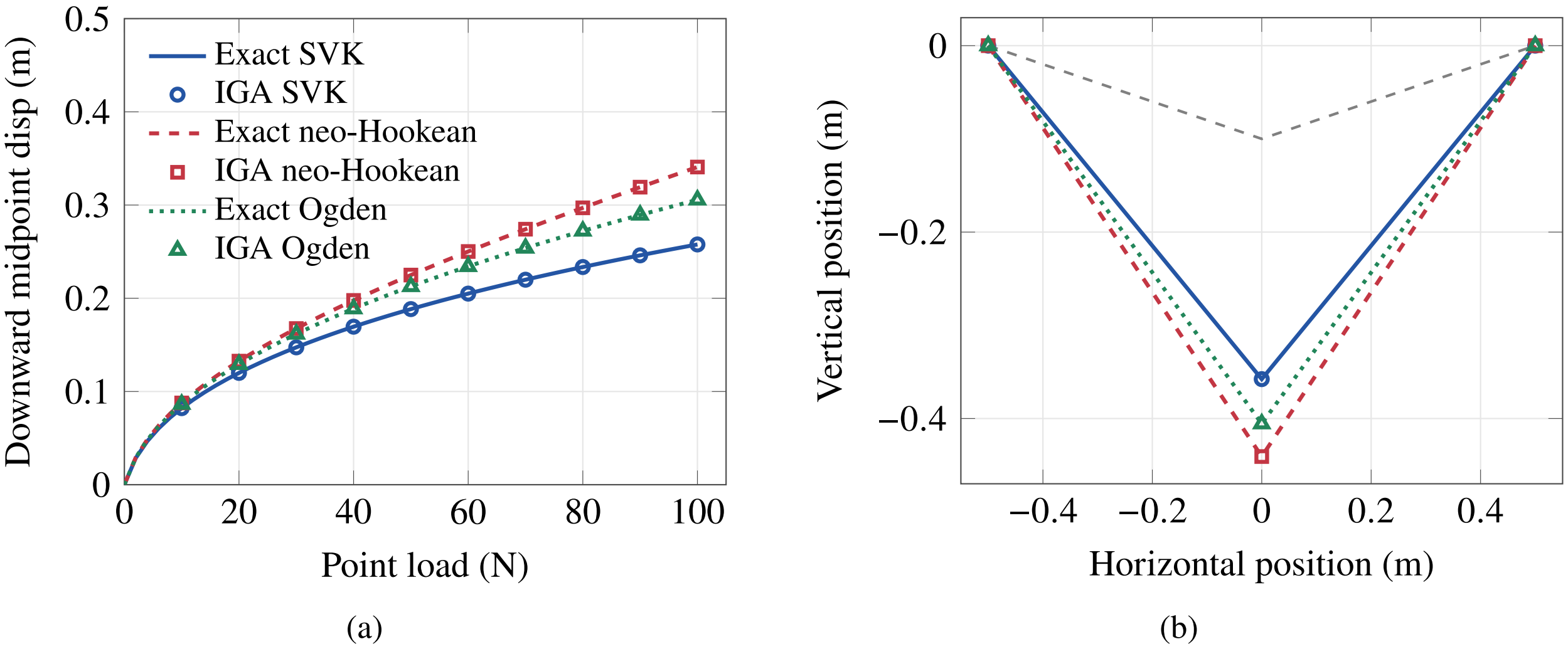
\begin{figure}[!t]
    \centering
    \begin{subfigure}[b]{0.48\textwidth}
        \centering
        \begin{tikzpicture}
            \begin{axis}[
            width=\linewidth,
            height=0.82\linewidth,
            axis line style={black!70},
            tick style={black!70},
            tick label style={font=\small},
            label style={font=\small},
            grid=major,
            grid style={black!10},
            legend style={font=\footnotesize, draw=none, fill=none,
                at={(0.02,0.98)}, anchor=north west,
                legend columns=1, cells={anchor=west}, row sep=-1pt},
            xmin=0, xmax=105,
            xtick={0,20,40,60,80,100},
            ymin=0, ymax=0.50,
            ytick={0,0.1,0.2,0.3,0.4,0.5},
            yticklabels={0,0.1,0.2,0.3,0.4,0.5},
            xlabel={Point load (N)},
            ylabel={Downward midpoint disp (m)},
            ]
            \addlegendimage{stvkcolor, very thick, solid}
            \addlegendentry{Exact SVK}
            \addlegendimage{only marks, mark=o, mark size=1.8pt,
                stvkcolor, very thick}
            \addlegendentry{IGA SVK}
            \addlegendimage{neocolor, very thick, dashed}
            \addlegendentry{Exact neo-Hookean}
            \addlegendimage{only marks, mark=square, mark size=1.6pt,
                neocolor, very thick}
            \addlegendentry{IGA neo-Hookean}
            \addlegendimage{ogdencolor, very thick, dotted}
            \addlegendentry{Exact Ogden}
            \addlegendimage{only marks, mark=triangle, mark size=2.2pt,
                ogdencolor, very thick}
            \addlegendentry{IGA Ogden}
            \addplot[stvkcolor, very thick]
                coordinates {
                    (0,0) (2,0.0286810659053) (4,0.0466610690587) (6,0.0605366495468) (8,0.0720956088742)
                    (10,0.0821275650942) (12,0.0910613417261) (14,0.0991595038363) (16,0.106596109383) (18,0.113493288495)
                    (20,0.119940480262) (22,0.126005409392) (24,0.131740754487) (26,0.137188405593) (28,0.142382294961)
                    (30,0.147350343646) (32,0.152115838752) (34,0.156698431907) (36,0.161114878603) (38,0.165379595879)
                    (40,0.169505089898) (42,0.173502288576) (44,0.177380803738) (46,0.181149140153) (48,0.184814864009)
                    (50,0.188384739996) (52,0.191864843854) (54,0.195260655507) (56,0.198577136726) (58,0.201818796332)
                    (60,0.204989745282) (62,0.208093743496) (64,0.211134239876) (66,0.214114406684) (68,0.217037169222)
                    (70,0.219905231567) (72,0.22272109898) (74,0.22548709751) (76,0.228205391186) (78,0.230877997168)
                    (80,0.233506799141) (82,0.236093559181) (84,0.238639928314) (86,0.241147455935) (88,0.243617598231)
                    (90,0.246051725728) (92,0.248451130089) (94,0.250817030224) (96,0.253150577824) (98,0.255452862357)
                    (100,0.257724915609)
                };
            \addplot[only marks, mark=o, mark size=1.8pt, stvkcolor, very thick]
                coordinates {
                    (10,0.082127565) (20,0.11994048) (30,0.147350344) (40,0.16950509) (50,0.18838474)
                    (60,0.204989745) (70,0.219905232) (80,0.233506799) (90,0.246051726) (100,0.257724916)
                };
            \addplot[neocolor, very thick, dashed]
                coordinates {
                    (0,0) (2,0.0293668112102) (4,0.0484331339446) (6,0.0635151699157) (8,0.0763474063108)
                    (10,0.0876990334831) (12,0.0979886073043) (14,0.107472685504) (16,0.116321449204) (18,0.124654348833)
                    (20,0.132558874953) (22,0.140101279238) (24,0.147333092005) (26,0.15429528571) (28,0.161021044253)
                    (30,0.167537667879) (32,0.173867921205) (34,0.180031010665) (36,0.186043308347) (38,0.191918898007)
                    (40,0.197669993712) (42,0.203307265518) (44,0.208840096126) (46,0.214276785535) (48,0.219624715953)
                    (50,0.224890485984) (52,0.230080020769) (54,0.23519866313) (56,0.240251249553) (58,0.245242173971)
                    (60,0.250175441649) (62,0.255054714972) (64,0.259883352572) (66,0.264664442934) (68,0.269400833403)
                    (70,0.274095155329) (72,0.278749845961) (74,0.283367167582) (76,0.287949224311) (78,0.29249797688)
                    (80,0.29701525571) (82,0.301502772489) (84,0.305962130469) (86,0.31039483365) (88,0.314802294993)
                    (90,0.319185843775) (92,0.323546732207) (94,0.327886141394) (96,0.332205186714) (98,0.336504922687)
                    (100,0.340786347394)
                };
            \addplot[only marks, mark=square, mark size=1.6pt, neocolor, very thick]
                coordinates {
                    (10,0.087699033) (20,0.132558875) (30,0.167537668) (40,0.197669994) (50,0.224890486)
                    (60,0.250175442) (70,0.274095155) (80,0.297015256) (90,0.319185844) (100,0.340786347)
                };
            \addplot[ogdencolor, very thick, dotted]
                coordinates {
                    (0,0) (2,0.0292215296834) (4,0.0480427787483) (6,0.0628373909128) (8,0.0753517087151)
                    (10,0.0863597755631) (12,0.0962827263594) (14,0.105378698943) (16,0.113818933035) (18,0.121723632902)
                    (20,0.129180850156) (22,0.136257268218) (24,0.143004758472) (26,0.149464568578) (28,0.155670108457)
                    (30,0.161648866798) (32,0.167423767429) (34,0.173014152886) (36,0.178436512874) (38,0.183705033808)
                    (40,0.188832020216) (42,0.193828222584) (44,0.198703095754) (46,0.203465004971) (48,0.208121391949)
                    (50,0.212678909991) (52,0.217143534911) (54,0.221520656831) (56,0.225815156705) (58,0.230031470567)
                    (60,0.2341736438) (62,0.238245377258) (64,0.242250066679) (66,0.246190836528) (68,0.250070569216)
                    (70,0.253891930425) (72,0.25765739115) (74,0.26136924698) (76,0.265029635) (78,0.268640548685)
                    (80,0.272203851049) (82,0.275721286308) (84,0.279194490236) (86,0.282624999413) (88,0.28601425948)
                    (90,0.289363632541) (92,0.292674403818) (94,0.295947787643) (96,0.299184932864) (98,0.302386927738)
                    (100,0.305554804369)
                };
            \addplot[only marks, mark=triangle, mark size=2.2pt, ogdencolor, very thick]
                coordinates {
                    (10,0.086359776) (20,0.12918085) (30,0.161648867) (40,0.18883202) (50,0.21267891)
                    (60,0.234173644) (70,0.25389193) (80,0.272203851) (90,0.289363633) (100,0.305554804)
                };
            \end{axis}
        \end{tikzpicture}
        \caption{}
        \label{fig:v-cable-force-displacement}
    \end{subfigure}
    \hfill
    \begin{subfigure}[b]{0.48\textwidth}
        \centering
        \begin{tikzpicture}
            \begin{axis}[
            width=\linewidth,
            height=0.82\linewidth,
            axis line style={black!70},
            tick style={black!70},
            tick label style={font=\small},
            label style={font=\small},
            grid=major,
            grid style={black!10},
            legend style={font=\small, draw=none, fill=none,
                at={(0.02,0.98)}, anchor=north west,
                row sep=-1pt},
            xmin=-0.55, xmax=0.55,
            ymin=-0.47, ymax=0.03,
            xlabel={Horizontal position (m)},
            ylabel={Vertical position (m)},
            ]
\addplot[black!50, dashed, thick]
                coordinates {
                    (-0.5,0) (0,-0.1) (0.5,0)
                };
            \addplot[stvkcolor, very thick]
                coordinates {
                    (-0.5,0) (0,-0.357724916) (0.5,0)
                };
            \addplot[only marks, mark=o, mark size=1.8pt, stvkcolor, very thick]
                coordinates {
                    (-0.5,0) (0,-0.357724916) (0.5,0)
                };
            \addplot[neocolor, very thick, dashed]
                coordinates {
                    (-0.5,0) (0,-0.440786347) (0.5,0)
                };
            \addplot[only marks, mark=square, mark size=1.6pt, neocolor, very thick]
                coordinates {
                    (-0.5,0) (0,-0.440786347) (0.5,0)
                };
            \addplot[ogdencolor, very thick, dotted]
                coordinates {
                    (-0.5,0) (0,-0.405554804) (0.5,0)
                };
            \addplot[only marks, mark=triangle, mark size=2.2pt, ogdencolor, very thick]
                coordinates {
                    (-0.5,0) (0,-0.405554804) (0.5,0)
                };
            \end{axis}
        \end{tikzpicture}
        \caption{}
        \label{fig:v-cable-configurations}
    \end{subfigure}
    \caption{V-cable finite-deformation benchmark.  (a) Downward midpoint displacement under the prescribed point load and (b) initial and final configurations at $F=100\,\mathrm{N}$.  Lines denote the exact equilibrium solutions, and open symbols denote the IGA solutions.  The gray dashed line in (b) denotes the initial configuration.}
    \label{fig:v-cable-benchmark}
\end{figure}

Figure~\ref{fig:v-cable-force-displacement} shows the midpoint displacement as the point load increases to $100\,\mathrm{N}$.  
As in Sec.~\ref{s:uniaxial_extension}, the IGA solutions for all three material models show good agreement with the corresponding exact equilibrium solutions with a single NURBS element for each leg.
At the final load, the SVK, neo-Hookean, and  Ogden models predict downward midpoint displacements of $0.26\,\mathrm{m}$, $0.34\,\mathrm{m}$, and $0.31\,\mathrm{m}$, respectively.  
The separation among the three curves demonstrates the influence of the constitutive law on the large-deformation equilibrium response.
Figure~\ref{fig:v-cable-configurations} compares the initial configuration with the final deformed configurations at $F=100\,\mathrm{N}$.  
The IGA control points agree with the exact straight-leg configurations for all three material models.

\subsection{Elastic catenary}
We consider a straight cable with reference length $L_0=1\,\mathrm{m}$ and radius $r_0=0.01\,\mathrm{m}$, similar to the
prestressed cable benchmark under uniform transverse loading~\cite{ozdemir1979cable, jayaraman1981curved}.  
Both ends are pinned, and a uniform downward body force $q=\rho A_0||\mathbf{f}||$ is applied per unit reference length.
A uniform initial second Piola--Kirchhoff stress $S_0/E=0.05$ provides a nonsingular transverse tangent in the initially straight configuration.
This stress is added to the constitutive stress, so that the stress resultant in Eq.~\eqref{eq:cable-stress-resultants} becomes $N=A_0\left(S^{11}+\mathring{g}^{11}S_0\right)$.
The SVK, neo-Hookean, and  Ogden models are assigned the same infinitesimal tensile modulus, $E=1\,\mathrm{MPa}$, with $\alpha=4$ for the  Ogden model.

We obtain an independent reference solution from force equilibrium in the reference arclength coordinate $s$.  
Force equilibrium and symmetry give the internal-force vector $\mathbf{T}(s)$ and its magnitude $T(s)$ as
\begin{align}
    \mathbf{T}(s)&=H\mathbf{e}_x+q\left(s-\frac{L_0}{2}\right)\mathbf{e}_y\text{ ,}\\
    T(s)&= ||\mathbf{T}(s)||=\sqrt{H^2+q^2\left(s-\frac{L_0}{2}\right)^2}\text{ ,}
\end{align}
where $\mathbf{e}_x$ and $\mathbf{e}_y$ denote fixed global Cartesian unit vectors in the horizontal and vertical directions, respectively, and $H$ denotes the constant horizontal component of the internal cable force.  
We determine $H$ by enforcing the prescribed end-to-end span.
For each material model, we obtain the local stretch from $T=A_0\left(P(\lambda)+\lambda S_0\right)$, where $P(\lambda)$ is the nominal stress of the selected constitutive model and the term $\lambda S_0$ accounts for the prescribed initial stress.
The corresponding centerline is defined as
\begin{equation}
    \frac{\mathrm{d}\mathbf{x}}{\mathrm{d}s}
    =\lambda(s)\frac{\mathbf{T}(s)}{T(s)}\text{ .}
    \label{eq:catenary-centerline}
\end{equation}
This one-dimensional force-equilibrium calculation is independent of the IGA residual and provides the reference centerline and stretch distribution.
Note that the present exact solution applies at finite axial strains because the local stretch is obtained from the full nonlinear force--stretch relation for each material model.

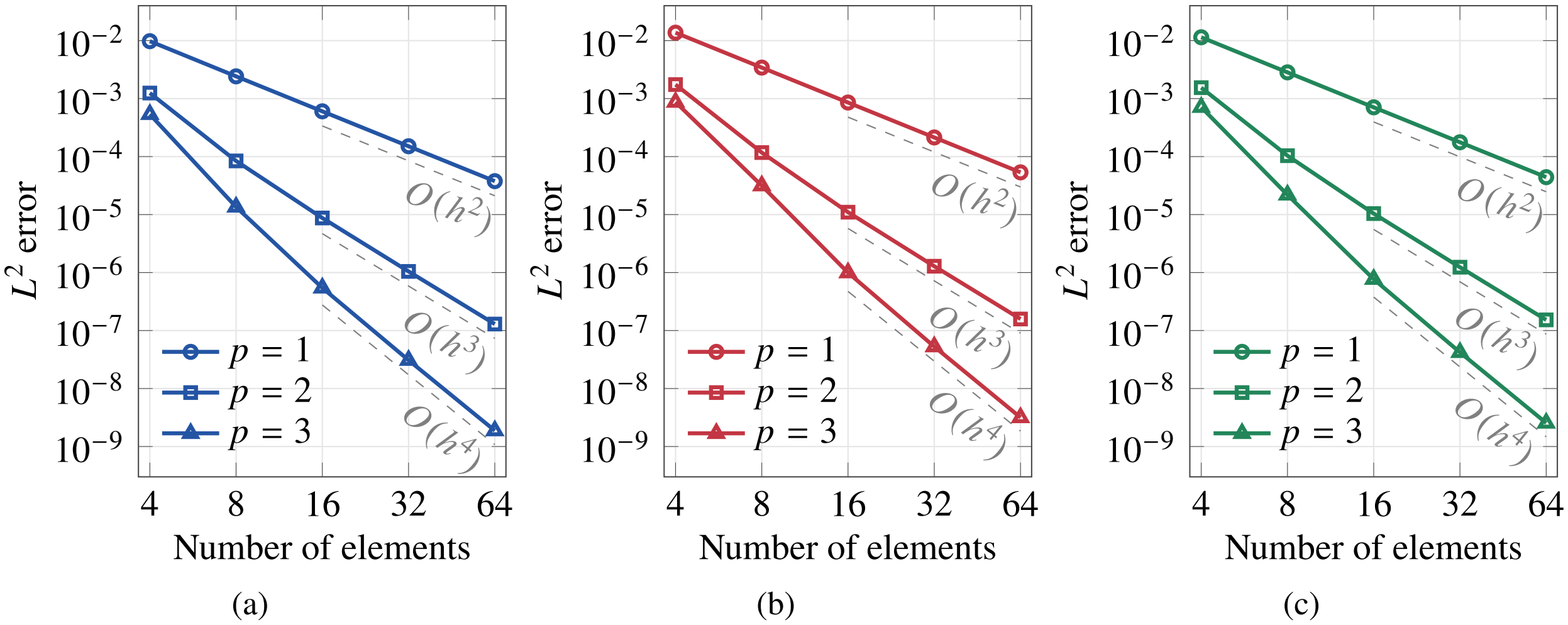
\begin{figure}[!t]
    \centering
    \pgfplotsset{
        every axis/.append style={
            width=1.0\linewidth,
            height=1.20\linewidth,
            xmode=log,
            ymode=log,
            log basis x=2,
            axis line style={black!70},
            tick style={black!70},
            tick label style={font=\small},
            label style={font=\small},
            title style={font=\small},
            xmajorgrids=true,
            ymajorgrids=true,
            xminorgrids=false,
            yminorgrids=false,
            major grid style={black!10},
            xmin=3.65, xmax=70,
            ymin=3e-10, ymax=4e-2,
            xtick={4,8,16,32,64},
            xticklabels={4,8,16,32,64},
            ytick={1e-11,1e-10,1e-9,1e-8,1e-7,1e-6,1e-5,1e-4,1e-3,1e-2,1e-1},
            yticklabels={$10^{-11}$,$10^{-10}$,$10^{-9}$,$10^{-8}$,$10^{-7}$,$10^{-6}$,$10^{-5}$,$10^{-4}$,$10^{-3}$,$10^{-2}$,$10^{-1}$},
            minor y tick num=0,
            minor tick style={draw=none},
            xlabel={Number of elements},
        }
    }

    \begin{subfigure}[b]{0.33\linewidth}
        \centering
        \begin{tikzpicture}
        \begin{axis}[
            xlabel shift=-3pt,
            ylabel shift=-3pt,
            ylabel={$L^2$ error},
            legend style={font=\small, draw=none, fill=none,
                at={(0.03,0.03)}, anchor=south west, row sep=-1pt},
        ]
        \addplot[stvkcolor, very thick, solid, mark=o, mark size=1.8pt]
coordinates {(4,9.775007536424e-03) (8,2.419730786342e-03) (16,6.034315766334e-04) (32,1.507652414640e-04) (64,3.768553714626796e-05)};
        \addlegendentry{$p=1$}
        \addplot[stvkcolor, very thick, solid, mark=square, mark size=1.6pt]
            coordinates { (4,1.246817549323e-03) (8,8.417920325815e-05) (16,8.732624583820e-06) (32,1.046300323599e-06) (64,1.2944286952014536e-07)};
        \addlegendentry{$p=2$}
        \addplot[stvkcolor, very thick, solid, mark=triangle, mark size=2.2pt]
            coordinates { (4,5.358553717587e-04) (8,1.352974538362e-05) (16,5.445835784457e-07) (32,3.084540054065e-08) (64,1.8814544539127613e-09)};
        \addlegendentry{$p=3$}
        \addplot[black!50, dashed] coordinates {(16,3.377141408794e-4) (64,2.110713380496e-5)} node[pos=0.8, sloped, below = 2pt, inner sep = 0pt, font=\small] {$O(h^2)$};
        \addplot[black!50, dashed] coordinates {(16,4.687425449724e-6) (64,7.324102265193e-8)} node[pos=0.8, sloped, below = 2pt, inner sep = 0pt, font=\small] {$O(h^3)$};
        \addplot[black!50, dashed] coordinates {(16,2.763747888442e-7) (64,1.079589018922e-9)} node[pos=0.8, sloped, below = 2pt, inner sep = 0pt, font=\small] {$O(h^4)$};

        \end{axis}
        \end{tikzpicture}
        \caption{}
    \end{subfigure}\hfill
    \begin{subfigure}[b]{0.33\linewidth}
        \centering
        \begin{tikzpicture}
        \begin{axis}[
            xlabel shift=-3pt,
            ylabel shift=-3pt,
            ylabel={$L^2$ error},
            legend style={font=\small, draw=none, fill=none,
                at={(0.03,0.03)}, anchor=south west, row sep=-1pt},
        ]
        \addplot[neocolor, very thick, solid, mark=o, mark size=1.8pt]
            coordinates { (4,1.370818143430e-02) (8,3.425141871500e-03) (16,8.553669308120e-04) (32,2.137858933179e-04) (64,5.344301210430934e-05)};
        \addlegendentry{$p=1$}
        \addplot[neocolor, very thick, solid, mark=square, mark size=1.6pt]
            coordinates { (4,1.746165306788e-03) (8,1.173161777074e-04) (16,1.099426548105e-05) (32,1.285903190795e-06) (64,1.5817123881927916e-07)};
        \addlegendentry{$p=2$}
        \addplot[neocolor, very thick, solid, mark=triangle, mark size=2.2pt]
            coordinates { (4,8.704013037841e-04) (8,3.150961176253e-05) (16,9.966356244220e-07) (32,5.281327858174e-08) (64,3.167119695848082e-09)};
        \addlegendentry{$p=3$}
        \addplot[black!50, dashed] coordinates {(16,4.788804010321e-4) (64,2.993002506451e-5)} node[pos=0.8, sloped, below = 2pt, inner sep = 0pt, font=\small] {$O(h^2)$};
        \addplot[black!50, dashed] coordinates {(16,5.760846294762e-6) (64,9.001322335565e-8)} node[pos=0.8, sloped, below = 2pt, inner sep = 0pt, font=\small] {$O(h^3)$};
        \addplot[black!50, dashed] coordinates {(16,4.732069760924e-7) (64,1.848464750361e-9)} node[pos=0.8, sloped, below = 2pt, inner sep = 0pt, font=\small] {$O(h^4)$};

        \end{axis}
        \end{tikzpicture}
        \caption{}
    \end{subfigure}\hfill
    \begin{subfigure}[b]{0.33\linewidth}
        \centering
        \begin{tikzpicture}
        \begin{axis}[
            xlabel shift=-3pt,
            ylabel shift=-3pt,
            ylabel={$L^2$ error},
            legend style={font=\small, draw=none, fill=none,
                at={(0.03,0.03)}, anchor=south west, row sep=-1pt},
        ]
        \addplot[ogdencolor, very thick, solid, mark=o, mark size=1.8pt]
            coordinates { (4,1.142065325263e-02) (8,2.834240904104e-03) (16,7.070120040571e-04) (32,1.766578134527e-04) (64,4.4158528428624005e-05)};
        \addlegendentry{$p=1$}
        \addplot[ogdencolor, very thick, solid, mark=square, mark size=1.6pt]
            coordinates { (4,1.543617024412e-03) (8,1.037042719622e-04) (16,1.039451232967e-05) (32,1.236648193562e-06) (64,1.5274253586575504e-07)};
        \addlegendentry{$p=2$}
        \addplot[ogdencolor, very thick, solid, mark=triangle, mark size=2.2pt]
            coordinates { (4,7.107030814540e-04) (8,2.188109294226e-05) (16,7.689509923031e-07) (32,4.212035303168e-08) (64,2.547427559730513e-09)};
        \addlegendentry{$p=3$}
        \addplot[black!50, dashed] coordinates {(16,3.957135021340e-4) (64,2.473209388338e-5)} node[pos=0.8, sloped, below = 2pt, inner sep = 0pt, font=\small] {$O(h^2)$};
        \addplot[black!50, dashed] coordinates {(16,5.540183907158e-6) (64,8.656537354934e-8)} node[pos=0.8, sloped, below = 2pt, inner sep = 0pt, font=\small] {$O(h^3)$};
        \addplot[black!50, dashed] coordinates {(16,3.773983631639e-7) (64,1.474212356109e-9)} node[pos=0.8, sloped, below = 2pt, inner sep = 0pt, font=\small] {$O(h^4)$};

        \end{axis}
        \end{tikzpicture}
        \caption{}
    \end{subfigure}
    
    \caption{Centerline $h$-refinement for the elastic-catenary benchmark at $qL_0/(EA_0)=0.80$ using (a) SVK, (b) neo-Hookean, and (c) Ogden models.  Each subfigure shows the global $L^2$ error.  The gray dashed lines indicate the expected rates $O(h^{p+1})$.}
    \label{fig:elastic-catenary-h-refinement}
\end{figure}

To assess the convergence of the developed hyperelastic IGA cable in the nonlinear regime, i.e., $qL_0/(E A_0)=0.80$, we perform an $h$-refinement study using NURBS basis functions with different degrees.
Figure~\ref{fig:elastic-catenary-h-refinement} shows the global $L^2$ centerline errors for all three material models, and we observe the expected asymptotic rate $O(h^{p+1})$ under $h$-refinement.

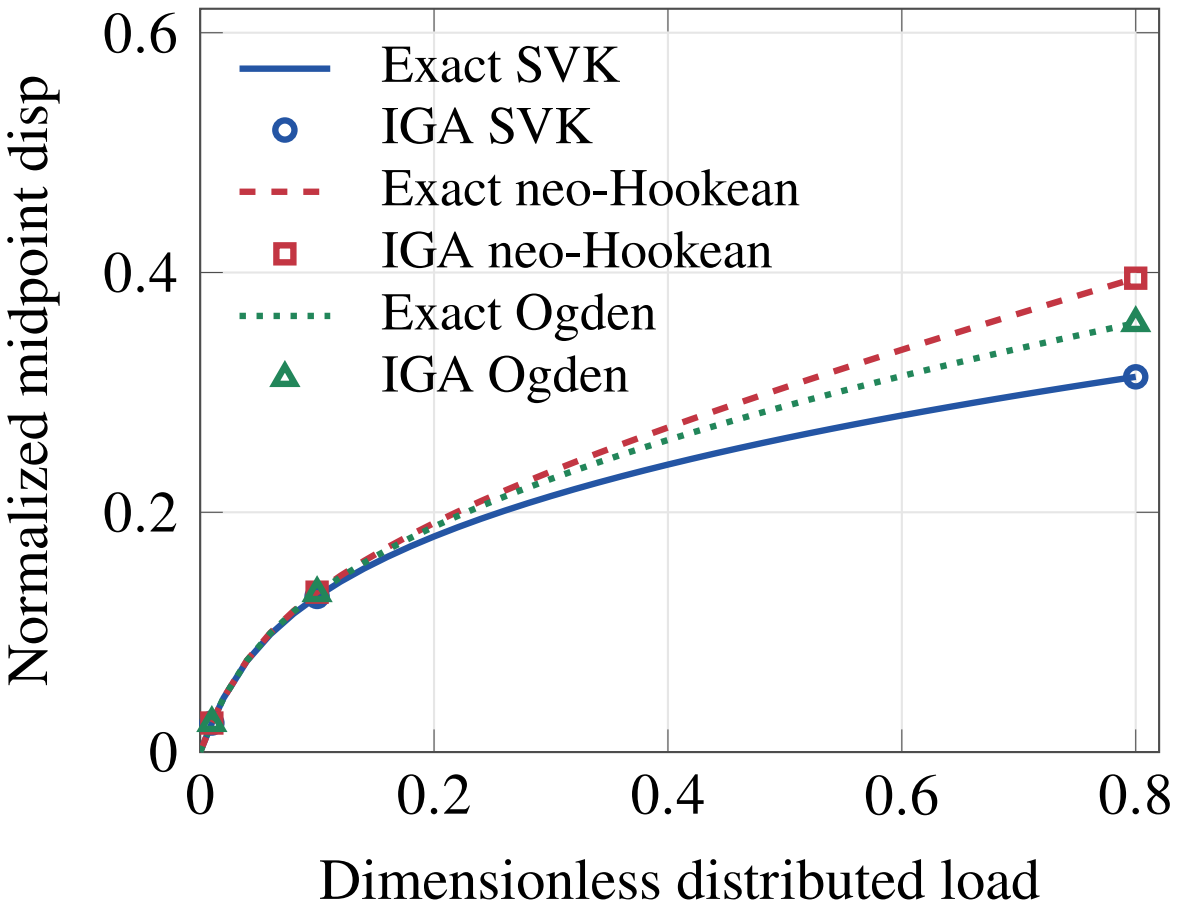
\begin{figure}[!t]
    \centering
    \begin{tikzpicture}
        \begin{axis}[
        width=0.48\textwidth,
        height=0.3936\textwidth,
        axis line style={black!70},
        tick style={black!70},
        tick label style={font=\small},
        label style={font=\small},
        grid=major,
        grid style={black!10},
        legend style={font=\footnotesize, draw=none, fill=none,
            at={(0.02,0.98)}, anchor=north west,
            legend columns=1, cells={anchor=west},
            column sep=7pt, row sep=-1pt},
        xmin=0, xmax=0.82,
        ymin=0, ymax=0.62,
        xtick={0,0.2,0.4,0.6,0.8},
        ytick={0,0.2,0.4,0.6},
        xlabel={Dimensionless distributed load},
        ylabel={Normalized midpoint disp},
        ]
        \addlegendimage{stvkcolor, very thick, solid}
        \addlegendentry{Exact SVK}
        \addlegendimage{only marks, mark=o, mark size=1.8pt,
            stvkcolor, very thick}
        \addlegendentry{IGA SVK}
        \addlegendimage{neocolor, very thick, dashed}
        \addlegendentry{Exact neo-Hookean}
        \addlegendimage{only marks, mark=square, mark size=1.6pt,
            neocolor, very thick}
        \addlegendentry{IGA neo-Hookean}
        \addlegendimage{ogdencolor, very thick, dotted}
        \addlegendentry{Exact Ogden}
        \addlegendimage{only marks, mark=triangle, mark size=2.2pt,
            ogdencolor, very thick}
        \addlegendentry{IGA Ogden}

        \addplot[stvkcolor, very thick, solid] coordinates {
            (0,0) (0.01,0.0242236513399) (0.02,0.0450147613903) (0.04,0.0759853619457)
            (0.06,0.0981594314149) (0.08,0.115485147584) (0.1,0.129824501529)
            (0.12,0.142144825225) (0.14,0.153005948264) (0.16,0.162760049037)
            (0.18,0.171643131008) (0.2,0.17982125609) (0.22,0.18741586844)
            (0.24,0.194518593686) (0.26,0.201200356401) (0.28,0.207517247761)
            (0.3,0.213514442515) (0.32,0.219228896369) (0.34,0.22469125381)
            (0.36,0.229927229154) (0.38,0.234958626801) (0.4,0.239804108587)
            (0.42,0.244479780211) (0.44,0.248999645839) (0.46,0.253375965077)
            (0.48,0.257619536554) (0.5,0.261739925602) (0.52,0.265745648822)
            (0.54,0.26964432503) (0.56,0.273442799713) (0.58,0.277147248422)
            (0.6,0.280763263259) (0.62,0.284295925693) (0.64,0.287749868239)
            (0.66,0.291129326989) (0.68,0.294438186596) (0.7,0.297680018969)
            (0.72,0.30085811674) (0.74,0.303975522299) (0.76,0.307035053118)
            (0.78,0.31003932391) (0.8,0.312990766084)
        };
        \addplot[only marks, mark=o, mark size=1.8pt, stvkcolor, very thick]
            coordinates {
                    (0.01,0.0242236517820046) (0.1,0.129824574382048) (0.8,0.312992113987363)
            };

        \addplot[neocolor, very thick, dashed] coordinates {
            (0,0) (0.01,0.0242263603134) (0.02,0.0450639765352) (0.04,0.0764467964232)
            (0.06,0.0994182910564) (0.08,0.117798051751) (0.1,0.133367324109)
            (0.12,0.147047833324) (0.14,0.159372186581) (0.16,0.170675248513)
            (0.18,0.181181401669) (0.2,0.191048559268) (0.22,0.200392244602)
            (0.24,0.209299653306) (0.26,0.21783831322) (0.28,0.226061656171)
            (0.3,0.234012736923) (0.32,0.241726793988) (0.34,0.249233060807)
            (0.36,0.256556076828) (0.38,0.263716656066) (0.4,0.270732615599)
            (0.42,0.277619332294) (0.44,0.284390174413) (0.46,0.291056840522)
            (0.48,0.29762962875) (0.5,0.304117652975) (0.52,0.310529018096)
            (0.54,0.316870963396) (0.56,0.323149980779) (0.58,0.329371913018)
            (0.6,0.335542035978) (0.62,0.341665127883) (0.64,0.347745528019)
            (0.66,0.35378718679) (0.68,0.359793708617) (0.7,0.365768388903)
            (0.72,0.371714246041) (0.74,0.377634049251) (0.76,0.383530342904)
            (0.78,0.38940546787) (0.8,0.395261580311)
        };
        \addplot[only marks, mark=square, mark size=1.6pt, neocolor, very thick]
            coordinates {
                    (0.01,0.0242263607554858) (0.1,0.133367402357154) (0.8,0.395264152304758)
            };

        \addplot[ogdencolor, very thick, dotted] coordinates {
            (0,0) (0.01,0.0242258171278) (0.02,0.0450540204416) (0.04,0.0763505457668)
            (0.06,0.0991462172861) (0.08,0.117280278461) (0.1,0.132546989357)
            (0.12,0.145875384566) (0.14,0.157802283686) (0.16,0.1686650586)
            (0.18,0.17868960675) (0.2,0.188034748595) (0.22,0.196816527597)
            (0.24,0.205122406101) (0.26,0.213020009994) (0.28,0.220562756442)
            (0.3,0.227793610981) (0.32,0.234747675026) (0.34,0.241454016131)
            (0.36,0.247936992931) (0.38,0.254217233909) (0.4,0.260312373439)
            (0.42,0.266237614153) (0.44,0.27200616271) (0.46,0.277629571803)
            (0.48,0.283118011663) (0.5,0.288480487839) (0.52,0.293725017569)
            (0.54,0.298858773833) (0.56,0.303888203969) (0.58,0.308819128051)
            (0.6,0.313656821042) (0.62,0.318406081832) (0.64,0.323071291593)
            (0.66,0.327656463375) (0.68,0.332165284475) (0.7,0.336601152811)
            (0.72,0.340967208278) (0.74,0.345266359913) (0.76,0.349501309508)
            (0.78,0.353674572223) (0.8,0.357788494645)
        };
        \addplot[only marks, mark=triangle, mark size=2.2pt, ogdencolor, very thick]
            coordinates {
                    (0.01,0.0242258175698045) (0.1,0.132547066366008) (0.8,0.357790491396476)
            };
        \end{axis}
    \end{tikzpicture}
    \caption{Normalized midpoint displacement over the dimensionless distributed-load range.  Lines denote the exact equilibrium solutions, and open symbols denote the IGA solutions at the three selected load levels.}
    \label{fig:elastic-catenary-load-sweep}
\end{figure}

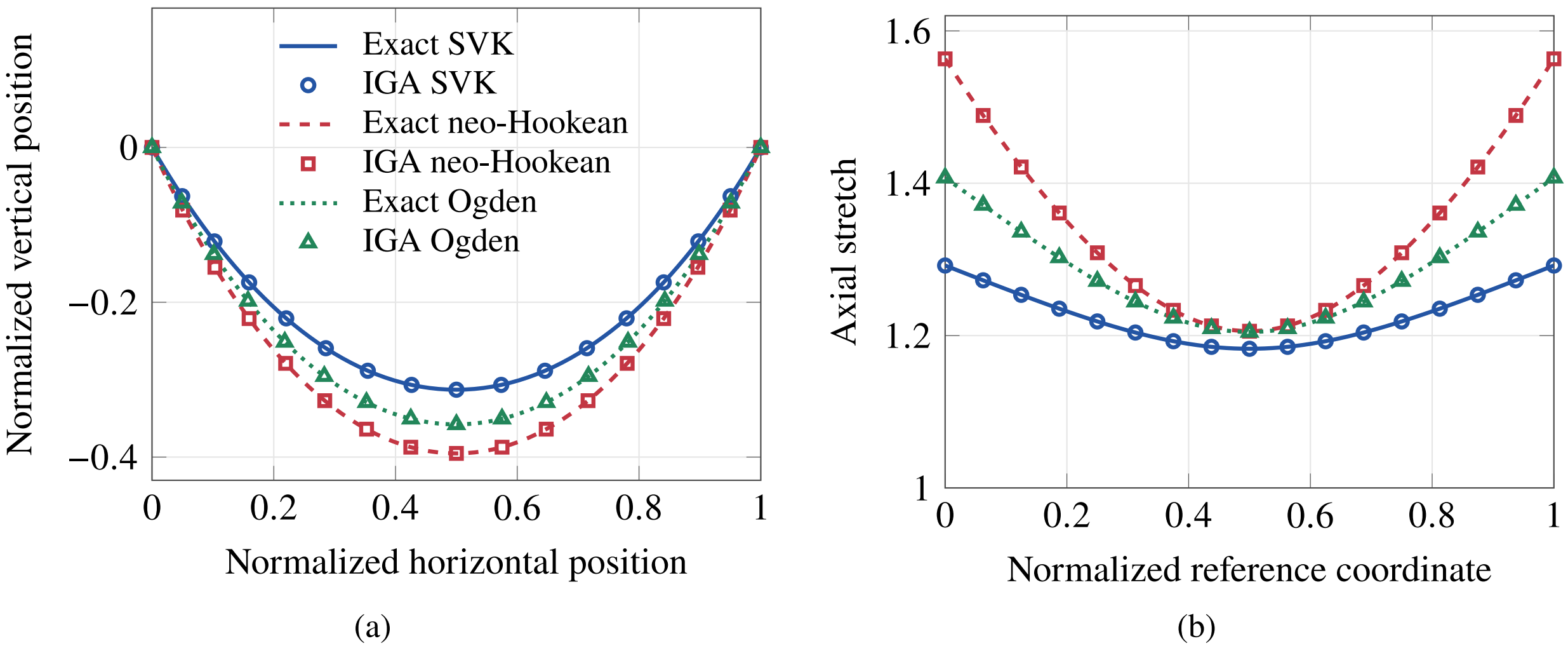
\begin{figure}[!t]
    \centering
    \begin{subfigure}[b]{0.48\textwidth}
        \centering
        \begin{tikzpicture}
            \begin{axis}[
            width=\linewidth,
            height=0.82\linewidth,
            axis line style={black!70},
            tick style={black!70},
            tick label style={font=\small},
            label style={font=\small},
            grid=major,
            grid style={black!10},
            legend style={font=\footnotesize, draw=none, fill=none,
                at={(0.50,0.98)}, anchor=north,
                legend columns=1, cells={anchor=west},
                column sep=5pt, row sep=-1pt},
            xmin=0, xmax=1,
            ymin=-0.43, ymax=0.18,
            xlabel={Normalized horizontal position},
            ylabel={Normalized vertical position},
            ]

            \addlegendimage{stvkcolor, very thick, solid}

            \addlegendentry{Exact SVK}

            \addlegendimage{only marks, mark=o, mark size=1.8pt, stvkcolor, very thick}

            \addlegendentry{IGA SVK}

            \addlegendimage{neocolor, very thick, dashed}

            \addlegendentry{Exact neo-Hookean}

            \addlegendimage{only marks, mark=square, mark size=1.6pt, neocolor, very thick}

            \addlegendentry{IGA neo-Hookean}

            \addlegendimage{ogdencolor, very thick, dotted}

            \addlegendentry{Exact Ogden}

            \addlegendimage{only marks, mark=triangle, mark size=2.2pt, ogdencolor, very thick}

            \addlegendentry{IGA Ogden}

            \addplot[stvkcolor, very thick, solid] coordinates {

                    (0,-0) (0.009648519876,-0.01292069852) (0.01942596725,-0.02568255923) (0.02933513457,-0.03828039019)
                    (0.03937882589,-0.05070872988) (0.0495598469,-0.06296183354) (0.05988099321,-0.07503365931) (0.07034503693,-0.08691785434)
                    (0.08095471124,-0.09860774096) (0.09171269272,-0.1100963032) (0.1026215814,-0.1213761736) (0.1136838782,-0.1324396213)
                    (0.1249019595,-0.1432785408) (0.1362780487,-0.1538844424) (0.147814185,-0.1642484448) (0.1595121884,-0.1743612699)
                    (0.1713736218,-0.184213241) (0.1833997494,-0.1937942848) (0.1955914921,-0.2030939374) (0.2079493793,-0.212101356)
                    (0.2204734983,-0.2208053372) (0.2331634411,-0.229194341) (0.2460182493,-0.2372565241) (0.2590363581,-0.2449797807)
                    (0.2722155399,-0.2523517942) (0.2855528501,-0.2593600974) (0.2990445745,-0.2659921445) (0.3126861818,-0.2722353936)
                    (0.326472282,-0.2780774001) (0.3403965934,-0.2835059198) (0.3544519193,-0.2885090218) (0.3686301382,-0.2930752093)
                    (0.3829222067,-0.2971935459) (0.3973181801,-0.3008537858) (0.4118072491,-0.3040465037) (0.4263777949,-0.3067632229)
                    (0.4410174622,-0.3089965358) (0.4557132506,-0.3107402145) (0.4704516213,-0.3119893074) (0.485218618,-0.3127402186)
                    (0.5,-0.3129907661) (0.514781382,-0.3127402186) (0.5295483787,-0.3119893074) (0.5442867494,-0.3107402145)
                    (0.5589825378,-0.3089965358) (0.5736222051,-0.3067632229) (0.5881927509,-0.3040465037) (0.6026818199,-0.3008537858)
                    (0.6170777933,-0.2971935459) (0.6313698618,-0.2930752093) (0.6455480807,-0.2885090218) (0.6596034066,-0.2835059198)
                    (0.673527718,-0.2780774001) (0.6873138182,-0.2722353936) (0.7009554255,-0.2659921445) (0.7144471499,-0.2593600974)
                    (0.7277844601,-0.2523517942) (0.7409636419,-0.2449797807) (0.7539817507,-0.2372565241) (0.7668365589,-0.229194341)
                    (0.7795265017,-0.2208053372) (0.7920506207,-0.212101356) (0.8044085079,-0.2030939374) (0.8166002506,-0.1937942848)
                    (0.8286263782,-0.184213241) (0.8404878116,-0.1743612699) (0.852185815,-0.1642484448) (0.8637219513,-0.1538844424)
                    (0.8750980405,-0.1432785408) (0.8863161218,-0.1324396213) (0.8973784186,-0.1213761736) (0.9082873073,-0.1100963032)
                    (0.9190452888,-0.09860774096) (0.9296549631,-0.08691785434) (0.9401190068,-0.07503365931) (0.9504401531,-0.06296183354)
                    (0.9606211741,-0.05070872988) (0.9706648654,-0.03828039019) (0.9805740327,-0.02568255923) (0.9903514801,-0.01292069852)
                    (1,-6.505213035e-19)

            };

            \addplot[only marks, mark=o, mark size=1.8pt, stvkcolor, very thick] coordinates {
                    (0,0) (0.0495598253531531,-0.0629616052827471) (0.102621489576216,-0.121375817516307) (0.159511935173876,-0.174360923073582)
                    (0.220473018283109,-0.220805030859452) (0.285552098533211,-0.259360055690229) (0.354451028158787,-0.288509483563314) (0.426377145542611,-0.306764289284113)
                    (0.5,-0.312992113987363) (0.573622854457389,-0.306764289284113) (0.645548971841213,-0.288509483563314) (0.714447901466789,-0.259360055690229)
                    (0.779526981716891,-0.220805030859452) (0.840488064826124,-0.174360923073582) (0.897378510423784,-0.121375817516307) (0.950440174646847,-0.062961605282747)
                    (1,0)
            };

            \addplot[neocolor, very thick, dashed] coordinates {

                    (0,-0) (0.009878906369,-0.01674914248) (0.0198476089,-0.03322262775) (0.029909884,-0.04941882522)
                    (0.04006964077,-0.06533582594) (0.05033091952,-0.08097141749) (0.06069788879,-0.09632305706) (0.07117484068,-0.1113878428)
                    (0.08176618418,-0.1261624833) (0.09247643609,-0.140643265) (0.103310209,-0.1548260184) (0.1142721961,-0.1687060821)
                    (0.125367152,-0.1822782653) (0.1365998687,-0.1955368097) (0.1479751472,-0.2084753498) (0.1594977621,-0.2210868734)
                    (0.1711724202,-0.2333636823) (0.1830037114,-0.2452973542) (0.1949960509,-0.2568787076) (0.2071536124,-0.2680977696)
                    (0.2194802511,-0.2789437502) (0.231979417,-0.2894050239) (0.2446540565,-0.2994691212) (0.2575065032,-0.3091227338)
                    (0.2705383596,-0.3183517351) (0.283750368,-0.3271412207) (0.2971422755,-0.3354755714) (0.3107126942,-0.3433385435)
                    (0.3244589606,-0.350713388) (0.3383770003,-0.3575830032) (0.3524612029,-0.3639301198) (0.3667043152,-0.3697375217)
                    (0.3810973604,-0.374988298) (0.3956295915,-0.3796661242) (0.4102884873,-0.3837555644) (0.425059797,-0.3872423865)
                    (0.4399276405,-0.3901138784) (0.4548746644,-0.3923591509) (0.4698822545,-0.3939694132) (0.4849308001,-0.3949382062)
                    (0.5,-0.3952615803) (0.5150691999,-0.3949382062) (0.5301177455,-0.3939694132) (0.5451253356,-0.3923591509)
                    (0.5600723595,-0.3901138784) (0.574940203,-0.3872423865) (0.5897115127,-0.3837555644) (0.6043704085,-0.3796661242)
                    (0.6189026396,-0.374988298) (0.6332956848,-0.3697375217) (0.6475387971,-0.3639301198) (0.6616229997,-0.3575830032)
                    (0.6755410394,-0.350713388) (0.6892873058,-0.3433385435) (0.7028577245,-0.3354755714) (0.716249632,-0.3271412207)
                    (0.7294616404,-0.3183517351) (0.7424934968,-0.3091227338) (0.7553459435,-0.2994691212) (0.768020583,-0.2894050239)
                    (0.7805197489,-0.2789437502) (0.7928463876,-0.2680977696) (0.8050039491,-0.2568787076) (0.8169962886,-0.2452973542)
                    (0.8288275798,-0.2333636823) (0.8405022379,-0.2210868734) (0.8520248528,-0.2084753498) (0.8634001313,-0.1955368097)
                    (0.874632848,-0.1822782653) (0.8857278039,-0.1687060821) (0.896689791,-0.1548260184) (0.9075235639,-0.140643265)
                    (0.9182338158,-0.1261624833) (0.9288251593,-0.1113878428) (0.9393021112,-0.09632305706) (0.9496690805,-0.08097141749)
                    (0.9599303592,-0.06533582594) (0.970090116,-0.04941882522) (0.9801523911,-0.03322262775) (0.9901210936,-0.01674914248)
                    (1,4.33680869e-19)

            };

            \addplot[only marks, mark=square, mark size=1.6pt, neocolor, very thick] coordinates {
                    (0,0) (0.0503310151186937,-0.080971150176276) (0.103310286750291,-0.154825546723731) (0.159497683699414,-0.221086249443115)
                    (0.219479851975314,-0.278942960576936) (0.283749365458639,-0.327140544908223) (0.35245949847296,-0.3639302448287) (0.425058203588983,-0.387244066287529)
                    (0.5,-0.395264152304758) (0.574941796411017,-0.387244066287529) (0.64754050152704,-0.3639302448287) (0.716250634541361,-0.327140544908223)
                    (0.780520148024686,-0.278942960576936) (0.840502316300586,-0.221086249443115) (0.896689713249709,-0.154825546723731) (0.949668984881306,-0.0809711501762759)
                    (1,0)
            };

            \addplot[ogdencolor, very thick, dotted] coordinates {

                    (0,-0) (0.009551395718,-0.01471844932) (0.01922546654,-0.02924851777) (0.02902537632,-0.04358526194)
                    (0.03895435707,-0.0577234652) (0.0490157034,-0.07165761939) (0.05921276548,-0.0853819055) (0.06954894008,-0.09889017344)
                    (0.08002765963,-0.1121759207) (0.09065237877,-0.1252322706) (0.1014265582,-0.1380519491) (0.1123536455,-0.1506272622)
                    (0.123437052,-0.1629500724) (0.1346801261,-0.1750117753) (0.1460861222,-0.1868032774) (0.1576581641,-0.1983149749)
                    (0.1693992034,-0.2095367337) (0.1813119726,-0.2204578734) (0.1933989309,-0.2310671543) (0.2056622042,-0.2413527696)
                    (0.2181035187,-0.2513023441) (0.2307241272,-0.2609029404) (0.2435247294,-0.2701410761) (0.2565053863,-0.2790027509)
                    (0.2696654303,-0.2874734884) (0.2830033709,-0.2955383933) (0.2965168,-0.3031822261) (0.3102022977,-0.3103894963)
                    (0.3240553427,-0.3171445768) (0.33807023,-0.323431839) (0.352240001,-0.3292358088) (0.3665563908,-0.3345413422)
                    (0.3810097956,-0.3393338189) (0.3955892667,-0.3435993489) (0.4102825346,-0.3473249886) (0.4250760659,-0.3504989589)
                    (0.4399551548,-0.3531108587) (0.4549040511,-0.3551518647) (0.4699061209,-0.3566149103) (0.4849440379,-0.3574948347)
                    (0.5,-0.3577884946) (0.5150559621,-0.3574948347) (0.5300938791,-0.3566149103) (0.5450959489,-0.3551518647)
                    (0.5600448452,-0.3531108587) (0.5749239341,-0.3504989589) (0.5897174654,-0.3473249886) (0.6044107333,-0.3435993489)
                    (0.6189902044,-0.3393338189) (0.6334436092,-0.3345413422) (0.647759999,-0.3292358088) (0.66192977,-0.323431839)
                    (0.6759446573,-0.3171445768) (0.6897977023,-0.3103894963) (0.7034832,-0.3031822261) (0.7169966291,-0.2955383933)
                    (0.7303345697,-0.2874734884) (0.7434946137,-0.2790027509) (0.7564752706,-0.2701410761) (0.7692758728,-0.2609029404)
                    (0.7818964813,-0.2513023441) (0.7943377958,-0.2413527696) (0.8066010691,-0.2310671543) (0.8186880274,-0.2204578734)
                    (0.8306007966,-0.2095367337) (0.8423418359,-0.1983149749) (0.8539138778,-0.1868032774) (0.8653198739,-0.1750117753)
                    (0.876562948,-0.1629500724) (0.8876463545,-0.1506272622) (0.8985734418,-0.1380519491) (0.9093476212,-0.1252322706)
                    (0.9199723404,-0.1121759207) (0.9304510599,-0.09889017344) (0.9407872345,-0.0853819055) (0.9509842966,-0.07165761939)
                    (0.9610456429,-0.0577234652) (0.9709746237,-0.04358526194) (0.9807745335,-0.02924851777) (0.9904486043,-0.01471844932)
                    (1,-1.235990477e-17)

            };

            \addplot[only marks, mark=triangle, mark size=2.2pt, ogdencolor, very thick] coordinates {
                    (0,0) (0.0490157396017932,-0.0716573752818284) (0.101426548426914,-0.138051543060922) (0.157657991409251,-0.198314500395902)
                    (0.218103057418433,-0.251301817556943) (0.283002456977719,-0.295538086313308) (0.352238687532124,-0.329236191205927) (0.425074970785093,-0.350500400262019)
                    (0.5,-0.357790491396476) (0.574925029214907,-0.350500400262019) (0.647761312467876,-0.329236191205927) (0.716997543022281,-0.295538086313308)
                    (0.781896942581567,-0.251301817556943) (0.842342008590749,-0.198314500395902) (0.898573451573086,-0.138051543060922) (0.950984260398207,-0.0716573752818283)
                    (1,0)
            };

            \end{axis}
        \end{tikzpicture}
        \caption{}
        \label{fig:elastic-catenary-centerline}
    \end{subfigure}
    \hfill
    \begin{subfigure}[b]{0.48\textwidth}
        \centering
        \begin{tikzpicture}
            \begin{axis}[
            width=\linewidth,
            height=0.82\linewidth,
            axis line style={black!70},
            tick style={black!70},
            tick label style={font=\small},
            label style={font=\small},
            grid=major,
            grid style={black!10},
            xmin=0, xmax=1,
            ymin=1.0, ymax=1.62,
            xlabel={Normalized reference coordinate},
            ylabel={Axial stretch},
            ]

            \addplot[stvkcolor, very thick, solid] coordinates {

                    (0,1.292022603) (0.0125,1.288107237) (0.025,1.284199377) (0.0375,1.280301145)
                    (0.05,1.276414835) (0.0625,1.27254292) (0.075,1.268688068) (0.0875,1.26485315)
                    (0.1,1.261041256) (0.1125,1.257255702) (0.125,1.253500049) (0.1375,1.249778109)
                    (0.15,1.246093962) (0.1625,1.242451961) (0.175,1.238856747) (0.1875,1.235313254)
                    (0.2,1.231826718) (0.2125,1.228402678) (0.225,1.225046979) (0.2375,1.221765772)
                    (0.25,1.218565502) (0.2625,1.2154529) (0.275,1.212434967) (0.2875,1.209518945)
                    (0.3,1.206712293) (0.3125,1.204022643) (0.325,1.201457757) (0.3375,1.199025473)
                    (0.35,1.196733636) (0.3625,1.194590036) (0.375,1.192602319) (0.3875,1.19077791)
                    (0.4,1.189123917) (0.4125,1.18764704) (0.425,1.186353474) (0.4375,1.185248817)
                    (0.45,1.18433798) (0.4625,1.183625106) (0.475,1.183113498) (0.4875,1.182805559)
                    (0.5,1.18270275) (0.5125,1.182805559) (0.525,1.183113498) (0.5375,1.183625106)
                    (0.55,1.18433798) (0.5625,1.185248817) (0.575,1.186353474) (0.5875,1.18764704)
                    (0.6,1.189123917) (0.6125,1.19077791) (0.625,1.192602319) (0.6375,1.194590036)
                    (0.65,1.196733636) (0.6625,1.199025473) (0.675,1.201457757) (0.6875,1.204022643)
                    (0.7,1.206712293) (0.7125,1.209518945) (0.725,1.212434967) (0.7375,1.2154529)
                    (0.75,1.218565502) (0.7625,1.221765772) (0.775,1.225046979) (0.7875,1.228402678)
                    (0.8,1.231826718) (0.8125,1.235313254) (0.825,1.238856747) (0.8375,1.242451961)
                    (0.85,1.246093962) (0.8625,1.249778109) (0.875,1.253500049) (0.8875,1.257255702)
                    (0.9,1.261041256) (0.9125,1.26485315) (0.925,1.268688068) (0.9375,1.27254292)
                    (0.95,1.276414835) (0.9625,1.280301145) (0.975,1.284199377) (0.9875,1.288107237)
                    (1,1.292022603)

            };

            \addplot[only marks, mark=o, mark size=1.8pt, stvkcolor, very thick] coordinates {
                    (0,1.29200660403754) (0.0625,1.27254988106044) (0.125,1.25350463368012) (0.1875,1.235320187458)
                    (0.25,1.21857123361885) (0.3125,1.20402355725688) (0.375,1.19259180145849) (0.4375,1.1852236343191)
                    (0.5,1.18267032053028) (0.5625,1.1852236343191) (0.625,1.19259180145849) (0.6875,1.20402355725688)
                    (0.75,1.21857123361885) (0.8125,1.235320187458) (0.875,1.25350463368012) (0.9375,1.27254988106044)
                    (1,1.29200660403754)
            };

            \addplot[neocolor, very thick, dashed] coordinates {

                    (0,1.563351168) (0.0125,1.547981747) (0.025,1.532858954) (0.0375,1.517987345)
                    (0.05,1.503371561) (0.0625,1.489016339) (0.075,1.474926531) (0.0875,1.46110712)
                    (0.1,1.447563234) (0.1125,1.434300173) (0.125,1.421323429) (0.1375,1.408638709)
                    (0.15,1.396251962) (0.1625,1.384169409) (0.175,1.372397567) (0.1875,1.360943284)
                    (0.2,1.349813767) (0.2125,1.339016609) (0.225,1.328559824) (0.2375,1.318451869)
                    (0.25,1.308701666) (0.2625,1.299318626) (0.275,1.290312656) (0.2875,1.281694161)
                    (0.3,1.273474037) (0.3125,1.265663651) (0.325,1.258274797) (0.3375,1.251319641)
                    (0.35,1.244810644) (0.3625,1.238760455) (0.375,1.233181789) (0.3875,1.228087274)
                    (0.4,1.223489271) (0.4125,1.219399686) (0.425,1.215829753) (0.4375,1.21278981)
                    (0.45,1.210289081) (0.4625,1.208335461) (0.475,1.206935315) (0.4875,1.206093321)
                    (0.5,1.205812335) (0.5125,1.206093321) (0.525,1.206935315) (0.5375,1.208335461)
                    (0.55,1.210289081) (0.5625,1.21278981) (0.575,1.215829753) (0.5875,1.219399686)
                    (0.6,1.223489271) (0.6125,1.228087274) (0.625,1.233181789) (0.6375,1.238760455)
                    (0.65,1.244810644) (0.6625,1.251319641) (0.675,1.258274797) (0.6875,1.265663651)
                    (0.7,1.273474037) (0.7125,1.281694161) (0.725,1.290312656) (0.7375,1.299318626)
                    (0.75,1.308701666) (0.7625,1.318451869) (0.775,1.328559824) (0.7875,1.339016609)
                    (0.8,1.349813767) (0.8125,1.360943284) (0.825,1.372397567) (0.8375,1.384169409)
                    (0.85,1.396251962) (0.8625,1.408638709) (0.875,1.421323429) (0.8875,1.434300173)
                    (0.9,1.447563234) (0.9125,1.46110712) (0.925,1.474926531) (0.9375,1.489016339)
                    (0.95,1.503371561) (0.9625,1.517987345) (0.975,1.532858954) (0.9875,1.547981747)
                    (1,1.563351168)

            };

            \addplot[only marks, mark=square, mark size=1.6pt, neocolor, very thick] coordinates {
                    (0,1.56333993492981) (0.0625,1.48902424248005) (0.125,1.42133158527881) (0.1875,1.3609568105276)
                    (0.25,1.30871915700799) (0.3125,1.26567915439536) (0.375,1.23317595838085) (0.4375,1.21273656114324)
                    (0.5,1.20572858151832) (0.5625,1.21273656114324) (0.625,1.23317595838085) (0.6875,1.26567915439536)
                    (0.75,1.30871915700799) (0.8125,1.3609568105276) (0.875,1.42133158527881) (0.9375,1.48902424248005)
                    (1,1.56333993492981)
            };

            \addplot[ogdencolor, very thick, dotted] coordinates {

                    (0,1.407291377) (0.0125,1.400084622) (0.025,1.392887625) (0.0375,1.385704467)
                    (0.05,1.378539549) (0.0625,1.371397606) (0.075,1.364283733) (0.0875,1.357203399)
                    (0.1,1.350162472) (0.1125,1.343167241) (0.125,1.336224433) (0.1375,1.329341236)
                    (0.15,1.322525321) (0.1625,1.315784857) (0.175,1.309128531) (0.1875,1.302565564)
                    (0.2,1.296105722) (0.2125,1.289759325) (0.225,1.283537251) (0.2375,1.277450939)
                    (0.25,1.271512374) (0.2625,1.265734076) (0.275,1.260129074) (0.2875,1.254710868)
                    (0.3,1.249493378) (0.3125,1.244490887) (0.325,1.239717957) (0.3375,1.235189336)
                    (0.35,1.230919846) (0.3625,1.226924251) (0.375,1.223217117) (0.3875,1.21981264)
                    (0.4,1.216724477) (0.4125,1.213965557) (0.425,1.211547889) (0.4375,1.209482369)
                    (0.45,1.207778594) (0.4625,1.206444687) (0.475,1.205487139) (0.4875,1.204910689)
                    (0.5,1.204718216) (0.5125,1.204910689) (0.525,1.205487139) (0.5375,1.206444687)
                    (0.55,1.207778594) (0.5625,1.209482369) (0.575,1.211547889) (0.5875,1.213965557)
                    (0.6,1.216724477) (0.6125,1.21981264) (0.625,1.223217117) (0.6375,1.226924251)
                    (0.65,1.230919846) (0.6625,1.235189336) (0.675,1.239717957) (0.6875,1.244490887)
                    (0.7,1.249493378) (0.7125,1.254710868) (0.725,1.260129074) (0.7375,1.265734076)
                    (0.75,1.271512374) (0.7625,1.277450939) (0.775,1.283537251) (0.7875,1.289759325)
                    (0.8,1.296105722) (0.8125,1.302565564) (0.825,1.309128531) (0.8375,1.315784857)
                    (0.85,1.322525321) (0.8625,1.329341236) (0.875,1.336224433) (0.8875,1.343167241)
                    (0.9,1.350162472) (0.9125,1.357203399) (0.925,1.364283733) (0.9375,1.371397606)
                    (0.95,1.378539549) (0.9625,1.385704467) (0.975,1.392887625) (0.9875,1.400084622)
                    (1,1.407291377)

            };

            \addplot[only marks, mark=triangle, mark size=2.2pt, ogdencolor, very thick] coordinates {
                    (0,1.4072772924352) (0.0625,1.37140478797975) (0.125,1.33623061893553) (0.1875,1.30257577275106)
                    (0.25,1.27152386263514) (0.3125,1.24449837854182) (0.375,1.22320738430694) (0.4375,1.20944311691866)
                    (0.5,1.20466213595626) (0.5625,1.20944311691866) (0.625,1.22320738430694) (0.6875,1.24449837854182)
                    (0.75,1.27152386263514) (0.8125,1.30257577275106) (0.875,1.33623061893553) (0.9375,1.37140478797975)
                    (1,1.4072772924352)
            };

            \end{axis}
        \end{tikzpicture}
        \caption{}
        \label{fig:elastic-catenary-stretch}
    \end{subfigure}
    \caption{Elastic-catenary benchmark at $qL_0/(E A_0)=0.80$.  (a) Deformed centerlines and (b) axial-stretch distributions.  Lines denote the independent force-equilibrium solutions, and open symbols denote the IGA results.}
    \label{fig:elastic-catenary}
\end{figure}

We further investigate IGA calculations with three different dimensionless distributed loads $qL_0/(E A_0)$: $0.01$, $0.1$, and $0.80$.
For the spatial discretization, we use $16$ cubic NURBS elements.
Figure~\ref{fig:elastic-catenary-load-sweep} compares the normalized midpoint displacement obtained from the IGA calculations with the exact equilibrium solutions over the prescribed load range.  
Across these nine calculations, the IGA solutions show good agreement with the exact equilibrium solutions, with a maximum absolute difference of $2.57\times10^{-6}$ in the normalized midpoint sag.
Figure~\ref{fig:elastic-catenary-centerline} compares the deformed centerlines at $qL_0/(E A_0)=0.80$.  
The SVK, neo-Hookean, and  Ogden models predict normalized midpoint sags of $0.31$, $0.40$, and $0.36$, respectively. 
The IGA centerlines for all three material models show good agreement with the corresponding exact equilibrium solutions. 
The separation among the three centerlines demonstrates the influence of the constitutive law on the equilibrium configuration under a large distributed load.
Figure~\ref{fig:elastic-catenary-stretch} shows the corresponding nonuniform axial-stretch distributions.  
The IGA solutions agree well with the exact equilibrium solutions for all three models.

\subsection{Uniaxial prestrain}
To verify the proposed cable-prestrain formulation in Sec.~\ref{s:cable-prestrain}, we consider two descriptions of the same straight, incompressible cable under uniaxial tension: explicit stretch and prestrain.  
The cable has a natural length $L_\mathrm{nat}=1.0\,\mathrm{m}$, a natural cross-sectional radius $r_\mathrm{nat}=0.01\,\mathrm{m}$, and a natural cross-sectional area $A_\mathrm{nat}=\pi r_\mathrm{nat}^2$.
In the explicitly stretched cable, we use the stress-free configuration as its analysis reference state, with $\lambda_\mathrm{pre}=1$, $L_0=1.0\,\mathrm{m}$, and $r_0=r_\mathrm{nat}$.
In the prestrained case, we prescribe $\lambda_\mathrm{pre}=1.1$ and use an analysis reference length of $L_0=1.1\,\mathrm{m}$.
To preserve the natural material volume, we reduce the reference area of the prestrained cable according to Eq.~\eqref{eq:cable-prestrain-area}, which gives the reference radius $r_0=r_\mathrm{nat}/\sqrt{\lambda_\mathrm{pre}}$.
In this benchmark, both cases use the Ogden model with $E = 1\,\mathrm{MPa}$ and $\alpha=4$ and are discretized with one cubic NURBS element.

To compare the two descriptions at common loading states, we prescribe the same values of the total cable tension $T$ and report the load as the dimensionless quantity $T/(E A_\mathrm{nat})$. 
The effective material stretch, current area, and additional elongation from each analysis reference state are defined as $\lambda_\mathrm{eff}=L/L_\mathrm{nat}$, $A=A_\mathrm{nat}/\lambda_\mathrm{eff}$, and $\Delta L=L-L_0$, respectively, where $L$ is the current cable length.
Although the geometric stretch of the prestrained case relative to the analysis reference state is unity, the effective stretch $\lambda_\mathrm{eff}=\lambda_\mathrm{pre}>1$ produces a nonzero initial stress and cable tension, which we balance with an equivalent initial axial load to maintain the prescribed reference configuration with zero tip displacement.

\begin{figure}[!t]
    \centering
    \begin{subfigure}[b]{0.48\textwidth}
        \centering
        \begin{tikzpicture}
            \begin{axis}[
            width=\linewidth,
            height=0.82\linewidth,
            axis line style={black!70},
            tick style={black!70},
            tick label style={font=\small},
            label style={font=\small},
            grid=major,
            grid style={black!10},
            legend style={font=\footnotesize, draw=none, fill=none,
                at={(0.01,0.99)}, anchor=north west,
                legend columns=1, cells={anchor=west}, row sep=-1pt},
            xmin=-0.01, xmax=0.51,
            ymin=0, ymax=0.52,
            xlabel={Additional elongation (m)},
            ylabel={$T/(E A_\mathrm{nat})$},
            ]
            \addlegendimage{stvkcolor, very thick}
            \addlegendentry{Exact explicit stretch}
            \addlegendimage{only marks, mark=o, mark size=1.8pt,
                stvkcolor, very thick}
            \addlegendentry{IGA explicit stretch}
            \addlegendimage{ogdencolor, very thick}
            \addlegendentry{Exact prestrain}
            \addlegendimage{only marks, mark=triangle, mark size=2.2pt,
                ogdencolor, very thick}
            \addlegendentry{IGA prestrain}
            \addplot[stvkcolor, very thick] coordinates {
                    (0,0) (0.0100486526233,0.01) (0.0201891174742,0.02) (0.0304129527727,0.03) (0.0407115030642,0.04)
                    (0.0510759706023,0.05) (0.0614974870257,0.06) (0.0719671837695,0.07) (0.0824762597612,0.08) (0.0930160451125,0.09)
                    (0.103578059723,0.1) (0.114154065944,0.11) (0.124736114685,0.12) (0.135316584613,0.13) (0.14588821428,0.14)
                    (0.156444127282,0.15) (0.166977850665,0.16) (0.177483326997,0.17) (0.187954920599,0.18) (0.19838741851,0.19)
                    (0.208776026834,0.2) (0.219116363088,0.21) (0.229404445212,0.22) (0.239636677848,0.23) (0.249809836471,0.24)
                    (0.259921049895,0.25) (0.269967781645,0.26) (0.279947810607,0.27) (0.289859211321,0.28) (0.299700334233,0.29)
                    (0.309469786149,0.3) (0.319166411114,0.31) (0.328789271878,0.32) (0.338337632065,0.33) (0.347810939149,0.34)
                    (0.357208808297,0.35) (0.366531007123,0.36) (0.375777441353,0.37) (0.384948141434,0.38) (0.394043250049,0.39)
                    (0.403063010528,0.4) (0.412007756127,0.41) (0.420877900138,0.42) (0.429673926779,0.43) (0.438396382848,0.44)
                    (0.447045870072,0.45) (0.455623038114,0.46) (0.464128578208,0.47) (0.472563217357,0.48) (0.48092771307,0.49)
                    (0.489222848593,0.5)
            };
            \addplot[only marks, mark=o, mark size=1.8pt,
                stvkcolor, very thick] coordinates {
                    (0.10357806,0.10) (0.15644413,0.15) (0.20877603,0.20)
                    (0.25992105,0.25) (0.30946979,0.30) (0.35720881,0.35)
                    (0.40306301,0.40) (0.44704587,0.45) (0.48922285,0.50)
            };
            \addplot[ogdencolor, very thick] coordinates {
                    (0,0.0966141998497) (0.00532924911331,0.101656522352) (0.01066171076,0.106698844853) (0.0159963621383,0.111741167355) (0.0213322009046,0.116783489857)
                    (0.0266682463533,0.121825812359) (0.0320035404817,0.126868134861) (0.037337148938,0.131910457363) (0.0426681618538,0.136952779865) (0.0479956945655,0.141995102367)
                    (0.0533188882239,0.147037424869) (0.0586369102984,0.15207974737) (0.0639489549768,0.157122069872) (0.0692542434675,0.162164392374) (0.0745520242064,0.167206714876)
                    (0.0798415729751,0.172249037378) (0.0851221929343,0.17729135988) (0.0903932145781,0.182333682382) (0.0956539956149,0.187376004884) (0.100903920779,0.192418327385)
                    (0.106142401582,0.197460649887) (0.111368876001,0.202502972389) (0.116582808119,0.207545294891) (0.12178368772,0.212587617393) (0.126971029833,0.217629939895)
                    (0.132144374249,0.222672262397) (0.137303284998,0.227714584899) (0.1424473498,0.2327569074) (0.147576179492,0.237799229902) (0.152689407435,0.242841552404)
                    (0.157786688902,0.247883874906) (0.162867700457,0.252926197408) (0.167932139319,0.25796851991) (0.172979722725,0.263010842412) (0.178010187285,0.268053164914)
                    (0.183023288333,0.273095487415) (0.188018799288,0.278137809917) (0.192996511007,0.283180132419) (0.19795623115,0.288222454921) (0.202897783548,0.293264777423)
                    (0.207821007582,0.298307099925) (0.212725757567,0.303349422427) (0.217611902149,0.308391744929) (0.222479323716,0.313434067431) (0.227327917815,0.318476389932)
                    (0.23215759259,0.323518712434) (0.236968268224,0.328561034936) (0.241759876405,0.333603357438) (0.2465323598,0.33864567994) (0.251285671548,0.343688002442)
                    (0.256019774764,0.348730324944) (0.260734642062,0.353772647446) (0.26543025509,0.358814969947) (0.270106604084,0.363857292449) (0.274763687435,0.368899614951)
                    (0.279401511268,0.373941937453) (0.284020089046,0.378984259955) (0.288619441174,0.384026582457) (0.293199594633,0.389068904959) (0.297760582616,0.394111227461)
                    (0.302302444184,0.399153549962) (0.306825223937,0.404195872464) (0.311328971694,0.409238194966) (0.315813742187,0.414280517468) (0.320279594772,0.41932283997)
                    (0.324726593145,0.424365162472) (0.32915480508,0.429407484974) (0.333564302167,0.434449807476) (0.33795515957,0.439492129977) (0.342327455793,0.444534452479)
                    (0.346681272454,0.449576774981) (0.351016694076,0.454619097483) (0.355333807881,0.459661419985) (0.359632703593,0.464703742487) (0.363913473261,0.469746064989)
                    (0.368176211073,0.474788387491) (0.372421013197,0.479830709992) (0.376647977617,0.484873032494) (0.380857203979,0.489915354996) (0.385048793454,0.494957677498)
                    (0.389222848593,0.5)
            };
            \addplot[only marks, mark=triangle, mark size=2.2pt,
                ogdencolor, very thick] coordinates {
                    (0.00357806,0.10) (0.05644413,0.15) (0.10877603,0.20)
                    (0.15992105,0.25) (0.20946979,0.30) (0.25720881,0.35)
                    (0.30306301,0.40) (0.34704587,0.45) (0.38922285,0.50)
            };
            \end{axis}
        \end{tikzpicture}
        \caption{}
        \label{fig:prestrain-tension-reference}
    \end{subfigure}
    \hfill
    \begin{subfigure}[b]{0.48\textwidth}
        \centering
        \begin{tikzpicture}
            \begin{axis}[
            width=\linewidth,
            height=0.82\linewidth,
            axis line style={black!70},
            tick style={black!70},
            tick label style={font=\small},
            label style={font=\small},
            grid=major,
            grid style={black!10},
            legend style={font=\footnotesize, draw=none, fill=none,
                at={(0.01,0.99)}, anchor=north west,
                legend columns=1, cells={anchor=west}, row sep=-1pt},
            xmin=0, xmax=0.41,
            ymin=0, ymax=0.52,
            xlabel={Effective logarithmic strain},
            ylabel={$T/(E A_\mathrm{nat})$},
            ]
            \addlegendimage{black!75, very thick}
            \addlegendentry{Analytical}
            \addlegendimage{only marks, mark=o, mark size=1.8pt,
                stvkcolor, very thick}
            \addlegendentry{IGA explicit stretch}
            \addlegendimage{only marks, mark=triangle, mark size=2.2pt,
                ogdencolor, very thick}
            \addlegendentry{IGA prestrain}
            \addplot[black!75, very thick, domain=0:0.405, samples=101]
                {((exp(3*x)-exp(-3*x))/6)};
            \addplot[only marks, mark=o, mark size=1.8pt,
                stvkcolor, very thick] coordinates {
                    (0.0985576827719,0.10) (0.145349891968,0.15) (0.189608302197,0.20)
                    (0.231049060270,0.25) (0.269622314826,0.30) (0.305430245212,0.35)
                    (0.338657711017,0.40) (0.369524147216,0.45) (0.398254406707,0.50)
            };
            \addplot[only marks, mark=triangle, mark size=2.2pt,
                ogdencolor, very thick] coordinates {
                    (0.0985576827719,0.10) (0.145349891968,0.15) (0.189608302197,0.20)
                    (0.231049060270,0.25) (0.269622314826,0.30) (0.305430245212,0.35)
                    (0.338657711017,0.40) (0.369524147216,0.45) (0.398254406707,0.50)
            };
            \end{axis}
        \end{tikzpicture}
        \caption{}
        \label{fig:prestrain-tension-effective}
    \end{subfigure}
    \caption{Uniaxial verification of the multiplicative cable prestrain using the Ogden model and volume-preserving cross-sectional dimensions. (a) Total axial force, normalized by $E A_\mathrm{nat}$, versus additional elongation from each analysis reference state.  At each common force, the prestrained cable requires $0.1\,\mathrm{m}$ less additional elongation. (b) The same normalized axial force plotted against the effective logarithmic strain.  The coincident markers show that the two descriptions give the same effective stretch at the same total force.  Solid lines denote analytical relations; open circles and triangles denote the IGA solutions for the explicit stretch case ($\lambda_\mathrm{pre}=1$) and the prestrain case ($\lambda_\mathrm{pre}=1.1$), respectively.}
    \label{fig:prestrain-tension}
\end{figure}
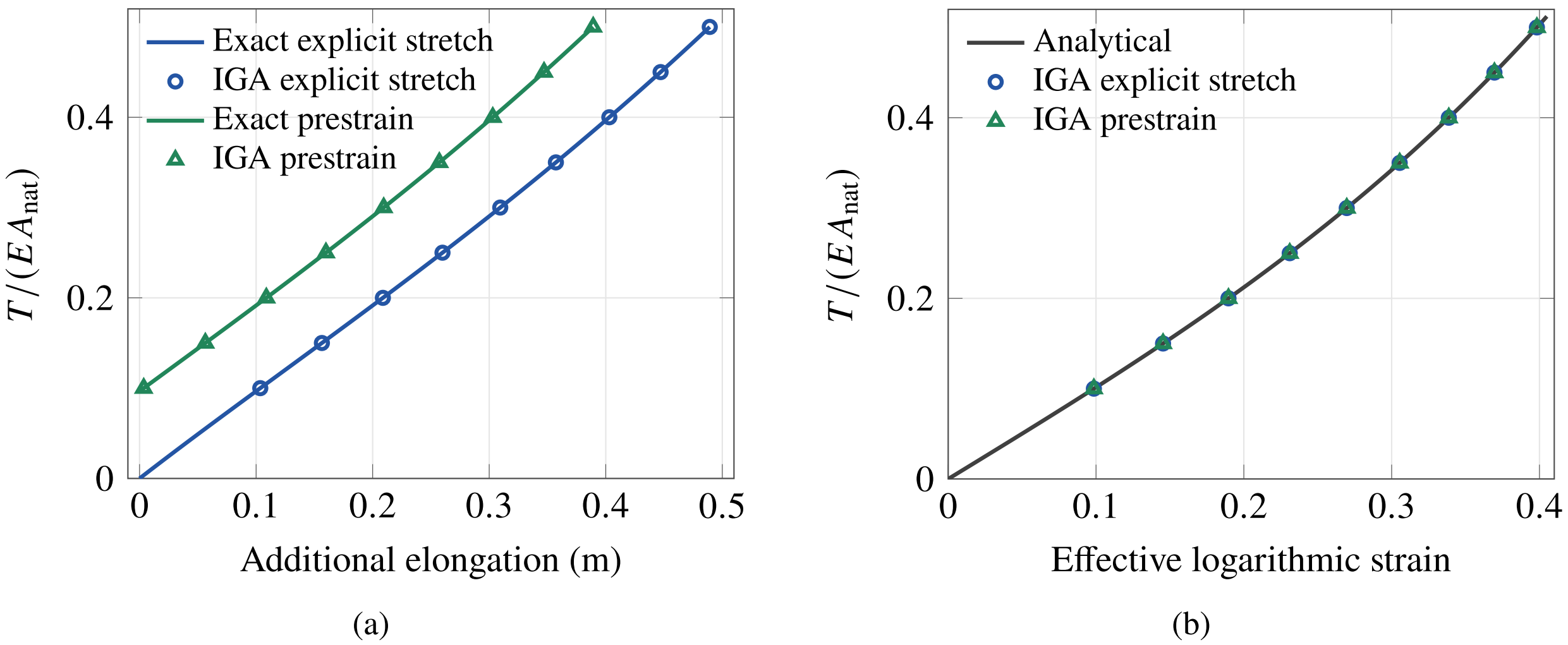

Figure~\ref{fig:prestrain-tension-reference} compares the additional elongations as the normalized total force increases from $0.1$ to $0.5$ and demonstrates that the IGA solutions for both reference descriptions agree well with the corresponding analytical relations.  
At every common force level, the two descriptions produce the same current length, effective stretch, and current area, while the prestrained cable requires $0.1\,\mathrm{m}$ less additional elongation.  
At the final load, both descriptions give $L=1.49\,\mathrm{m}$ and $A/A_\mathrm{nat}=0.67$, whereas their additional elongations are $0.49\,\mathrm{m}$ and $0.39\,\mathrm{m}$ for the stress-free and prestrained cases, respectively.
Figure~\ref{fig:prestrain-tension-effective} shows the same normalized total force as a function of the effective logarithmic strain $\ln\lambda_\mathrm{eff}$.  
The obtained IGA solutions agree well with the analytical Ogden relation to near machine precision in the effective stretch, thereby demonstrating the mechanical equivalence between the prescribed-prestrain description and the stress-free cable extended to the same current configuration.

\subsection{Transverse vibration}
To verify the dynamic response of the prestrained cable formulation, we consider a straight cable aligned with the global $x$-axis.  
Its stress-free configuration has length $L_\mathrm{nat}=1.0\,\mathrm{m}$, radius $r_\mathrm{nat}=0.01\,\mathrm{m}$, and area $A_\mathrm{nat}=\pi r_\mathrm{nat}^2$.  
We define the analysis reference configuration with $L_0=1.1\,\mathrm{m}$ and prescribe $\lambda_\mathrm{pre}=1.1$.  
To preserve the natural material volume, we set $A_0=A_\mathrm{nat}/1.1$ and $r_0=r_\mathrm{nat}/\sqrt{1.1}$.  
The cable uses $\rho=1000\,\mathrm{kg/m^3}$ and the  Ogden parameters $E =1\,\mathrm{MPa}$ and $\alpha=4$.  
We fix the axial and transverse displacements at both endpoints, constrain the out-of-plane displacement along the cable, and disable damping, gravity, and external loading.
For the temporal discretization, we use the generalized-$\alpha$ method with $\rho_\infty=1$.

The geometric stretch relative to the reference configuration is initially $\lambda=1.0$, whereas the prescribed prestrain produces the effective stretch $\lambda_\mathrm{eff}=1.1$ and the corresponding initial tension.  
We prescribe the initial transverse displacement in the fundamental mode as $u_y(s,0)=c_1\,L_0\sin(\pi s/L_0)$ with zero initial velocity and $c_1 = 10^{-4}$.
Let $T_0$ denote the uniform initial tension generated by the prestrain. 
Under the small-amplitude approximation, we linearize the transverse motion about the uniformly tensioned reference state and neglect vibration-induced changes in the axial tension.
Then the corresponding fixed--fixed fundamental frequency and analytical midpoint response are given by
\begin{equation}
    f_1=\frac{1}{2L_0}\sqrt{\frac{T_0}{\rho A_0}}\text{ ,}
    \qquad
    u_y\!\left(\frac{L_0}{2},t\right)=c_1\,L_0\cos(2\pi f_1t)\text{ .}
    \label{eq:prestrain-vibration-exact}
\end{equation}

\begin{figure}[!t]
    \centering
    \begin{subfigure}[b]{0.33\textwidth}
        \centering
        \begin{tikzpicture}
        \begin{axis}[
            xlabel shift=-3pt,
            ylabel shift=-3pt,
            width=1.0\linewidth,
            height=1.2\linewidth,
            xmode=log,
            ymode=log,
            log basis x=2,
            x dir=reverse,
            axis line style={black!70},
            tick style={black!70},
            tick label style={font=\small},
            label style={font=\small},
            xmajorgrids=true,
            ymajorgrids=true,
            xminorgrids=false,
            yminorgrids=false,
            major grid style={black!10},
            xmin=5e-5, xmax=5.3e-3,
            ymin=1e-10, ymax=1e-5,
            xtick={0.004,0.002,0.001,0.0005,0.00025,0.000125,0.0000625},
            xticklabels={
                $4\!\times\!10^{-3}$,
                {},
                {},
                $5\!\times\!10^{-4}$,
                {},
                {},
                $6.25\!\times\!10^{-5}$
            },
            ytick={1e-10,1e-9,1e-8,1e-7,1e-6,1e-5},
            yticklabels={$10^{-10}$,$10^{-9}$,$10^{-8}$,$10^{-7}$,$10^{-6}$,$10^{-5}$},
            minor y tick num=0,
            minor tick style={draw=none},
            xlabel={$\Delta t$ (s)},
            ylabel={$L^2$ error},
        ]
        \addplot[ogdencolor, very thick, solid, mark=o, mark size=1.8pt]
            coordinates {
                (0.004,3.573283295806917e-06)
                (0.002,8.741365217175697e-07)
                (0.001,2.172980527724787e-07)
                (0.0005,5.424440947636637e-08)
                (0.00025,1.355376049612416e-08)
                (0.000125,3.385654178304898e-09)
                (6.25e-05,8.439124755321735e-10)
            };
        \addplot[black!50, dashed]
            coordinates {(0.004,1.786641647903459e-06) (6.25e-05,4.361918085701803e-10)}
            node[pos=0.85, sloped, below=2pt, inner sep=0pt, font=\small] {$O(\Delta t^2)$};
        \end{axis}
        \end{tikzpicture}
        \caption{}
        \label{f:prestrain-vibration-temporal-convergence}
    \end{subfigure}
    \hspace{0.04\textwidth}
    \begin{subfigure}[b]{0.33\textwidth}
        \centering
        \begin{tikzpicture}
        \begin{axis}[
            xlabel shift=-3pt,
            ylabel shift=-3pt,
            width=1.0\linewidth,
            height=1.20\linewidth,
            xmode=log,
            ymode=log,
            log basis x=2,
            axis line style={black!70},
            tick style={black!70},
            tick label style={font=\small},
            label style={font=\small},
            xmajorgrids=true,
            ymajorgrids=true,
            xminorgrids=false,
            yminorgrids=false,
            major grid style={black!10},
            xmin=3.65, xmax=72,
            ymin=6e-14, ymax=4e-5,
            xtick={2,4,8,16,32,64},
            xticklabels={2,4,8,16,32,64},
            ytick={1e-12,1e-10,1e-8,1e-6,1e-4},
            yticklabels={$10^{-12}$,$10^{-10}$,$10^{-8}$,$10^{-6}$,$10^{-4}$},
            minor y tick num=0,
            minor tick style={draw=none},
            xlabel={Number of elements},
            ylabel={$L^2$ error},
            legend style={font=\small, draw=none, fill=none,
                at={(0.03,0.03)}, anchor=south west,
                cells={anchor=west}, row sep=-1pt},
        ]
        \addplot[ogdencolor, very thick, solid, mark=o, mark size=1.8pt]
            coordinates {
                (4,3.894562621089176e-06)
                (8,9.845352280393235e-07)
                (16,2.468148663706456e-07)
                (32,6.174628644079266e-08)
                (64,1.543923228782682e-08)
            };
        \addlegendentry{$p=1$}
        \addplot[ogdencolor, very thick, solid, mark=square, mark size=1.6pt]
            coordinates {
                (4,2.412615812861126e-07)
                (8,2.525545001892252e-08)
                (16,2.998912346051483e-09)
                (32,3.698748101162972e-10)
                (64,4.60780035236091e-11)
            };
        \addlegendentry{$p=2$}
        \addplot[ogdencolor, very thick, solid, mark=triangle, mark size=2.2pt]
            coordinates {
                (4,4.950851284144485e-08)
                (8,2.780526758390104e-09)
                (16,1.68897117026922e-10)
                (32,1.046531944007338e-11)
                (64,6.526714550725568e-13)
            };
        \addlegendentry{$p=3$}
        \addplot[black!50, dashed, forget plot]
            coordinates {(16,1.234074331853228e-07) (64,7.712964574082676e-09)}
            node[pos=0.8, sloped, below=2pt, inner sep=0pt, font=\small] {$O(h^2)$};
        \addplot[black!50, dashed, forget plot]
            coordinates {(16,1.499456173025742e-09) (64,2.342900270352721e-11)}
            node[pos=0.8, sloped, below=2pt, inner sep=0pt, font=\small] {$O(h^3)$};
        \addplot[black!50, dashed, forget plot]
            coordinates {(16,8.444855851346099e-11) (64,3.29877181693207e-13)}
            node[pos=0.8, sloped, below=2pt, inner sep=0pt, font=\small] {$O(h^4)$};
        \end{axis}
        \end{tikzpicture}
        \caption{}
        \label{f:prestrain-vibration-spatial-convergence}
    \end{subfigure}
    \caption{Displacement convergence for the transverse-vibration benchmark using the Ogden model.  (a) Temporal $L^2$ error with 32 cubic NURBS elements, evaluated at $t=2\,\mathrm{s}$.  The gray dashed line indicates $O(\Delta t^2)$.  (b) Spatial $L^2$ error at $t=0.01\,\mathrm{s}$ with $\Delta t=1.953125\times10^{-6}\,\mathrm{s}$.  The gray dashed lines indicate $O(h^{p+1})$.}
\end{figure}
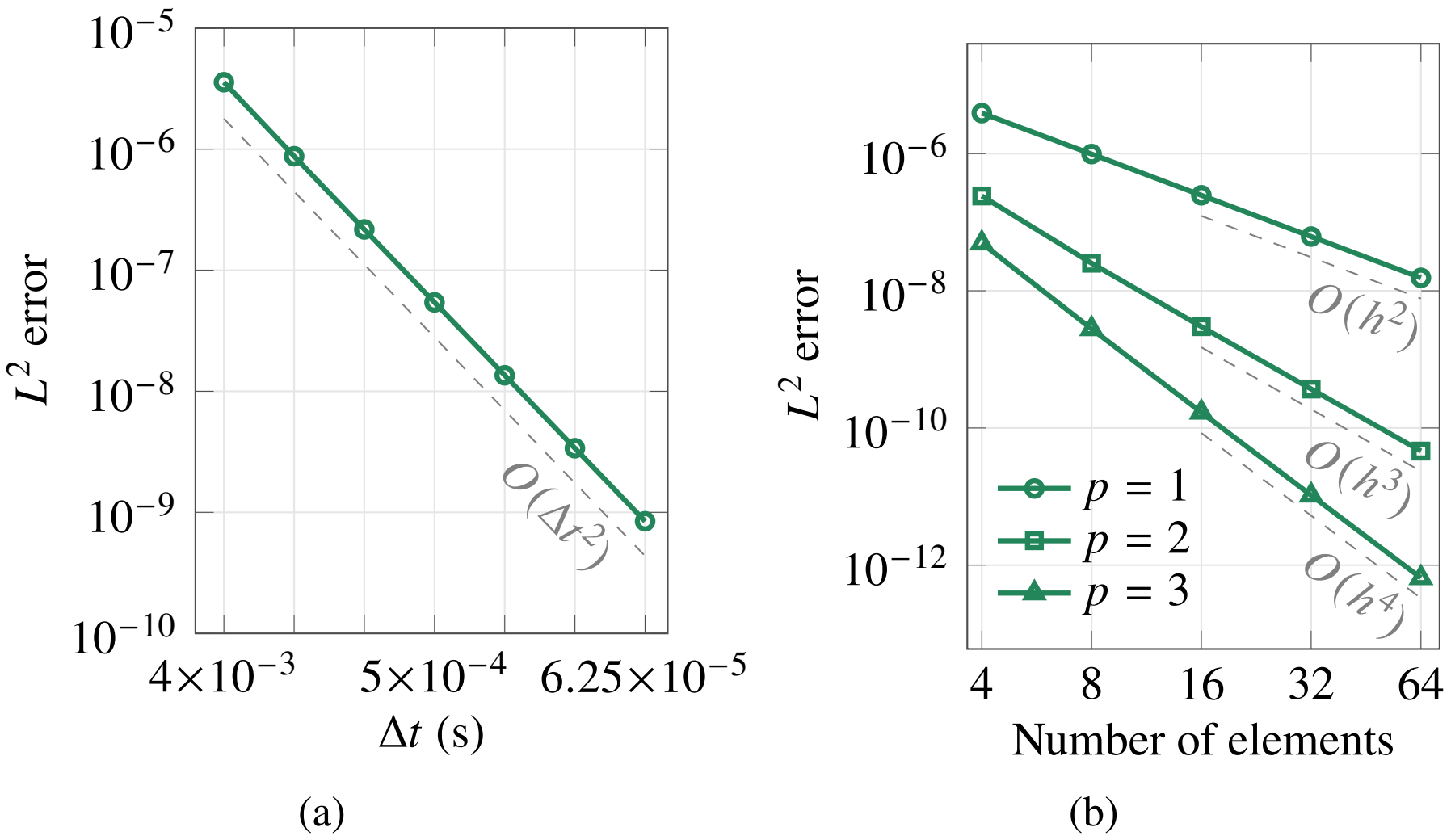

To assess the convergence of dynamic responses of the developed prestrained cable formulation, we perform both temporal and spatial convergence tests.
Because the analytical response is based on a small-amplitude linearization, we use the solution at the finest refinement level as the reference to assess the discretization errors of the nonlinear IGA solutions.
For temporal convergence, we use $32$ cubic NURBS elements and evaluate the displacement error at $t =2\, \mathrm{s}$.
The global $L^2$ displacement errors shown in Figure~\ref{f:prestrain-vibration-temporal-convergence} demonstrate the second-order accuracy of the generalized-$\alpha$ method described in Sec.~\ref{s:cable-time-integration}.
For spatial convergence, we use a fixed time-step size of $\Delta t = 1.953125\times10^{-6}\, \mathrm{s}$ and evaluate the displacement error at $t=0.01\,\mathrm{s}$.
Figure~\ref{f:prestrain-vibration-spatial-convergence} demonstrates the convergence rate of $O(h^{p+1})$ under $h$-refinement for a given $p$.

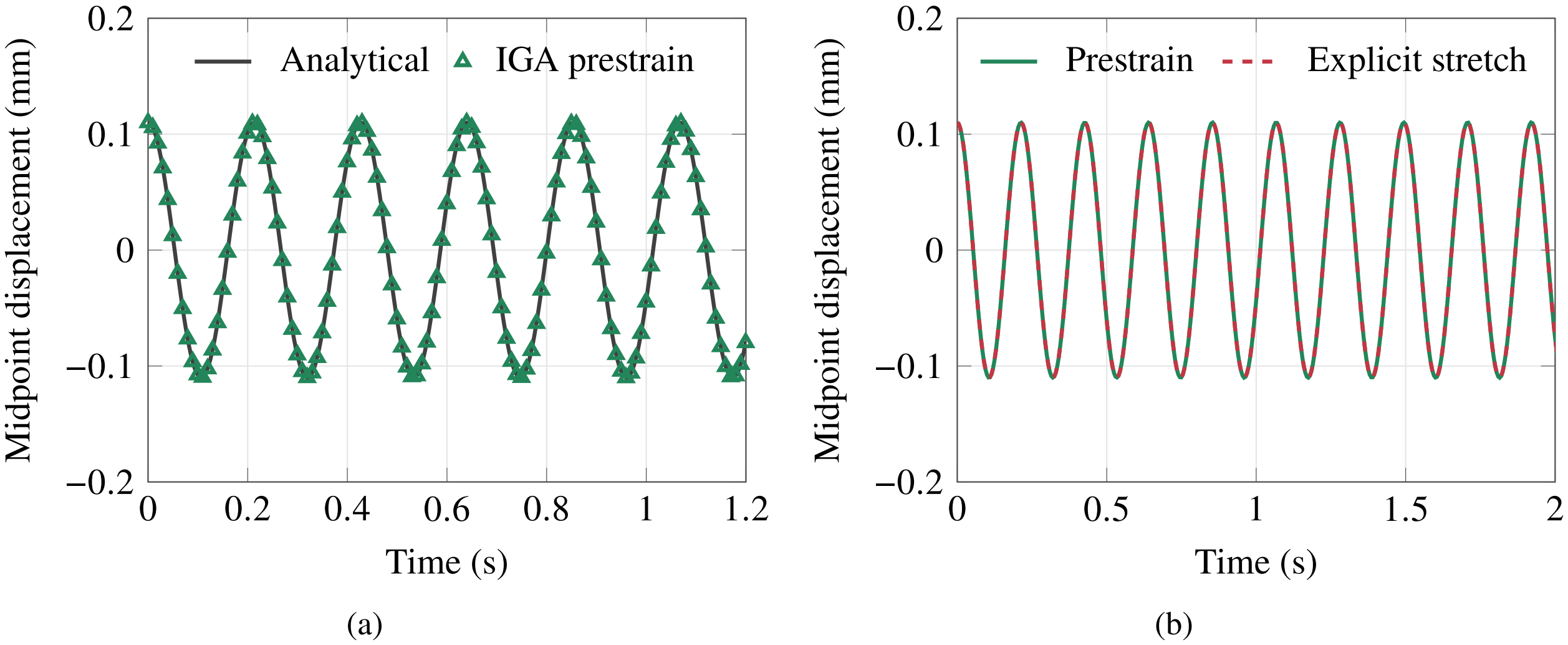
\begin{figure}[!t]
    \centering
    \begin{subfigure}[b]{0.48\textwidth}
        \centering
        \begin{tikzpicture}
            \begin{axis}[
            width=\linewidth,
            height=0.82\linewidth,
            axis line style={black!70},
            tick style={black!70},
            tick label style={font=\small},
            label style={font=\small},
            grid=major,
            grid style={black!10},
            legend style={font=\small, draw=none, fill=none,
                at={(0.50,0.97)}, anchor=north,
                legend columns=2, column sep=6pt},
            xmin=0, xmax=1.2,
            ymin=-0.20, ymax=0.20,
            xlabel={Time (s)},
            ylabel={Midpoint displacement (mm)},
            ]
            \addplot[black!75, very thick] coordinates {
                (0.0000,0.11) (0.0025,0.109702152033) (0.0050,0.108810221102) (0.0075,0.107329037386) (0.0100,0.105266622113)
                    (0.0125,0.102634144123) (0.0150,0.0994458593837) (0.0175,0.0957190337887) (0.0200,0.0914738496545) (0.0225,0.086733296426)
                    (0.0250,0.0815230461785) (0.0275,0.0758713145929) (0.0300,0.0698087081558) (0.0325,0.0633680584127) (0.0350,0.0565842441715)
                    (0.0375,0.0494940026193) (0.0400,0.0421357303747) (0.0425,0.0345492755547) (0.0450,0.0267757219803) (0.0475,0.01885716669)
                    (0.0500,0.0108364919677) (0.0525,0.00275713311608) (0.0550,-0.00533715676267) (0.0575,-0.0134025437088) (0.0600,-0.021395350284)
                    (0.0625,-0.029272292103) (0.0650,-0.0369907122365) (0.0675,-0.0445088122163) (0.0700,-0.0517858783916) (0.0725,-0.0587825024102)
                    (0.0750,-0.0654607946314) (0.0775,-0.0717845893139) (0.0800,-0.077719640469) (0.0825,-0.083233807316) (0.0850,-0.088297228339)
                    (0.0875,-0.0928824829986) (0.0900,-0.0969647402261) (0.0925,-0.100521892894) (0.0950,-0.103534677535) (0.0975,-0.105986778662)
                    (0.1000,-0.107864917124) (0.1025,-0.109158922017) (0.1050,-0.109861785763) (0.1075,-0.109969702063) (0.1100,-0.109482086503)
                    (0.1125,-0.108401579727) (0.1150,-0.10673403313) (0.1175,-0.104488477172) (0.1200,-0.101677072477) (0.1225,-0.0983150439752)
                    (0.1250,-0.0944205984552) (0.1275,-0.0900148259657) (0.1300,-0.0851215856043) (0.1325,-0.0797673763112) (0.1350,-0.0739811933654)
                    (0.1375,-0.0677943713638) (0.1400,-0.0612404145312) (0.1425,-0.0543548152805) (0.1450,-0.0471748620072) (0.1475,-0.0397394371564)
                    (0.1500,-0.0320888066587) (0.1525,-0.0242644018731) (0.1550,-0.0163085952187) (0.1575,-0.00826447071099) (0.1600,-0.000175590643207)
                    (0.1625,0.00791424032124) (0.1650,0.0159612123694) (0.1675,0.0239217477875) (0.1700,0.0317527369517) (0.1725,0.0394117717859)
                    (0.1750,0.0468573754179) (0.1775,0.0540492267949) (0.1800,0.0609483790385) (0.1825,0.0675174703582) (0.1850,0.0737209263815)
                    (0.1875,0.0795251528034) (0.1900,0.084898717314) (0.1925,0.0898125198177) (0.1950,0.094239950022) (0.1975,0.0981570315433)
                    (0.2000,0.10154255175) (0.2025,0.104378176635) (0.2050,0.106648550107) (0.2075,0.108341377145) (0.2100,0.109447490384)
                    (0.2125,0.109960899758) (0.2150,0.109878824941) (0.2175,0.109201710404) (0.2200,0.107933223003) (0.2225,0.106080232128)
                    (0.2250,0.103652772498) (0.2275,0.100663989821) (0.2300,0.0971300696024) (0.2325,0.0930701494969) (0.2350,0.0885062156669)
                    (0.2375,0.0834629837198) (0.2400,0.0779677648628) (0.2425,0.0720503180005) (0.2450,0.0657426885789) (0.2475,0.0590790350453)
                    (0.2500,0.0520954438662) (0.2525,0.0448297341041) (0.2550,0.0373212526114) (0.2575,0.0296106609509) (0.2600,0.0217397151963)
                    (0.2625,0.0137510398057) (0.2650,0.00568789679223) (0.2675,-0.00240604855757) (0.2700,-0.0104869641497) (0.2725,-0.0185110884517)
                    (0.2750,-0.0264349674797) (0.2775,-0.0342156901199) (0.2800,-0.04181112051) (0.2825,-0.0491801262227) (0.2850,-0.0562828010149)
                    (0.2875,-0.0630806809365) (0.2900,-0.0695369526291) (0.2925,-0.0756166526854) (0.2950,-0.0812868569907) (0.2975,-0.086516859021)
                    (0.3000,-0.0912783361312) (0.3025,-0.0955455029345) (0.3050,-0.0992952509408) (0.3075,-0.102507273699) (0.3100,-0.105164176763)
                    (0.3125,-0.107251571896) (0.3150,-0.108758154979) (0.3175,-0.109675767238) (0.3200,-0.109999439417) (0.3225,-0.109727418697)
                    (0.3250,-0.108861178184) (0.3275,-0.107405408932) (0.3300,-0.10536799454) (0.3325,-0.102759968457) (0.3350,-0.0995954542326)
                    (0.3375,-0.0958915890341) (0.3400,-0.0916684308377) (0.3425,-0.0869488498087) (0.3450,-0.0817584044491) (0.3475,-0.076125203188)
                    (0.3500,-0.0700797521627) (0.3525,-0.0636547900149) (0.3550,-0.0568851105977) (0.3575,-0.0498073745521) (0.3600,-0.0424599107742)
                    (0.3625,-0.0348825088488) (0.3650,-0.0271162035714) (0.3675,-0.0192030527282) (0.3700,-0.0111859093355) (0.3725,-0.00310818957274)
                    (0.3750,0.00498636233455) (0.3775,0.0130539110076) (0.3800,0.0210507673013) (0.3825,0.0289336248995) (0.3850,0.0366597948366)
                    (0.3875,0.0441874366759) (0.3900,0.0514757850935) (0.3925,0.058485370639) (0.3950,0.0651782334798) (0.3975,0.0715181289686)
                    (0.4000,0.0774707239238) (0.4025,0.0830037825582) (0.4050,0.0880873410485) (0.4075,0.0926938698029) (0.4100,0.0967984225444)
                    (0.4125,0.100378771406) (0.4150,0.103415527303) (0.4175,0.105892244935) (0.4200,0.107795511841) (0.4225,0.109115021036)
                    (0.4250,0.109843626828) (0.4275,0.10997738351) (0.4300,0.109515566736) (0.4325,0.108460677435) (0.4350,0.106818428274)
                    (0.4375,0.104597712718) (0.4400,0.101810556869) (0.4425,0.0984720543388) (0.4450,0.094600284514) (0.4475,0.0902162146446)
                    (0.4500,0.0853435862996) (0.4525,0.0800087867963) (0.4550,0.0742407063018) (0.4575,0.0680705813806) (0.4600,0.0615318258357)
                    (0.4625,0.054659849759) (0.4650,0.0474918677705) (0.4675,0.0400666974859) (0.4700,0.0324245493031) (0.4725,0.0246068086457)
                    (0.4750,0.0166558118439) (0.4775,0.00861461686578) (0.4800,0.000526770139926) (0.4825,-0.00756392926621) (0.4850,-0.0156136668368)
                    (0.4875,-0.0235788498813) (0.4900,-0.0314163436075) (0.4925,-0.0390837047139) (0.4950,-0.0465394112384) (0.4975,-0.0537430874168)
                    (0.5000,-0.0606557223343) (0.5025,-0.0672398811862) (0.5050,-0.0734599080029) (0.5075,-0.0792821187417) (0.5100,-0.0846749837003)
                    (0.5125,-0.0896092982628) (0.5150,-0.0940583410554) (0.5175,-0.0979980186536) (0.5200,-0.101406996058) (0.5225,-0.104266812232)
                    (0.5250,-0.106561980077) (0.5275,-0.108280070302) (0.5300,-0.109411778729) (0.5325,-0.109950976685) (0.5350,-0.109894744188)
                    (0.5375,-0.109243385761) (0.5400,-0.10800042878) (0.5425,-0.106172604379) (0.5450,-0.103769810988) (0.5475,-0.100805060737)
                    (0.5500,-0.0972944089881) (0.5525,-0.0932568673851) (0.5550,-0.0887143009021) (0.5575,-0.0836913094338) (0.5600,-0.0782150945763)
                    (0.5625,-0.07231531232) (0.5650,-0.0660239124494) (0.5675,-0.059374965522) (0.5700,-0.0524044783621) (0.5725,-0.0451501990684)
                    (0.5750,-0.0376514125924) (0.5775,-0.0299487279946) (0.5800,-0.0220838585283) (0.5825,-0.0140993957462) (0.5850,-0.00603857884835)
                    (0.5875,0.00205493947559) (0.5900,0.0101373294442) (0.5925,0.0181648215405) (0.5950,0.0260939435429) (0.5975,0.0338817559444)
                    (0.6000,0.0414860844888) (0.6025,0.0488657485617) (0.6050,0.0559807842003) (0.6075,0.0627926605155) (0.6100,0.0692644883525)
                    (0.6125,0.0753612200611) (0.6150,0.081049839293) (0.6175,0.0862995397998) (0.6200,0.0910818922608) (0.6225,0.0953709982404)
                    (0.6250,0.0991436304388) (0.6275,0.102379358477) (0.6300,0.105060659537) (0.6325,0.107173013253) (0.6350,0.108704980348)
                    (0.6375,0.109648264581) (0.6400,0.109997757673) (0.6425,0.109751566974) (0.6450,0.108911025708) (0.6475,0.107480685758)
                    (0.6500,0.105468293012) (0.6525,0.102884745417) (0.6550,0.0997440339627) (0.6575,0.096063166912) (0.6600,0.0918620776977)
                    (0.6625,0.087163516972) (0.6650,0.0819929294035) (0.6675,0.076378315883) (0.6700,0.0703500818873) (0.6725,0.0639408728207)
                    (0.6750,0.0571853972269) (0.6775,0.0501202388271) (0.6800,0.0427836584045) (0.6825,0.0352153866056) (0.6850,0.0274564087827)
                    (0.6875,0.0195487430408) (0.6900,0.0115352126919) (0.6925,0.00345921434942) (0.6950,-0.00463551708333) (0.6975,-0.0127051452553)
                    (0.7000,-0.0207059697603) (0.7025,-0.0285946627924) (0.7050,-0.0363285037846) (0.7075,-0.0438656107586) (0.7100,-0.0511651671325)
                    (0.7125,-0.0581876427603) (0.7150,-0.0648950080042) (0.7175,-0.0712509396803) (0.7200,-0.0772210177645) (0.7225,-0.0827729117908)
                    (0.7250,-0.0878765559348) (0.7275,-0.0925043118322) (0.7300,-0.0966311182523) (0.7325,-0.100234626815) (0.7350,-0.103295323017)
                    (0.7375,-0.105796631909) (0.7400,-0.107725007861) (0.7425,-0.10907000791) (0.7450,-0.10982434832) (0.7475,-0.109983944022)
                    (0.7500,-0.109547930739) (0.7525,-0.108518669666) (0.7550,-0.10690173468) (0.7575,-0.10470588216) (0.7600,-0.101943003564)
                    (0.7625,-0.0986280610337) (0.7650,-0.0947790063668) (0.7675,-0.0904166838018) (0.7700,-0.0855647171371) (0.7725,-0.0802493817982)
                    (0.7750,-0.0744994625457) (0.7775,-0.0683460975934) (0.7800,-0.061822609982) (0.7825,-0.0549643271213) (0.7850,-0.0478083894766)
                    (0.7875,-0.0403935494388) (0.7900,-0.0327599614628) (0.7925,-0.0249489646154) (0.7950,-0.0170028587061) (0.7975,-0.00896467521677)
                    (0.8000,-0.000877944267582) (0.8025,0.00721354111643) (0.8050,0.015265962163) (0.8075,0.0232357116496) (0.8100,0.0310796300546)
                    (0.8125,0.0387552392844) (0.8150,0.0462209727097) (0.8175,0.0534364002665) (0.8200,0.0603624474014) (0.8225,0.0669616066769)
                    (0.8250,0.0731981408899) (0.8275,0.0790382766033) (0.8300,0.0844503870434) (0.8325,0.0894051633721) (0.8350,0.0938757734067)
                    (0.8375,0.0978380069268) (0.8400,0.101270406783) (0.8425,0.104154385098) (0.8450,0.106474323923) (0.8475,0.108217659822)
                    (0.8500,0.109374951903) (0.8525,0.109939932945) (0.8550,0.109909543341) (0.8575,0.109283947663) (0.8600,0.108066533772)
                    (0.8625,0.106263894474) (0.8650,0.103885791812) (0.8675,0.100945104207) (0.8700,0.0974577567082) (0.8725,0.09344263476)
                    (0.8750,0.0889214819239) (0.8775,0.0839187821306) (0.8800,0.0784616270886) (0.8825,0.0725795695713) (0.8850,0.0663044633763)
                    (0.8875,0.0596702908241) (0.8900,0.0527129787295) (0.8925,0.0454702038428) (0.8950,0.0379811888144) (0.8975,0.0302864897881)
                    (0.9000,0.0224277767723) (0.9025,0.0144476079797) (0.9050,0.00638919935674) (0.9075,-0.0017038094488) (0.9100,-0.00978759141469)
                    (0.9125,-0.0178183694859) (0.9150,-0.0257526536456) (0.9175,-0.0335474764317) (0.9200,-0.041160625624) (0.9225,-0.0485508728403)
                    (0.9250,-0.0556781968059) (0.9275,-0.0625040000852) (0.9300,-0.0689913181031) (0.9325,-0.0751050193235) (0.9350,-0.0808119955013)
                    (0.9375,-0.0860813409773) (0.9400,-0.0908845200453) (0.9425,-0.0951955214849) (0.9450,-0.0989909994232) (0.9475,-0.102250399762)
                    (0.9500,-0.104956071488) (0.9525,-0.107093362258) (0.9550,-0.10865069775) (0.9575,-0.109619644343) (0.9600,-0.109994954786)
                    (0.9625,-0.109774596616) (0.9650,-0.108959763165) (0.9675,-0.107554867096) (0.9700,-0.105567516507) (0.9725,-0.103008473734)
                    (0.9750,-0.0998915970595) (0.9775,-0.0962337656737) (0.9800,-0.0920547882607) (0.9825,-0.0873772957282) (0.9850,-0.0822266186515)
                    (0.9875,-0.076630650098) (0.9900,-0.0706196945742) (0.9925,-0.0642263039142) (0.9950,-0.0574851009984) (0.9975,-0.0504325922556)
                    (1.0000,-0.0431069699656) (1.0025,-0.0355479054323) (1.0050,-0.0277963341467) (1.0075,-0.0198942341043) (1.0100,-0.0118843984766)
                    (1.0125,-0.00381020386832) (1.0150,0.00428462458497) (1.0175,0.0123562500069) (1.0200,0.0203609611753) (1.0225,0.0282554092364)
                    (1.0250,0.0359968424573) (1.0275,0.0435433377445) (1.0300,0.0508540276745) (1.0325,0.0578893218087) (1.0350,0.0646111210914)
                    (1.0375,0.0709830241725) (1.0400,0.076970524536) (1.0425,0.0825411973671) (1.0450,0.0876648751463) (1.0475,0.0923138110187)
                    (1.0500,0.0964628290552) (1.0525,0.100089460591) (1.0550,0.103174065901) (1.0575,0.10569994056) (1.0600,0.107653405902)
                    (1.0625,0.109023883096) (1.0650,0.109803950436) (1.0675,0.109989383531) (1.0700,0.109579178184) (1.0725,0.108575555829)
                    (1.0750,0.106983951499) (1.0775,0.104812984396) (1.0800,0.102074411214) (1.0825,0.0987830624699) (1.0850,0.0949567621921)
                    (1.0875,0.0906162313941) (1.0900,0.0857849758629) (1.0925,0.0804891588646) (1.0950,0.0747574594597) (1.0975,0.0686209171939)
                    (1.1000,0.0621127640063) (1.1025,0.0552682442639) (1.1050,0.0481244238996) (1.1075,0.0407199896835) (1.1100,0.0330950397192)
                    (1.1125,0.0252908662947) (1.1150,0.017349732268) (1.1175,0.00931464219601) (1.1200,0.00122910944686) (1.1225,-0.0068630794432)
                    (1.1250,-0.0149181018921) (1.1275,-0.0228923365897) (1.1300,-0.0307425997251) (1.1325,-0.0384263788451) (1.1350,-0.0459020630774)
                    (1.1375,-0.0531291684699) (1.1400,-0.060068557229) (1.1425,-0.0666826496667) (1.1450,-0.0729356277107) (1.1475,-0.0787936288735)
                    (1.1500,-0.0842249296326) (1.1525,-0.0892001172264) (1.1550,-0.0936922489365) (1.1575,-0.0976769979938) (1.1600,-0.101132785318)
                    (1.1625,-0.104040896378) (1.1650,-0.106385582538) (1.1675,-0.108154146343) (1.1700,-0.109337010282) (1.1725,-0.109927768652)
                    (1.1750,-0.10992322225) (1.1775,-0.109323395697) (1.1800,-0.108131537304) (1.1825,-0.106354101483) (1.1850,-0.104000713789)
                    (1.1875,-0.101084118801) (1.1900,-0.0976201110978) (1.1925,-0.0936274497282) (1.1950,-0.0891277566205) (1.1975,-0.0841453994919)
                    (1.2000,-0.078707359887)
            };
            \addlegendentry{Analytical}
            \addplot[only marks, mark=triangle, mark size=2.2pt,
                ogdencolor, very thick] coordinates {
                (0.0000,0.11) (0.0095,0.105720428) (0.0195,0.0923865901) (0.0295,0.0710070487) (0.0395,0.0436846239)
                    (0.0495,0.0125429262) (0.0595,-0.0199318206) (0.0695,-0.0503443166) (0.0795,-0.0765471508) (0.0895,-0.0961961566)
                    (0.0995,-0.107538891) (0.1095,-0.109610034) (0.1195,-0.102306957) (0.1295,-0.0861429387) (0.1395,-0.062531373)
                    (0.1495,-0.0337828432) (0.1595,-0.00177596649) (0.1695,0.0302723907) (0.1795,0.0595708563) (0.1895,0.0838450749)
                    (0.1995,0.100914498) (0.2095,0.109273345) (0.2195,0.108208282) (0.2295,0.0979483865) (0.2395,0.0790290627)
                    (0.2495,0.0535783761) (0.2595,0.0234385278) (0.2695,-0.00893746739) (0.2795,-0.0403314738) (0.2895,-0.0682564895)
                    (0.2995,-0.0903333769) (0.3095,-0.104715662) (0.3195,-0.109924774) (0.3295,-0.105874366) (0.3395,-0.0925628578)
                    (0.3495,-0.0712647156) (0.3595,-0.0440913121) (0.3695,-0.0128259616) (0.3795,0.0194941216) (0.3895,0.0500659711)
                    (0.3995,0.0762470004) (0.4095,0.0960429204) (0.4195,0.107448546) (0.4295,0.109618451) (0.4395,0.102506918)
                    (0.4495,0.0862788379) (0.4595,0.0629246536) (0.4695,0.0340761132) (0.4795,0.00216819714) (0.4895,-0.0299139571)
                    (0.4995,-0.0592750457) (0.5095,-0.083574703) (0.5195,-0.100825386) (0.5295,-0.109142658) (0.5395,-0.10836845)
                    (0.5495,-0.0980481617) (0.5595,-0.0793052271) (0.5695,-0.0539253592) (0.5795,-0.0237519376) (0.5895,0.00851302957)
                    (0.5995,0.0400486459) (0.6095,0.0678921042) (0.6195,0.0902045191) (0.6295,0.104535142) (0.6395,0.109938273)
                    (0.6495,0.106010365) (0.6595,0.0926860898) (0.6695,0.0716318506) (0.6795,0.0443534877) (0.6895,0.0132581292)
                    (0.6995,-0.019187085) (0.7095,-0.0496916698) (0.7195,-0.0759922483) (0.7295,-0.0959026631) (0.7395,-0.107278579)
                    (0.7495,-0.109758315) (0.7595,-0.102544459) (0.7695,-0.0865697288) (0.7795,-0.063196639) (0.7895,-0.0344359788)
                    (0.7995,-0.0025534824) (0.8095,0.0296078882) (0.8195,0.0588711851) (0.8295,0.0834529582) (0.8395,0.100567308)
                    (0.8495,0.109163476) (0.8595,0.108422643) (0.8695,0.0981829388) (0.8795,0.0796160033) (0.8895,0.054175679)
                    (0.8995,0.0242041775) (0.9095,-0.00825100157) (0.9195,-0.0396024799) (0.9295,-0.067662097) (0.9395,-0.0899963135)
                    (0.9495,-0.10435497) (0.9595,-0.110027448) (0.9695,-0.106007488) (0.9795,-0.0929777432) (0.9895,-0.0718267879)
                    (0.9995,-0.0447630522) (1.0095,-0.0135874432) (1.0195,0.0188415724) (1.0295,0.0492776602) (1.0395,0.0758518878)
                    (1.0495,0.0955904032) (1.0595,0.107298576) (1.0695,0.109724057) (1.0795,0.102705328) (1.0895,0.0868008627)
                    (1.0995,0.0634539243) (1.1095,0.0348820331) (1.1195,0.00278855424) (1.1295,-0.0291099575) (1.1395,-0.0586636832)
                    (1.1495,-0.0831689155) (1.1595,-0.100400616) (1.1695,-0.1091746) (1.1795,-0.108403388) (1.1895,-0.0984539974)
                    (1.1995,-0.0797448184)
            };
            \addlegendentry{IGA prestrain}
            \end{axis}
        \end{tikzpicture}
        \caption{}
        \label{fig:prestrain-vibration-analytical}
    \end{subfigure}
    \hfill
    \begin{subfigure}[b]{0.48\textwidth}
        \centering
        \begin{tikzpicture}
            \begin{axis}[
            width=\linewidth,
            height=0.82\linewidth,
            axis line style={black!70},
            tick style={black!70},
            tick label style={font=\small},
            label style={font=\small},
            grid=major,
            grid style={black!10},
            legend style={font=\small, draw=none, fill=none,
                at={(0.50,0.97)}, anchor=north,
                legend columns=2, column sep=6pt},
            xmin=0, xmax=2,
            ymin=-0.20, ymax=0.20,
            xlabel={Time (s)},
            ylabel={Midpoint displacement (mm)},
            ]
            \addplot[ogdencolor, very thick] coordinates {
                (0.0000,0.11) (0.0045,0.10904189) (0.0095,0.105720428) (0.0145,0.100104796) (0.0195,0.0923865901)
                    (0.0245,0.0826519754) (0.0295,0.0710070487) (0.0345,0.0578705507) (0.0395,0.0436846239) (0.0445,0.0285411832)
                    (0.0495,0.0125429262) (0.0545,-0.00380568775) (0.0595,-0.0199318206) (0.0645,-0.035524441) (0.0695,-0.0503443166)
                    (0.0745,-0.0641036442) (0.0795,-0.0765471508) (0.0845,-0.0873613979) (0.0895,-0.0961961566) (0.0945,-0.102924387)
                    (0.0995,-0.107538891) (0.1045,-0.109830826) (0.1095,-0.109610034) (0.1145,-0.107037946) (0.1195,-0.102306957)
                    (0.1245,-0.0953368219) (0.1295,-0.0861429387) (0.1345,-0.0750840034) (0.1395,-0.062531373) (0.1445,-0.0486932795)
                    (0.1495,-0.0337828432) (0.1545,-0.018043555) (0.1595,-0.00177596649) (0.1645,0.0145048525) (0.1695,0.0302723907)
                    (0.1745,0.0453339844) (0.1795,0.0595708563) (0.1845,0.0725536646) (0.1895,0.0838450749) (0.1945,0.0933326853)
                    (0.1995,0.100914498) (0.2045,0.106289308) (0.2095,0.109273345) (0.2145,0.109904706) (0.2195,0.108208282)
                    (0.2245,0.104196057) (0.2295,0.0979483865) (0.2345,0.089513822) (0.2395,0.0790290627) (0.2445,0.0669193291)
                    (0.2495,0.0535783761) (0.2545,0.039050883) (0.2595,0.0234385278) (0.2645,0.00726004616) (0.2695,-0.00893746739)
                    (0.2745,-0.0248878852) (0.2795,-0.0403314738) (0.2845,-0.0548891589) (0.2895,-0.0682564895) (0.2945,-0.0801715369)
                    (0.2995,-0.0903333769) (0.3045,-0.098555317) (0.3095,-0.104715662) (0.3145,-0.10855848) (0.3195,-0.109924774)
                    (0.3245,-0.108988393) (0.3295,-0.105874366) (0.3345,-0.100406291) (0.3395,-0.0925628578) (0.3445,-0.0827260399)
                    (0.3495,-0.0712647156) (0.3545,-0.058328315) (0.3595,-0.0440913121) (0.3645,-0.0288205735) (0.3695,-0.0128259616)
                    (0.3745,0.00343724375) (0.3795,0.0194941216) (0.3845,0.0351079027) (0.3895,0.0500659711) (0.3945,0.0639075986)
                    (0.3995,0.0762470004) (0.4045,0.0870113772) (0.4095,0.0960429204) (0.4145,0.102931868) (0.4195,0.107448546)
                    (0.4245,0.10966659) (0.4295,0.109618451) (0.4345,0.107234339) (0.4395,0.102506918) (0.4445,0.0954718344)
                    (0.4495,0.0862788379) (0.4545,0.0753175612) (0.4595,0.0629246536) (0.4645,0.0491344484) (0.4695,0.0340761132)
                    (0.4745,0.0182610094) (0.4795,0.00216819714) (0.4845,-0.0139909405) (0.4895,-0.0299139571) (0.4945,-0.0451205213)
                    (0.4995,-0.0592750457) (0.5045,-0.0721810906) (0.5095,-0.083574703) (0.5145,-0.0931962823) (0.5195,-0.100825386)
                    (0.5245,-0.106185018) (0.5295,-0.109142658) (0.5345,-0.109853938) (0.5395,-0.10836845) (0.5445,-0.104444592)
                    (0.5495,-0.0980481617) (0.5545,-0.0895604984) (0.5595,-0.0793052271) (0.5645,-0.0673691265) (0.5695,-0.0539253592)
                    (0.5745,-0.039287482) (0.5795,-0.0237519376) (0.5845,-0.00767872052) (0.5895,0.00851302957) (0.5945,0.0245244247)
                    (0.5995,0.0400486459) (0.6045,0.0546140759) (0.6095,0.0678921042) (0.6145,0.0798297802) (0.6195,0.0902045191)
                    (0.6245,0.0985228354) (0.6295,0.104535142) (0.6345,0.108338032) (0.6395,0.109938273) (0.6445,0.109182208)
                    (0.6495,0.106010365) (0.6545,0.10046667) (0.6595,0.0926860898) (0.6645,0.0829812999) (0.6695,0.0716318506)
                    (0.6745,0.0586978921) (0.6795,0.0443534877) (0.6845,0.0290789463) (0.6895,0.0132581292) (0.6945,-0.00294971042)
                    (0.6995,-0.019187085) (0.7045,-0.0348829175) (0.7095,-0.0496916698) (0.7145,-0.0634787056) (0.7195,-0.0759922483)
                    (0.7245,-0.0868961566) (0.7295,-0.0959026631) (0.7345,-0.10273838) (0.7395,-0.107278579) (0.7445,-0.109626087)
                    (0.7495,-0.109758315) (0.7545,-0.107407595) (0.7595,-0.102544459) (0.7645,-0.0955182194) (0.7695,-0.0865697288)
                    (0.7745,-0.0757278947) (0.7795,-0.063196639) (0.7845,-0.0493457823) (0.7895,-0.0344359788) (0.7945,-0.0187148139)
                    (0.7995,-0.0025534824) (0.8045,0.0136811428) (0.8095,0.0296078882) (0.8145,0.0447656631) (0.8195,0.0588711851)
                    (0.8245,0.071862145) (0.8295,0.0834529582) (0.8345,0.0931039117) (0.8395,0.100567308) (0.8445,0.105937891)
                    (0.8495,0.109163476) (0.8545,0.110015777) (0.8595,0.108422643) (0.8645,0.104448975) (0.8695,0.0981829388)
                    (0.8745,0.089828464) (0.8795,0.0796160033) (0.8845,0.0676581288) (0.8895,0.054175679) (0.8945,0.039597024)
                    (0.8995,0.0242041775) (0.9045,0.00811777156) (0.9095,-0.00825100157) (0.9145,-0.0242696213) (0.9195,-0.0396024799)
                    (0.9245,-0.0541567463) (0.9295,-0.067662097) (0.9345,-0.0797135223) (0.9395,-0.0899963135) (0.9445,-0.0982585647)
                    (0.9495,-0.10435497) (0.9545,-0.108304896) (0.9595,-0.110027448) (0.9645,-0.109267412) (0.9695,-0.106007488)
                    (0.9745,-0.100532974) (0.9795,-0.0929777432) (0.9845,-0.0833245163) (0.9895,-0.0718267879) (0.9945,-0.0589037818)
                    (0.9995,-0.0447630522) (1.0045,-0.0295441978) (1.0095,-0.0135874432) (1.0145,0.00268094729) (1.0195,0.0188415724)
                    (1.0245,0.0344617977) (1.0295,0.0492776602) (1.0345,0.063186242) (1.0395,0.0758518878) (1.0445,0.0867309133)
                    (1.0495,0.0955904032) (1.0545,0.102491889) (1.0595,0.107298576) (1.0645,0.109726109) (1.0695,0.109724057)
                    (1.0745,0.107379661) (1.0795,0.102705328) (1.0845,0.0957808109) (1.0895,0.0868008627) (1.0945,0.0759408473)
                    (1.0995,0.0634539243) (1.1045,0.0497027172) (1.1095,0.0348820331) (1.1145,0.0190942458) (1.1195,0.00278855424)
                    (1.1245,-0.0133832434) (1.1295,-0.0291099575) (1.1345,-0.0443093333) (1.1395,-0.0586636832) (1.1445,-0.0717171935)
                    (1.1495,-0.0831689155) (1.1545,-0.0927958021) (1.1595,-0.100400616) (1.1645,-0.10589952) (1.1695,-0.1091746)
                    (1.1745,-0.110012364) (1.1795,-0.108403388) (1.1845,-0.10454356) (1.1895,-0.0984539974) (1.1945,-0.090086529)
                    (1.1995,-0.0797448184) (1.2045,-0.0678753028) (1.2095,-0.0546237919) (1.2145,-0.0400461919) (1.2195,-0.0244729336)
                    (1.2245,-0.00836759239) (1.2295,0.00785703499) (1.2345,0.0238076895) (1.2395,0.0392061095) (1.2445,0.0538832725)
                    (1.2495,0.067475339) (1.2545,0.0794727884) (1.2595,0.089659028) (1.2645,0.0980318041) (1.2695,0.104357585)
                    (1.2745,0.10831959) (1.2795,0.109910621) (1.2845,0.109230154) (1.2895,0.106195668) (1.2945,0.100766834)
                    (1.2995,0.0931177213) (1.3045,0.0834776575) (1.3095,0.0721042675) (1.3145,0.0592904144) (1.3195,0.0451756108)
                    (1.3245,0.0298656606) (1.3295,0.0138203096) (1.3345,-0.00233561128) (1.3395,-0.0183216788) (1.3445,-0.0340314095)
                    (1.3495,-0.0490801451) (1.3545,-0.0629863768) (1.3595,-0.0754953257) (1.3645,-0.086408623) (1.3695,-0.0954503239)
                    (1.3745,-0.102429061) (1.3795,-0.107213609) (1.3845,-0.109645656) (1.3895,-0.109708893) (1.3945,-0.107496863)
                    (1.3995,-0.102931614) (1.4045,-0.0959489405) (1.4095,-0.0868842606) (1.4145,-0.0761783046) (1.4195,-0.0639168166)
                    (1.4245,-0.0501100512) (1.4295,-0.0350982364) (1.4345,-0.0193507793) (1.4395,-0.00322981744) (1.4445,0.0129128707)
                    (1.4495,0.0287518247) (1.4545,0.0440385695) (1.4595,0.0584076125) (1.4645,0.0714097471) (1.4695,0.08283525)
                    (1.4745,0.0925956409) (1.4795,0.10036491) (1.4845,0.105817149) (1.4895,0.108992126) (1.4945,0.109982549)
                    (1.4995,0.108606204) (1.5045,0.10472514) (1.5095,0.0985053067) (1.5145,0.0902034149) (1.5195,0.0800463016)
                    (1.5245,0.0682633448) (1.5295,0.0549800621) (1.5345,0.040322992) (1.5395,0.0247285538) (1.5445,0.00875392542)
                    (1.5495,-0.00734869849) (1.5545,-0.0234187468) (1.5595,-0.0389993094) (1.5645,-0.0536102861) (1.5695,-0.0670605119)
                    (1.5745,-0.0791623061) (1.5795,-0.089545519) (1.5845,-0.0979234226) (1.5895,-0.104172059) (1.5945,-0.108182993)
                    (1.5995,-0.109911496) (1.6045,-0.109351382) (1.6095,-0.106355498) (1.6145,-0.100854189) (1.6195,-0.093180837)
                    (1.6245,-0.0837338626) (1.6295,-0.0725502302) (1.6345,-0.0596371321) (1.6395,-0.0453573104) (1.6445,-0.030151438)
                    (1.6495,-0.0142969565) (1.6545,0.00188948037) (1.6595,0.0180112524) (1.6645,0.0337427736) (1.6695,0.0487425818)
                    (1.6745,0.0626308427) (1.6795,0.075187292) (1.6845,0.0862285904) (1.6895,0.0953561276) (1.6945,0.102252481)
                    (1.6995,0.106989494) (1.7045,0.109629781) (1.7095,0.109902482) (1.7145,0.107607637) (1.7195,0.102909834)
                    (1.7245,0.096054444) (1.7295,0.0872025299) (1.7345,0.0765346511) (1.7395,0.0642030413) (1.7445,0.050363342)
                    (1.7495,0.0353952848) (1.7545,0.0197615845) (1.7595,0.00369620281) (1.7645,-0.0125687431) (1.7695,-0.0285149018)
                    (1.7745,-0.0436870785) (1.7795,-0.0579569543) (1.7845,-0.0711278676) (1.7895,-0.0827355473) (1.7945,-0.0924239946)
                    (1.7995,-0.100089173) (1.8045,-0.105649778) (1.8095,-0.10900957) (1.8145,-0.110080419) (1.8195,-0.108685169)
                    (1.8245,-0.104752366) (1.8295,-0.0985714203) (1.8345,-0.0904660081) (1.8395,-0.0804422404) (1.8445,-0.0685412168)
                    (1.8495,-0.0551504904) (1.8545,-0.0406514868) (1.8595,-0.0252198458) (1.8645,-0.00914949901) (1.8695,0.00708300908)
                    (1.8745,0.0230929215) (1.8795,0.0385822643) (1.8845,0.0532313309) (1.8895,0.0667888976) (1.8945,0.078984602)
                    (1.8995,0.0893785144) (1.9045,0.0976696764) (1.9095,0.103931918) (1.9145,0.108175683) (1.9195,0.110066116)
                    (1.9245,0.10938192) (1.9295,0.106285448) (1.9345,0.100968319) (1.9395,0.0934986992) (1.9445,0.0840275325)
                    (1.9495,0.0727641151) (1.9545,0.0598902765) (1.9595,0.0457031462) (1.9645,0.0305631643) (1.9695,0.0147002622)
                    (1.9745,-0.00158153721) (1.9795,-0.0177274129) (1.9845,-0.0333221229) (1.9895,-0.0482820969) (1.9945,-0.0623818016)
                    (1.9995,-0.0750793641) (2.0045,-0.0859839354) (2.0095,-0.0950132837) (2.0145,-0.102078391) (2.0195,-0.107012405)

            };
            \addlegendentry{Prestrain}
            \addplot[neocolor, very thick, dashed] coordinates {
                (0.0000,0.11) (0.0045,0.10904189) (0.0095,0.105720428) (0.0145,0.100104796) (0.0195,0.0923865899)
                    (0.0245,0.082651977) (0.0295,0.0710070521) (0.0345,0.0578705548) (0.0395,0.0436846291) (0.0445,0.0285411912)
                    (0.0495,0.0125429361) (0.0545,-0.00380567875) (0.0595,-0.0199318135) (0.0645,-0.0355244341) (0.0695,-0.0503443075)
                    (0.0745,-0.0641036325) (0.0795,-0.0765471385) (0.0845,-0.0873613885) (0.0895,-0.0961961502) (0.0945,-0.102924382)
                    (0.0995,-0.107538886) (0.1045,-0.109830822) (0.1095,-0.109610029) (0.1145,-0.107037941) (0.1195,-0.102306954)
                    (0.1245,-0.0953368241) (0.1295,-0.0861429447) (0.1345,-0.0750840103) (0.1395,-0.0625313802) (0.1445,-0.0486932897)
                    (0.1495,-0.0337828592) (0.1545,-0.0180435781) (0.1595,-0.00177599182) (0.1645,0.0145048314) (0.1695,0.0302723727)
                    (0.1745,0.0453339633) (0.1795,0.0595708311) (0.1845,0.0725536413) (0.1895,0.0838450568) (0.1945,0.0933326703)
                    (0.1995,0.100914484) (0.2045,0.106289294) (0.2095,0.109273331) (0.2145,0.109904693) (0.2195,0.108208269)
                    (0.2245,0.104196046) (0.2295,0.0979483823) (0.2345,0.0895138251) (0.2395,0.0790290665) (0.2445,0.0669193298)
                    (0.2495,0.0535783811) (0.2545,0.0390509012) (0.2595,0.0234385564) (0.2645,0.00726007499) (0.2695,-0.00893744351)
                    (0.2745,-0.0248878636) (0.2795,-0.0403314496) (0.2845,-0.0548891307) (0.2895,-0.0682564616) (0.2945,-0.0801715144)
                    (0.2995,-0.0903333585) (0.3045,-0.0985552986) (0.3095,-0.104715644) (0.3145,-0.108558466) (0.3195,-0.10992476)
                    (0.3245,-0.108988375) (0.3295,-0.105874351) (0.3345,-0.100406285) (0.3395,-0.0925628572) (0.3445,-0.082726039)
                    (0.3495,-0.0712647123) (0.3545,-0.058328316) (0.3595,-0.044091328) (0.3645,-0.0288206044) (0.3695,-0.0128259938)
                    (0.3745,0.00343722083) (0.3795,0.0194941022) (0.3845,0.0351078771) (0.3895,0.0500659418) (0.3945,0.0639075737)
                    (0.3995,0.0762469809) (0.4045,0.0870113604) (0.4095,0.0960429065) (0.4145,0.102931859) (0.4195,0.107448539)
                    (0.4245,0.109666581) (0.4295,0.109618437) (0.4345,0.107234325) (0.4395,0.102506915) (0.4445,0.0954718416)
                    (0.4495,0.0862788433) (0.4545,0.0753175604) (0.4595,0.0629246593) (0.4645,0.0491344731) (0.4695,0.0340761515)
                    (0.4745,0.0182610467) (0.4795,0.00216822645) (0.4845,-0.0139909144) (0.4895,-0.0299139269) (0.4945,-0.0451204875)
                    (0.4995,-0.0592750165) (0.5045,-0.0721810703) (0.5095,-0.083574688) (0.5145,-0.0931962706) (0.5195,-0.100825382)
                    (0.5245,-0.10618502) (0.5295,-0.109142655) (0.5345,-0.109853927) (0.5395,-0.108368442) (0.5445,-0.1044446)
                    (0.5495,-0.0980481811) (0.5545,-0.0895605131) (0.5595,-0.0793052341) (0.5645,-0.0673691406) (0.5695,-0.053925395)
                    (0.5745,-0.0392875347) (0.5795,-0.0237519893) (0.5845,-0.00767876345) (0.5895,0.00851298677) (0.5945,0.0245243753)
                    (0.5995,0.0400485972) (0.6045,0.0546140372) (0.6095,0.0678920744) (0.6145,0.079829755) (0.6195,0.0902045014)
                    (0.6245,0.0985228288) (0.6295,0.104535141) (0.6345,0.108338026) (0.6395,0.109938261) (0.6445,0.109182202)
                    (0.6495,0.106010377) (0.6545,0.100466693) (0.6595,0.0926861067) (0.6645,0.0829813091) (0.6695,0.0716318708)
                    (0.6745,0.0586979391) (0.6795,0.0443535532) (0.6845,0.0290790107) (0.6895,0.0132581871) (0.6945,-0.00294964952)
                    (0.6995,-0.0191870175) (0.7045,-0.0348828529) (0.7095,-0.0496916168) (0.7145,-0.0634786609) (0.7195,-0.0759922066)
                    (0.7245,-0.0868961225) (0.7295,-0.0959026438) (0.7345,-0.102738371) (0.7395,-0.107278565) (0.7445,-0.109626065)
                    (0.7495,-0.109758302) (0.7545,-0.107407603) (0.7595,-0.102544477) (0.7645,-0.0955182277) (0.7695,-0.086569732)
                    (0.7745,-0.0757279146) (0.7795,-0.0631966872) (0.7845,-0.0493458475) (0.7895,-0.0344360442) (0.7945,-0.0187148774)
                    (0.7995,-0.00255355313) (0.8045,0.0136810637) (0.8095,0.0296078128) (0.8145,0.0447655998) (0.8195,0.058871128)
                    (0.8245,0.0718620884) (0.8295,0.0834529123) (0.8345,0.0931038865) (0.8395,0.100567294) (0.8445,0.105937869)
                    (0.8495,0.109163446) (0.8545,0.110015756) (0.8595,0.108422642) (0.8645,0.104448983) (0.8695,0.0981829387)
                    (0.8745,0.0898284585) (0.8795,0.0796160162) (0.8845,0.0676581726) (0.8895,0.0541757386) (0.8945,0.0395970815)
                    (0.8995,0.0242042383) (0.9045,0.00811784746) (0.9095,-0.00825091745) (0.9145,-0.0242695457) (0.9195,-0.0396024155)
                    (0.9245,-0.0541566842) (0.9295,-0.0676620362) (0.9345,-0.079713475) (0.9395,-0.0899962889) (0.9445,-0.0982585511)
                    (0.9495,-0.104354947) (0.9545,-0.108304863) (0.9595,-0.110027426) (0.9645,-0.109267414) (0.9695,-0.106007495)
                    (0.9745,-0.100532969) (0.9795,-0.0929777364) (0.9845,-0.083324531) (0.9895,-0.0718268285) (0.9945,-0.0589038342)
                    (0.9995,-0.0447631068) (1.0045,-0.02954426) (1.0095,-0.0135875221) (1.0145,0.00268085848) (1.0195,0.0188414929)
                    (1.0245,0.0344617332) (1.0295,0.049277597) (1.0345,0.0631861766) (1.0395,0.0758518395) (1.0445,0.0867308935)
                    (1.0495,0.0955903932) (1.0545,0.102491867) (1.0595,0.10729855) (1.0645,0.109726098) (1.0695,0.109724068)
                    (1.0745,0.107379673) (1.0795,0.102705328) (1.0845,0.0957808081) (1.0895,0.0868008831) (1.0945,0.0759408955)
                    (1.0995,0.063453981) (1.1045,0.049702774) (1.1095,0.0348821055) (1.1145,0.019094342) (1.1195,0.00278865538)
                    (1.1245,-0.0133831576) (1.1295,-0.0291098835) (1.1345,-0.0443092576) (1.1395,-0.058663609) (1.1445,-0.0717171389)
                    (1.1495,-0.0831688894) (1.1545,-0.092795789) (1.1595,-0.100400595) (1.1645,-0.105899496) (1.1695,-0.109174594)
                    (1.1745,-0.110012381) (1.1795,-0.108403402) (1.1845,-0.104543559) (1.1895,-0.0984540025) (1.1945,-0.0900865617)
                    (1.1995,-0.0797448744) (1.2045,-0.067875364) (1.2095,-0.0546238569) (1.2145,-0.0400462769) (1.2195,-0.0244730451)
                    (1.2245,-0.00836771079) (1.2295,0.00785693304) (1.2345,0.0238076002) (1.2395,0.0392060139) (1.2445,0.0538831747)
                    (1.2495,0.0674752667) (1.2545,0.079472751) (1.2595,0.0896590027) (1.2645,0.0980317711) (1.2695,0.104357556)
                    (1.2745,0.108319583) (1.2795,0.109910631) (1.2845,0.109230159) (1.2895,0.106195664) (1.2945,0.100766839)
                    (1.2995,0.093117756) (1.3045,0.0834777132) (1.3095,0.0721043239) (1.3145,0.0592904763) (1.3195,0.045175703)
                    (1.3245,0.029865786) (1.3295,0.0138204398) (1.3345,-0.00233549775) (1.3395,-0.0183215719) (1.3445,-0.0340312931)
                    (1.3495,-0.0490800296) (1.3545,-0.0629862889) (1.3595,-0.0754952724) (1.3645,-0.0864085827) (1.3695,-0.0954502775)
                    (1.3745,-0.102429019) (1.3795,-0.107213591) (1.3845,-0.109645656) (1.3895,-0.109708886) (1.3945,-0.107496846)
                    (1.3995,-0.102931614) (1.4045,-0.0959489717) (1.4095,-0.0868843055) (1.4145,-0.0761783459) (1.4195,-0.0639168695)
                    (1.4245,-0.0501101424) (1.4295,-0.035098363) (1.4345,-0.0193509105) (1.4395,-0.00322993322) (1.4445,0.0129127581)
                    (1.4495,0.0287516983) (1.4545,0.0440384426) (1.4595,0.0584075161) (1.4645,0.0714096853) (1.4695,0.0828351964)
                    (1.4745,0.0925955821) (1.4795,0.100364864) (1.4845,0.105817131) (1.4895,0.10899212) (1.4945,0.109982532)
                    (1.4995,0.108606181) (1.5045,0.104725136) (1.5095,0.098505331) (1.5145,0.0902034483) (1.5195,0.0800463303)
                    (1.5245,0.0682633868) (1.5295,0.0549801477) (1.5345,0.0403231173) (1.5395,0.0247286816) (1.5445,0.00875403685)
                    (1.5495,-0.00734858383) (1.5545,-0.0234186134) (1.5595,-0.0389991789) (1.5645,-0.0536101884) (1.5695,-0.067060445)
                    (1.5745,-0.0791622466) (1.5795,-0.0895454602) (1.5845,-0.0979233814) (1.5895,-0.104172046) (1.5945,-0.108182991)
                    (1.5995,-0.109911477) (1.6045,-0.109351357) (1.6095,-0.106355498) (1.6145,-0.10085422) (1.6195,-0.0931808684)
                    (1.6245,-0.0837338842) (1.6295,-0.072550272) (1.6345,-0.0596372224) (1.6395,-0.0453574356) (1.6445,-0.0301515637)
                    (1.6495,-0.0142970716) (1.6545,0.00188935817) (1.6595,0.0180111117) (1.6645,0.0337426354) (1.6695,0.0487424766)
                    (1.6745,0.0626307697) (1.6795,0.0751872256) (1.6845,0.0862285274) (1.6895,0.0953560916) (1.6945,0.102252477)
                    (1.6995,0.106989491) (1.7045,0.109629761) (1.7095,0.109902465) (1.7145,0.107607649) (1.7195,0.102909872)
                    (1.7245,0.0960544797) (1.7295,0.0872025542) (1.7345,0.0765346949) (1.7395,0.0642031373) (1.7445,0.0503634768)
                    (1.7495,0.0353954178) (1.7545,0.0197617075) (1.7595,0.00369634301) (1.7645,-0.0125685798) (1.7695,-0.0285147488)
                    (1.7745,-0.0436869615) (1.7795,-0.0579568631) (1.7845,-0.0711277833) (1.7895,-0.0827354756) (1.7945,-0.0924239548)
                    (1.7995,-0.100089163) (1.8045,-0.10564977) (1.8095,-0.109009546) (1.8145,-0.110080402) (1.8195,-0.108685188)
                    (1.8245,-0.104752409) (1.8295,-0.0985714517) (1.8345,-0.0904660266) (1.8395,-0.0804422894) (1.8445,-0.0685413215)
                    (1.8495,-0.0551506282) (1.8545,-0.0406516256) (1.8595,-0.025219984) (1.8645,-0.00914965701) (1.8695,0.00708282895)
                    (1.8745,0.0230927495) (1.8795,0.0385821276) (1.8845,0.0532312195) (1.8895,0.0667887886) (1.8945,0.0789845067)
                    (1.8995,0.0893784614) (1.9045,0.0976696572) (1.9095,0.103931895) (1.9145,0.108175645) (1.9195,0.110066094)
                    (1.9245,0.109381936) (1.9295,0.106285482) (1.9345,0.100968339) (1.9395,0.0934987095) (1.9445,0.0840275756)
                    (1.9495,0.072764216) (1.9545,0.059890411) (1.9595,0.0457032791) (1.9645,0.0305633016) (1.9695,0.0147004321)
                    (1.9745,-0.00158134225) (1.9795,-0.0177272323) (1.9845,-0.0333219736) (1.9895,-0.0482819608) (1.9945,-0.0623816687)
                    (1.9995,-0.0750792549) (2.0045,-0.0859838716) (2.0095,-0.0950132517) (2.0145,-0.102078355) (2.0195,-0.107012355)

            };
            \addlegendentry{Explicit stretch}
            \end{axis}
        \end{tikzpicture}
        \caption{}
        \label{fig:prestrain-vibration-equivalence}
    \end{subfigure}
    \caption{Transverse vibration of equivalent prestretched cables with $L_\mathrm{nat}=1.0\,\mathrm{m}$ and $L_0=1.1\,\mathrm{m}$.  (a) Analytical and IGA midpoint responses for the prescribed-prestrain cable and (b) IGA midpoint responses of the prescribed-prestrain cable and the explicitly stretched cable.  The transverse displacement is fixed at both ends, and both IGA calculations use $\Delta t=0.0005\,\mathrm{s}$.}
    \label{fig:prestrain-vibration}
\end{figure}

The transient transverse response is examined by comparing the midpoint displacement with the linearized analytical solution in Eq.~\eqref{eq:prestrain-vibration-exact}, using ten cubic NURBS elements and a time-step size of $\Delta t=0.0005\,\mathrm{s}$.
Figure~\ref{fig:prestrain-vibration-analytical} shows close agreement in both amplitude and phase over the time interval, indicating that the formulation accurately captures the transverse vibration governed by the initial tension.

We further compare the prescribed-prestrain model with a stress-free cable that has the same natural length and radius and is explicitly stretched to the same current length $L_0=1.1\,\mathrm{m}$.  
For the explicitly stretched cable, we fix the transverse displacement at both ends and apply an axial dead load at the right end to maintain the stretched configuration.  
Therefore, the two descriptions have the same material volume, mass, effective stretch, and initial tension.
Figure~\ref{fig:prestrain-vibration-equivalence} compares the transverse midpoint-displacement histories of the two IGA solutions.
Their computed frequencies differ by $1.31\times10^{-7}\,\mathrm{Hz}$, and the maximum pointwise difference between the displacement histories is $1.95\times10^{-10}\,\mathrm{m}$.  
This agreement demonstrates the dynamic equivalence between the prescribed-prestrain cable and the stress-free cable explicitly stretched to the same current configuration.

\section{Application to heart valve dynamics}\label{s:valve-application}

To evaluate the developed hyperelastic formulation for prestrained cables in an anatomically representative setting while limiting patient-specific geometric variability, we use a population-averaged MV model developed by \citet{kim2026immersogeometric}.
The population-averaged leaflet surface is constructed by aligning and averaging ten patient-specific MV surfaces.
We project a population-averaged chordal insertion map~\cite{liu2023computational, simonian2025patient} onto the leaflet surface and define four chordal origins by normalizing patient-specific origin locations relative to the annulus and averaging them within four annular quadrants.
The resulting MV model contains 67 CTs connecting the leaflet surface to these chordal origins.

The MV leaflets are modeled as hyperelastic isogeometric Kirchhoff--Love shells~\cite{Kiendl15ez} with the transversely isotropic Lee--Sacks constitutive model~\cite{Lee14a, Wu18gv}, following the shell formulation of~\citet{JOHNSON2021113960} and the leaflet material parameters and prestrain of~\citet{kim2026immersogeometric}.
The mass density and thickness of the leaflet are $1.0\,\mathrm{g/cm}^3$ and $0.1\,\mathrm{cm}$, respectively.
A related shell formulation that incorporates out-of-plane deformation into the curvature calculation has been developed by Takizawa, Tezduyar, and coworkers~\cite{Takizawa2019HyperelasticShell, Taniguchi2022ExtendedShell, Taniguchi2024ExtendedShell} and applied to the structural analysis of heart valves~\cite{Takizawa2018HeartValveStructure}.

We perform dynamic valve-closure simulations under a transvalvular pressure of $100\,\mathrm{mmHg}$, ramped linearly from zero over $0.02\,\mathrm{s}$ and held constant thereafter.
The MV annulus and the chordal origins are pinned.
We model each CT using the tension-only, uniaxially reduced incompressible Ogden model with $\mu_\mathrm{og}=8\,\mathrm{MPa}$ and $\alpha=20$, based on the parameters fitted by~\citet{liu2023computational} to the tensile data of human CTs reported by~\citet{zuo2016characterization}.
The reference radius and mass density of each CT are $0.0225\,\mathrm{cm}$~\cite{khalighi2017mitral} and $1.0\,\mathrm{g/cm^3}$~\cite{lau2010mitral}, respectively.
We discretize the leaflet surface with $384$ cubic B-spline elements and each CT with $8$ cubic NURBS elements.
We use the generalized-$\alpha$ method with $\rho_\infty=0.5$ and a time-step size of $\Delta t=0.0001\,\mathrm{s}$.
To provide numerical dissipation, we apply mass-proportional damping with coefficients of $5\times10^3\,\mathrm{s}^{-1}$ for the leaflets and $10^5\,\mathrm{s}^{-1}$ for the CTs~\cite{JOHNSON2021113960}.

For shell--cable coupling, \citet{JOHNSON2021113960} used pointwise penalty constraints to couple the chordae to the leaflets in an isogeometric tricuspid valve model.
T-spline approaches have also been developed for membrane--cable coupling~\cite{Terahara2023MembraneCable} and explored for attaching chordae to MV leaflets at their anatomical insertion points~\cite{Minamihara2019MitralValve,Minamihara2019ChordalAttachment}.
In our MV simulations, we couple each CT to the leaflet surface through a pointwise penalty constraint at its parameterized insertion point~\cite{kim2026immersogeometric}.
Leaflet-to-leaflet and leaflet-to-CT contacts are treated using the nonlocal volume-potential contact formulation~\cite{kamensky2018a} with uniformly distributed contact points~\cite{JOHNSON2021113960}, adopting the kernel and parameters reported in \citet{kim2026immersogeometric}.

\subsection{Valve closure}

To investigate the effect of chordal prestrain on MV closure, we consider prescribed axial prestrain stretches of $\lambda_{\mathrm{pre}}=0.8$, $0.9$, $1$, $1.1$, and $1.2$, where $\lambda_{\mathrm{pre}}=1$ corresponds to the case without chordal prestrain.
For the tension-only cable formulation considered in this work, $\lambda_{\mathrm{pre}}<1$ represents initial slack because the chordal rest length exceeds the length in the reference geometry, which allows us to model slack without modifying the reference centerline geometry associated with the imaged leaflet geometry.
\citet{ma2013image} also introduced initial chordal slack in their image-based MV model by prescribing rest lengths greater than the corresponding chordal lengths in the initial geometry. 
The cases $\lambda_{\mathrm{pre}}=0.8$ and $0.9$ are used to examine how different amounts of initial slack affect leaflet motion and coaptation.
The chordae begin to carry tension once the stretch relative to the reference configuration exceeds $1/\lambda_{\mathrm{pre}}$, and
the chordal cross-sectional area is held constant while the chord is slack and decreases according to the incompressibility relation once it is in tension.
We keep the leaflet properties, geometry, contact parameters, pressure loading, and numerical settings identical between the cases so that the comparison isolates the effect of chordal prestrain on valve closure.
The final closed configurations are obtained after the damped transient response has decayed and approximate the equilibrium states under the applied pressure.

\begin{figure}[!t]\centering
    \includegraphics[width=\textwidth]{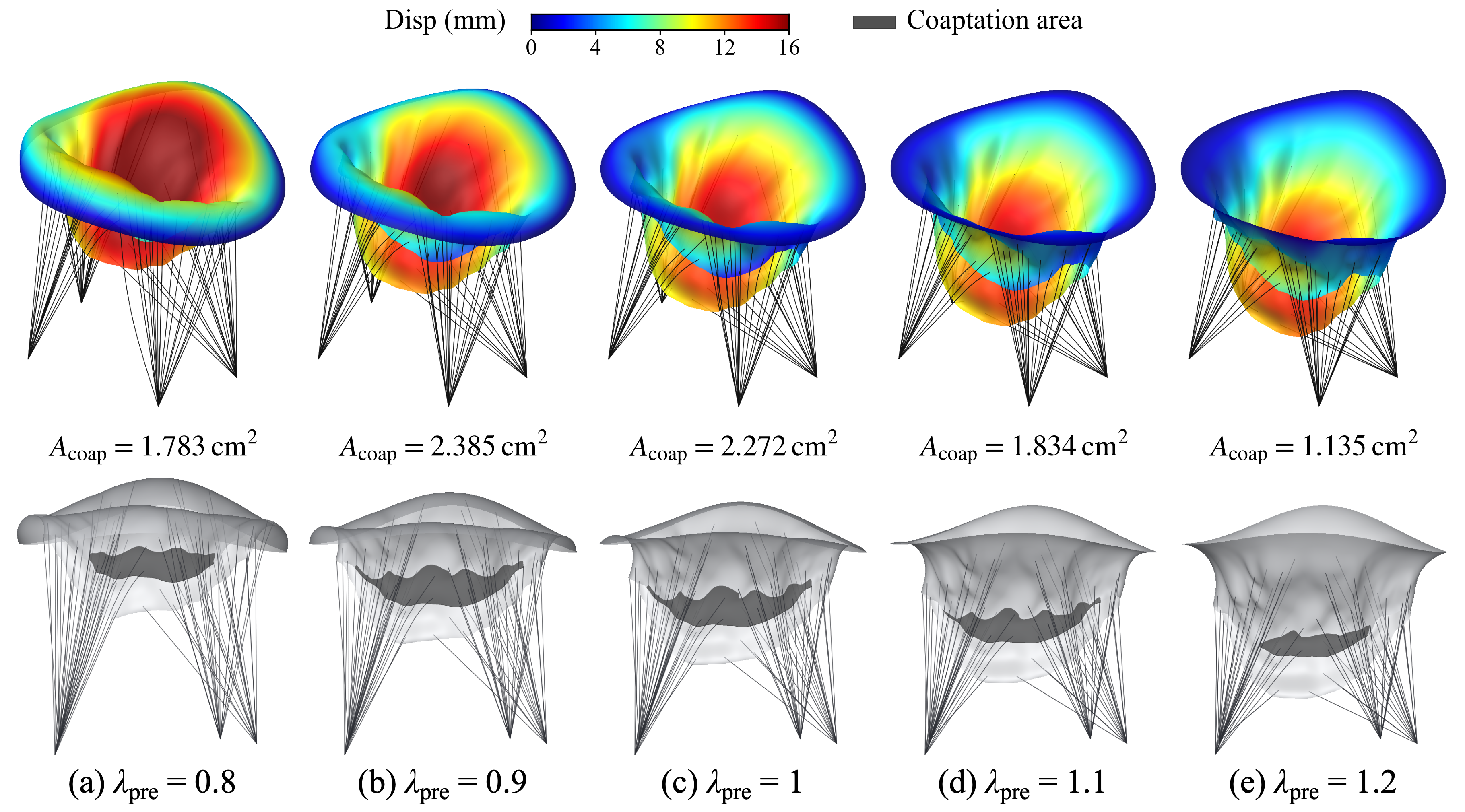}
  \caption{MV closed configurations obtained with the Ogden cable model, comparing different chordal prestrains: $\lambda_{\mathrm{pre}}=0.8$, $0.9$, $1$, $1.1$, and $1.2$. The colormap shows the displacement of the leaflet surface relative to the reference configuration. The shaded region shows the coaptation area between the anterior and posterior leaflets at  steady state.}
  \label{f:mv_closures_disp}
\end{figure}

\begin{figure}[!t]\centering
    \includegraphics[width=\textwidth]{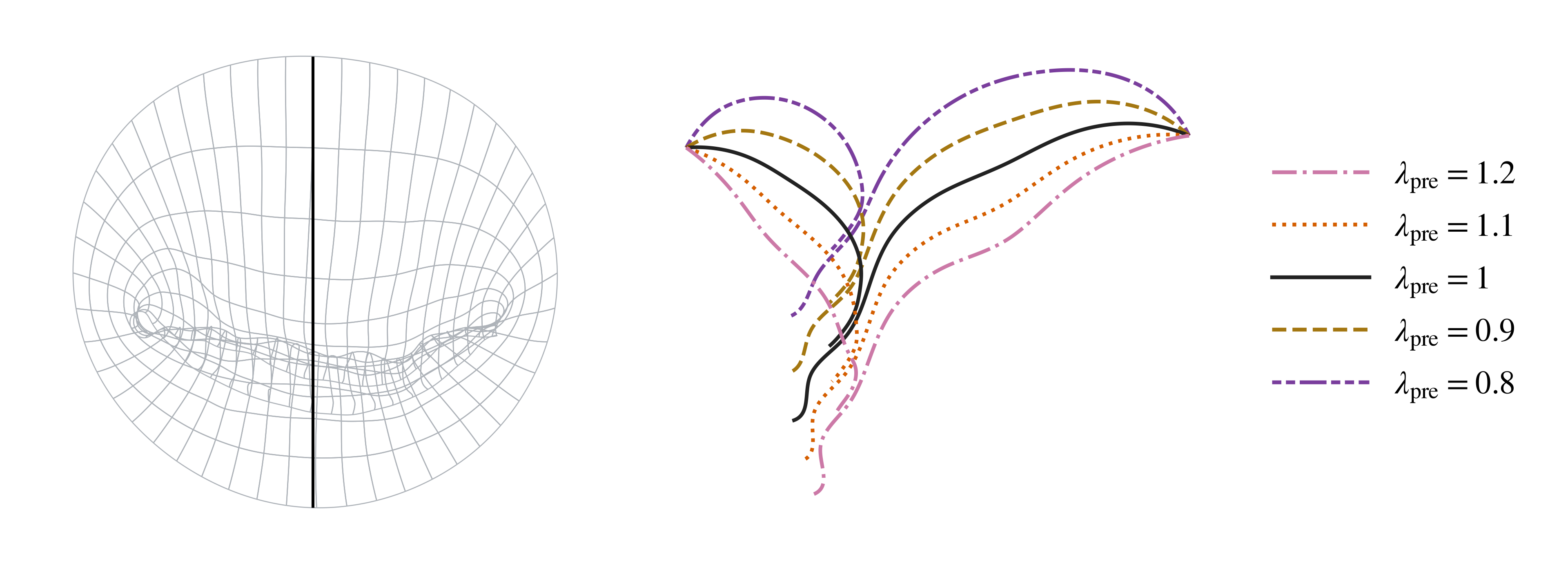}
  \caption{Vertical cross-sections of the closed valve leaflets obtained with the Ogden cable model, comparing different chordal prestrains: $\lambda_{\mathrm{pre}}=0.8$, $0.9$, $1$, $1.1$, and $1.2$.}
  \label{f:ogden_slice}
\end{figure}

Figure~\ref{f:mv_closures_disp} shows the effects of chordal prestrain on the leaflet displacement and coaptation in the fully closed configuration.
Following the geometric criterion of \citet{simonian2022quantitative}, the coaptation area is computed by summing the selected areas on the deformed anterior and posterior leaflet surfaces.
The coaptation area rises from $1.783\,\mathrm{cm}^2$ at $\lambda_{\mathrm{pre}}=0.8$ to approximately $2.385\,\mathrm{cm}^2$ at $\lambda_{\mathrm{pre}}=0.9$, and it significantly decreases to $1.135\,\mathrm{cm}^2$ at $\lambda_{\mathrm{pre}}=1.2$, about $50\%$ lower than the unprestrained value of $2.272\,\mathrm{cm}^2$.
At steady state, increasing $\lambda_{\mathrm{pre}}$ from $0.8$ to $1.2$ reduces the reference-area-weighted mean leaflet displacement from $0.953$ to $0.651\,\mathrm{cm}$ and the maximum displacement from $1.831$ to $1.398\,\mathrm{cm}$.
Figure~\ref{f:ogden_slice} compares cross-sectional slices of the leaflet surfaces and shows greater leaflet overshoot in the case with $\lambda_{\mathrm{pre}}=0.8$.
These results indicate that the prescribed chordal prestrain introduces initial tension or slack, modifies the distribution of chordal loading, and alters leaflet coaptation area while maintaining a comparable effective cable strain.

\begin{figure}[!t]
    \centering
    \begin{tikzpicture}
        \begin{axis}[
            width=0.48\textwidth,
            height=0.3936\textwidth,
            axis line style={black!70},
            tick style={black!70},
            tick label style={font=\small},
            label style={font=\small},
            grid=major,
            grid style={black!10},
            xmin=0, xmax=0.8,
            ymin=-20, ymax=125,
            xtick={0,0.2,0.4,0.6,0.8},
            ytick={-20,0,20,40,60,80,100,120},
            xlabel={Time (s)},
            ylabel={Transvalvular pressure (mmHg)},
        ]
\addplot[black!75, very thick, mark=none] coordinates {
            (0.000,100.00000000) (0.002,100.84279072) (0.004,101.67971979) (0.006,102.50883674)
            (0.008,103.32819114) (0.010,104.13583253) (0.012,104.92981048) (0.014,105.70817452)
            (0.016,106.46897422) (0.018,107.21025913) (0.020,107.93007879) (0.022,108.62648276)
            (0.024,109.29752059) (0.026,109.94124184) (0.028,110.55569605) (0.030,111.13893279)
            (0.032,111.68900159) (0.034,112.20395202) (0.036,112.68183362) (0.038,113.12069595)
            (0.040,113.51858856) (0.042,113.87356101) (0.044,114.18366284) (0.046,114.44694360)
            (0.048,114.66145285) (0.050,114.82524015) (0.052,114.93635504) (0.054,114.99284707)
            (0.056,114.99803997) (0.058,114.98248148) (0.060,114.95167565) (0.062,114.90594716)
            (0.064,114.84562069) (0.066,114.77102091) (0.068,114.68247249) (0.070,114.58030013)
            (0.072,114.46482848) (0.074,114.33638224) (0.076,114.19528608) (0.078,114.04186467)
            (0.080,113.87644269) (0.082,113.69934483) (0.084,113.51089575) (0.086,113.31142013)
            (0.088,113.10124266) (0.090,112.88068800) (0.092,112.65008084) (0.094,112.40974585)
            (0.096,112.16000771) (0.098,111.90119110) (0.100,111.63362069) (0.102,111.35762116)
            (0.104,111.07351719) (0.106,110.78163346) (0.108,110.48229464) (0.110,110.17582541)
            (0.112,109.86255045) (0.114,109.54279443) (0.116,109.21688203) (0.118,108.88513793)
            (0.120,108.54788681) (0.122,108.20545334) (0.124,107.85816220) (0.126,107.50633806)
            (0.128,107.15030561) (0.130,106.79038953) (0.132,106.42691448) (0.134,106.06020515)
            (0.136,105.69058621) (0.138,105.31838234) (0.140,104.94391822) (0.142,104.56751852)
            (0.144,104.18950792) (0.146,103.80784084) (0.148,103.40836249) (0.150,102.98836823)
            (0.152,102.54749506) (0.154,102.08537995) (0.156,101.60165990) (0.158,101.09597189)
            (0.160,100.56795290) (0.162,100.01723991) (0.164,99.44346992) (0.166,98.84627990)
            (0.168,98.22530684) (0.170,97.58018772) (0.172,96.91055953) (0.174,96.21605926)
            (0.176,95.49632388) (0.178,94.75099039) (0.180,93.97969576) (0.182,93.18207698)
            (0.184,92.35777104) (0.186,91.50641492) (0.188,90.62764560) (0.190,89.72110007)
            (0.192,88.78641532) (0.194,87.82322832) (0.196,86.83117606) (0.198,85.80989554)
            (0.200,84.75902372) (0.202,83.67819760) (0.204,82.56705416) (0.206,81.40370188)
            (0.208,80.06344924) (0.210,78.53678010) (0.212,76.83624487) (0.214,74.97439398)
            (0.216,72.96377785) (0.218,70.81694688) (0.220,68.54645151) (0.222,66.16484214)
            (0.224,63.68466921) (0.226,61.11848312) (0.228,58.47883430) (0.230,55.77827316)
            (0.232,53.02935013) (0.234,50.24461561) (0.236,47.43662004) (0.238,44.61791383)
            (0.240,41.80104740) (0.242,38.99857117) (0.244,36.22303555) (0.246,33.48699096)
            (0.248,30.80298784) (0.250,28.18357658) (0.252,25.64130761) (0.254,23.18873136)
            (0.256,20.79501059) (0.258,18.23814766) (0.260,15.55318191) (0.262,12.82140448)
            (0.264,10.12410655) (0.266,7.54257928) (0.268,5.15811382) (0.270,3.05200135)
            (0.272,1.30553302) (0.274,0.00000000) (0.276,-1.06138366) (0.278,-1.47448029)
            (0.280,-1.89560466) (0.282,-2.28765890) (0.284,-2.61354516) (0.286,-2.89710480)
            (0.288,-3.18330300) (0.290,-3.46672762) (0.292,-3.74196655) (0.294,-4.00360763)
            (0.296,-4.24623874) (0.298,-4.46444775) (0.300,-4.65282250) (0.302,-4.80595087)
            (0.304,-4.91842074) (0.306,-4.98481995) (0.308,-5.00000000) (0.310,-4.97536520)
            (0.312,-4.92620678) (0.314,-4.85547361) (0.316,-4.76611456) (0.318,-4.66107851)
            (0.320,-4.54331431) (0.322,-4.41577084) (0.324,-4.28139697) (0.326,-4.14314157)
            (0.328,-4.00395352) (0.330,-3.86678166) (0.332,-3.73457489) (0.334,-3.61028207)
            (0.336,-3.49685206) (0.338,-3.38884439) (0.340,-3.27913038) (0.342,-3.16812653)
            (0.344,-3.05624932) (0.346,-2.94391530) (0.348,-2.83154093) (0.350,-2.71954277)
            (0.352,-2.60833728) (0.354,-2.49834101) (0.356,-2.38997043) (0.358,-2.28364207)
            (0.360,-2.17977244) (0.362,-2.07877802) (0.364,-1.98107535) (0.366,-1.88708094)
            (0.368,-1.79721127) (0.370,-1.71188286) (0.372,-1.63151224) (0.374,-1.55651589)
            (0.376,-1.48731031) (0.378,-1.42431204) (0.380,-1.36793756) (0.382,-1.31860340)
            (0.384,-1.27672606) (0.386,-1.24272204) (0.388,-1.21700785) (0.390,-1.20000000)
            (0.392,-1.18756268) (0.394,-1.17528238) (0.396,-1.16315910) (0.398,-1.15119282)
            (0.400,-1.13938352) (0.402,-1.12773118) (0.404,-1.11623580) (0.406,-1.10489736)
            (0.408,-1.09371584) (0.410,-1.08269123) (0.412,-1.07182351) (0.414,-1.06111267)
            (0.416,-1.05055869) (0.418,-1.04016157) (0.420,-1.02992127) (0.422,-1.01983780)
            (0.424,-1.00991113) (0.426,-1.00014125) (0.428,-0.99052815) (0.430,-0.98107180)
            (0.432,-0.97177220) (0.434,-0.96262933) (0.436,-0.95364318) (0.438,-0.94481372)
            (0.440,-0.93614096) (0.442,-0.92762486) (0.444,-0.91926542) (0.446,-0.91106262)
            (0.448,-0.90301644) (0.450,-0.89512688) (0.452,-0.88739391) (0.454,-0.87981753)
            (0.456,-0.87239771) (0.458,-0.86513444) (0.460,-0.85802771) (0.462,-0.85107751)
            (0.464,-0.84428381) (0.466,-0.83764660) (0.468,-0.83116587) (0.470,-0.82484160)
            (0.472,-0.81867378) (0.474,-0.81266240) (0.476,-0.80680743) (0.478,-0.80110887)
            (0.480,-0.79556669) (0.482,-0.79018089) (0.484,-0.78495145) (0.486,-0.77987835)
            (0.488,-0.77496158) (0.490,-0.77020113) (0.492,-0.76559697) (0.494,-0.76114910)
            (0.496,-0.75685750) (0.498,-0.75272215) (0.500,-0.74874305) (0.502,-0.74492017)
            (0.504,-0.74125350) (0.506,-0.73774302) (0.508,-0.73438873) (0.510,-0.73119060)
            (0.512,-0.72814862) (0.514,-0.72526278) (0.516,-0.72253306) (0.518,-0.71995945)
            (0.520,-0.71754193) (0.522,-0.71528048) (0.524,-0.71317510) (0.526,-0.71122577)
            (0.528,-0.70943246) (0.530,-0.70779518) (0.532,-0.70631389) (0.534,-0.70498860)
            (0.536,-0.70381927) (0.538,-0.70280591) (0.540,-0.70194848) (0.542,-0.70124699)
            (0.544,-0.70070141) (0.546,-0.70031173) (0.548,-0.70007793) (0.550,-0.70000000)
            (0.552,-0.70012109) (0.554,-0.70048297) (0.556,-0.70108359) (0.558,-0.70192088)
            (0.560,-0.70299278) (0.562,-0.70429722) (0.564,-0.70583214) (0.566,-0.70759547)
            (0.568,-0.70958516) (0.570,-0.71179913) (0.572,-0.71423532) (0.574,-0.71689167)
            (0.576,-0.71976611) (0.578,-0.72285659) (0.580,-0.72616103) (0.582,-0.72967737)
            (0.584,-0.73340355) (0.586,-0.73733750) (0.588,-0.74147716) (0.590,-0.74582047)
            (0.592,-0.75036537) (0.594,-0.75510977) (0.596,-0.76005164) (0.598,-0.76518889)
            (0.600,-0.77051947) (0.602,-0.77604131) (0.604,-0.78175234) (0.606,-0.78765051)
            (0.608,-0.79373375) (0.610,-0.80000000) (0.612,-0.81130020) (0.614,-0.83196404)
            (0.616,-0.86120755) (0.618,-0.89824678) (0.620,-0.94229776) (0.622,-0.99257654)
            (0.624,-1.04829914) (0.626,-1.10868162) (0.628,-1.17294000) (0.630,-1.24029034)
            (0.632,-1.30994865) (0.634,-1.38113099) (0.636,-1.45305340) (0.638,-1.52493190)
            (0.640,-1.59598254) (0.642,-1.66542137) (0.644,-1.73246441) (0.646,-1.79632770)
            (0.648,-1.85622729) (0.650,-1.91137922) (0.652,-1.96099951) (0.654,-2.00430422)
            (0.656,-2.04050937) (0.658,-2.06883101) (0.660,-2.08848518) (0.662,-2.09868791)
            (0.664,-2.09900362) (0.666,-2.09094740) (0.668,-2.07461719) (0.670,-2.04978574)
            (0.672,-2.01622583) (0.674,-1.97371020) (0.676,-1.92201162) (0.678,-1.86090285)
            (0.680,-1.79015666) (0.682,-1.70954579) (0.684,-1.61884302) (0.686,-1.51782110)
            (0.688,-1.40625279) (0.690,-1.28391085) (0.692,-1.15056805) (0.694,-1.00599714)
            (0.696,-0.84997089) (0.698,-0.68226205) (0.700,-0.50264339) (0.702,-0.31088767)
            (0.704,-0.10676764) (0.706,0.20534303) (0.708,1.15622813) (0.710,2.73459454)
            (0.712,4.82910134) (0.714,7.32840764) (0.716,10.12117253) (0.718,13.09605512)
            (0.720,16.14171449) (0.722,19.14680975) (0.724,22.00000000) (0.726,24.90260976)
            (0.728,28.09160643) (0.730,31.50911340) (0.732,35.09725407) (0.734,38.79815184)
            (0.736,42.55393009) (0.738,46.30671223) (0.740,49.99862165) (0.742,53.57178174)
            (0.744,56.96831590) (0.746,60.13034752) (0.748,63.00000000) (0.750,65.72694167)
            (0.752,68.48071458) (0.754,71.23325274) (0.756,73.95649012) (0.758,76.62236074)
            (0.760,79.20279858) (0.762,81.66973763) (0.764,83.99511189) (0.766,86.15085535)
            (0.768,88.10890201) (0.770,89.84118585) (0.772,91.31964088) (0.774,92.51620108)
            (0.776,93.44178786) (0.778,94.24548672) (0.780,94.88833344) (0.782,95.40500438)
            (0.784,95.83017593) (0.786,96.19852446) (0.788,96.54472634) (0.790,96.90345796)
            (0.792,97.30939569) (0.794,97.79721590) (0.796,98.40159497) (0.798,99.15720928)
            (0.800,100.00000000)
        };
        \end{axis}
    \end{tikzpicture}
    \caption{Time-dependent transvalvular pressure prescribed in the fully dynamic MV simulations. At $t=0$, the valve is in its closed equilibrium configuration under $100\,\mathrm{mmHg}$.}
    \label{f:mv_pressure_waveform}
\end{figure}
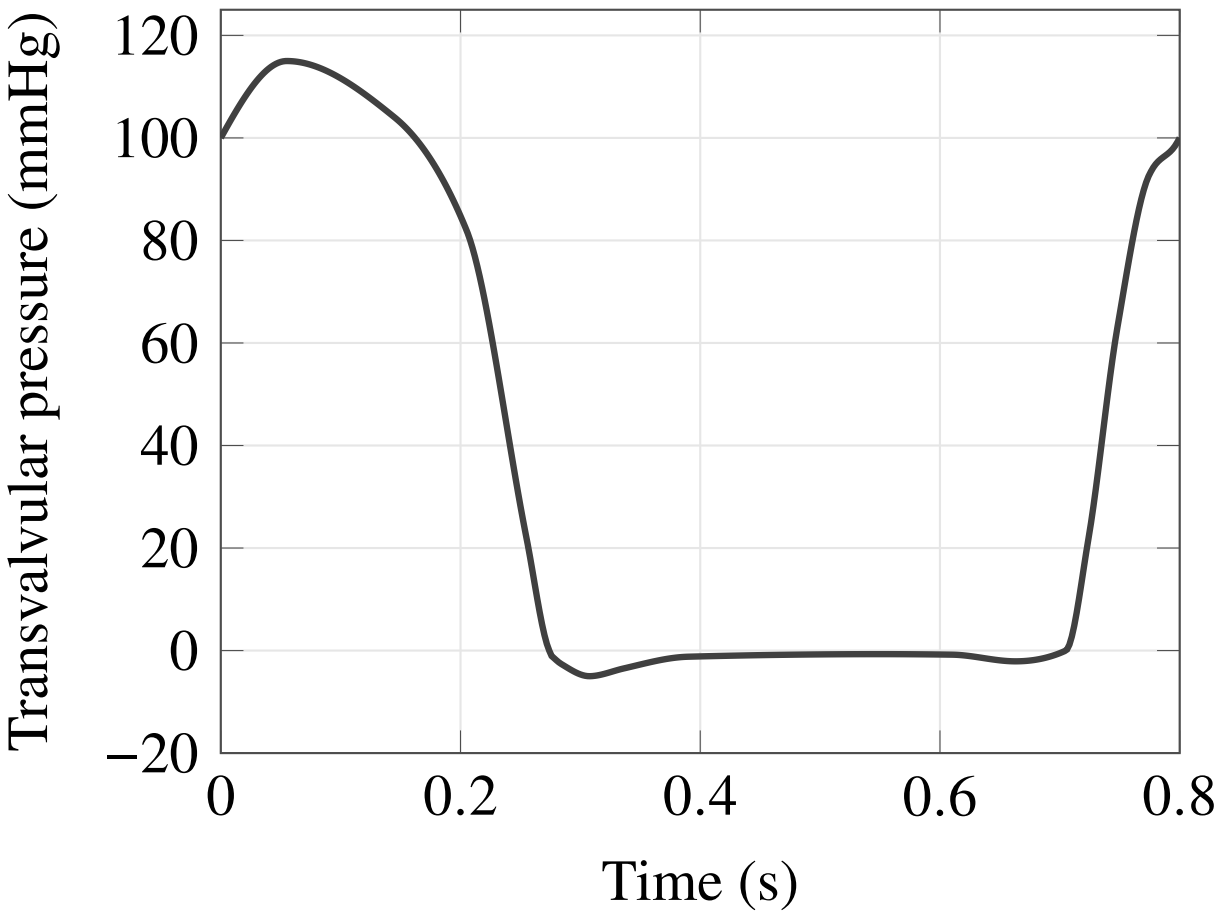

\begin{figure}[!t]\centering
    \includegraphics[width=\textwidth]{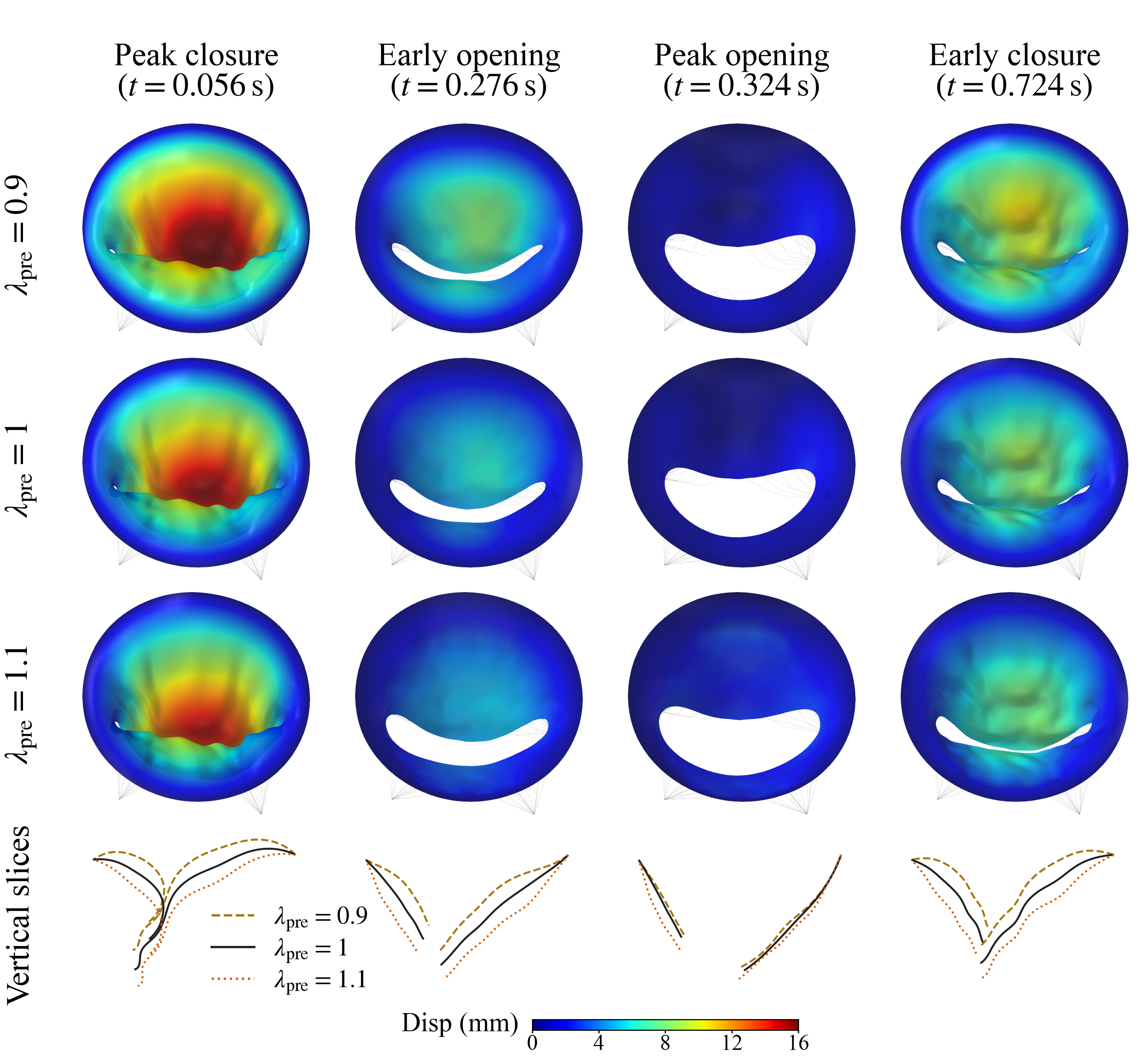}
  \caption{A series of snapshots illustrating the full dynamics of the MV during the entire cardiac cycle described by the waveform shown in Figure~\ref{f:mv_pressure_waveform}. To investigate the effect of chordal prestrain on dynamics, we use $\lambda_{\mathrm{pre}}=0.9$, $1$, and $1.1$. The colormap shows the displacement of the valve leaflet from its reference configuration, and the vertical slices are obtained at the location indicated in Figure~\ref{f:ogden_slice}.}
  \label{f:mv_dynamics}
\end{figure}

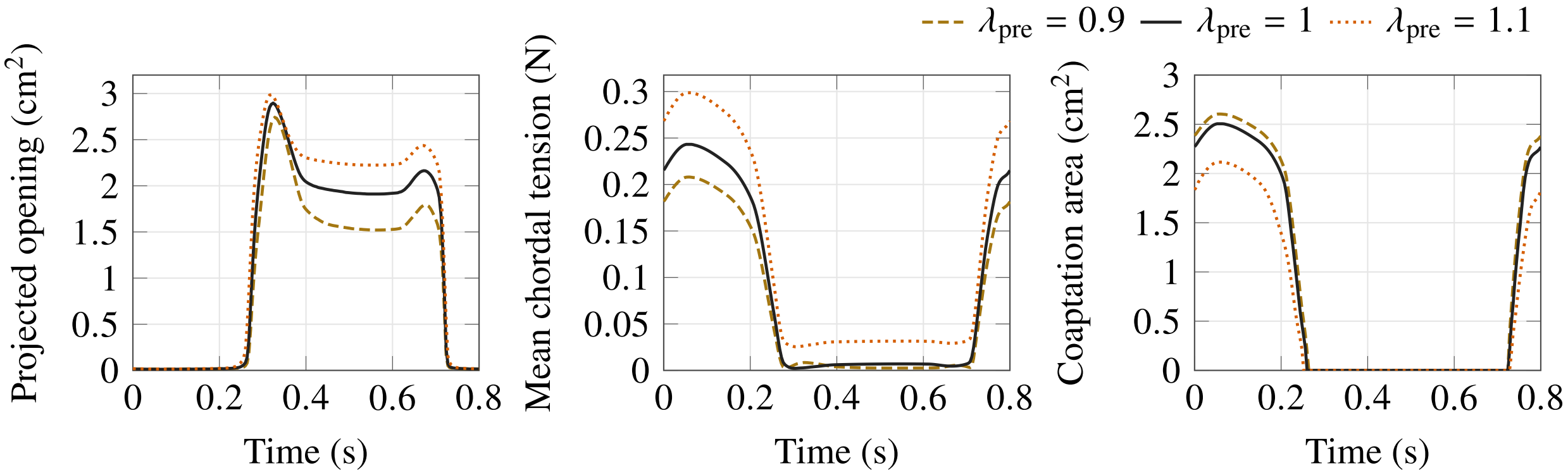
\begin{figure}[!t]
  \centering
  \definecolor{MVPrestrainGold}{HTML}{A47711}
  \definecolor{MVPrestrainBlack}{HTML}{222222}
  \definecolor{MVPrestrainOrange}{HTML}{D55E00}
  \noindent\hbox to \linewidth{
  \kern4.6mm
  \hbox to \linewidth{
  \begin{subfigure}[t]{0.315\linewidth}
    \centering
    \makebox[\linewidth][c]{
    \begin{tikzpicture}[baseline=(current axis.south),
                        trim left=(current axis.west),
                        trim right=(current axis.east)]
      \begin{axis}[
          width=\linewidth,
          height=0.898\linewidth,
          axis lines=box,
          axis line style={black!70},
          tick style={black!70},
          tick label style={font=\small},
          label style={font=\small},
          every axis plot/.append style={line width=0.9pt, mark=none},
          xmin=0, xmax=0.8, ymin=0,
          xtick={0,0.2,0.4,0.6,0.8},
          xticklabel style={/pgf/number format/fixed,
                          /pgf/number format/precision=1},
          yticklabel style={/pgf/number format/fixed},
          scaled ticks=false,
          grid=major,
          grid style={black!10},
          xlabel={Time (s)},
          ymax=3.2,
          ytick={0,0.5,1,1.5,2,2.5,3},
          yticklabel style={/pgf/number format/precision=1},
          ylabel={Projected opening ($\mathrm{cm}^{2}$)},
      ]
        \addplot[MVPrestrainGold, dash pattern=on 3.2pt off 1.5pt] coordinates {
          (0.000,0.01597222222) (0.004,0.01604166667) (0.008,0.01597222222) (0.012,0.01576388889)
          (0.016,0.01611111111) (0.020,0.015625) (0.024,0.01548611111) (0.028,0.01541666667)
          (0.032,0.01548611111) (0.036,0.01520833333) (0.040,0.01513888889) (0.044,0.01513888889)
          (0.048,0.01527777778) (0.052,0.01527777778) (0.056,0.01527777778) (0.060,0.01527777778)
          (0.064,0.01527777778) (0.068,0.01527777778) (0.072,0.01527777778) (0.076,0.01527777778)
          (0.080,0.01527777778) (0.084,0.01513888889) (0.088,0.01513888889) (0.092,0.01506944444)
          (0.096,0.01513888889) (0.100,0.01527777778) (0.104,0.01548611111) (0.108,0.01541666667)
          (0.112,0.01527777778) (0.116,0.01548611111) (0.120,0.01541666667) (0.124,0.01583333333)
          (0.128,0.01590277778) (0.132,0.01569444444) (0.136,0.01597222222) (0.140,0.01583333333)
          (0.144,0.01569444444) (0.148,0.01583333333) (0.152,0.01576388889) (0.156,0.01597222222)
          (0.160,0.01597222222) (0.164,0.01604166667) (0.168,0.01604166667) (0.172,0.01659722222)
          (0.176,0.016875) (0.180,0.01652777778) (0.184,0.01652777778) (0.188,0.01694444444)
          (0.192,0.01736111111) (0.196,0.01736111111) (0.200,0.0175) (0.204,0.01777777778)
          (0.208,0.018125) (0.212,0.018125) (0.216,0.01875) (0.220,0.01909722222)
          (0.224,0.01951388889) (0.228,0.02020833333) (0.232,0.02083333333) (0.236,0.02166666667)
          (0.240,0.02284722222) (0.244,0.02416666667) (0.248,0.02569444444) (0.252,0.02854166667)
          (0.256,0.03555555556) (0.260,0.04958333333) (0.264,0.079375) (0.268,0.1816666667)
          (0.272,0.4358333333) (0.276,0.7575) (0.280,1.034583333) (0.284,1.267152778)
          (0.288,1.452152778) (0.292,1.620902778) (0.296,1.802361111) (0.300,1.991111111)
          (0.304,2.174722222) (0.308,2.345277778) (0.312,2.487361111) (0.316,2.601666667)
          (0.320,2.677777778) (0.324,2.724791667) (0.328,2.741388889) (0.332,2.732291667)
          (0.336,2.704375) (0.340,2.668958333) (0.344,2.61875) (0.348,2.564513889)
          (0.352,2.501597222) (0.356,2.430902778) (0.360,2.358958333) (0.364,2.282916667)
          (0.368,2.204652778) (0.372,2.128472222) (0.376,2.051736111) (0.380,1.977708333)
          (0.384,1.909097222) (0.388,1.850208333) (0.392,1.802986111) (0.396,1.767916667)
          (0.400,1.744375) (0.404,1.724375) (0.408,1.706597222) (0.412,1.690486111)
          (0.416,1.675277778) (0.420,1.660138889) (0.424,1.646736111) (0.428,1.636597222)
          (0.432,1.624166667) (0.436,1.613333333) (0.440,1.603888889) (0.444,1.595972222)
          (0.448,1.588194444) (0.452,1.582013889) (0.456,1.577291667) (0.460,1.572291667)
          (0.464,1.568402778) (0.468,1.565486111) (0.472,1.562222222) (0.476,1.558194444)
          (0.480,1.555069444) (0.484,1.552291667) (0.488,1.549513889) (0.492,1.546666667)
          (0.496,1.543680556) (0.500,1.541319444) (0.504,1.537638889) (0.508,1.535)
          (0.512,1.533125) (0.516,1.531944444) (0.520,1.530694444) (0.524,1.529236111)
          (0.528,1.528541667) (0.532,1.526527778) (0.536,1.525208333) (0.540,1.524097222)
          (0.544,1.522916667) (0.548,1.521875) (0.552,1.521597222) (0.556,1.521597222)
          (0.560,1.521111111) (0.564,1.520972222) (0.568,1.521111111) (0.572,1.521319444)
          (0.576,1.521736111) (0.580,1.522013889) (0.584,1.523125) (0.588,1.523819444)
          (0.592,1.525347222) (0.596,1.526180556) (0.600,1.527847222) (0.604,1.528888889)
          (0.608,1.530694444) (0.612,1.533541667) (0.616,1.536736111) (0.620,1.543680556)
          (0.624,1.552569444) (0.628,1.567638889) (0.632,1.583680556) (0.636,1.604097222)
          (0.640,1.626666667) (0.644,1.648194444) (0.648,1.669236111) (0.652,1.691805556)
          (0.656,1.715416667) (0.660,1.736597222) (0.664,1.759652778) (0.668,1.776527778)
          (0.672,1.788055556) (0.676,1.793680556) (0.680,1.789166667) (0.684,1.777083333)
          (0.688,1.751597222) (0.692,1.718055556) (0.696,1.677361111) (0.700,1.633541667)
          (0.704,1.582222222) (0.708,1.508680556) (0.712,1.336458333) (0.716,1.066597222)
          (0.720,0.6268055556) (0.724,0.1536111111) (0.728,0.050625) (0.732,0.02993055556)
          (0.736,0.02486111111) (0.740,0.02201388889) (0.744,0.02104166667) (0.748,0.02048611111)
          (0.752,0.01965277778) (0.756,0.01909722222) (0.760,0.01819444444) (0.764,0.01805555556)
          (0.768,0.01729166667) (0.772,0.01729166667) (0.776,0.01680555556) (0.780,0.01673611111)
          (0.784,0.01659722222) (0.788,0.016875) (0.792,0.01680555556) (0.796,0.01638888889)
          (0.800,0.01597222222)
        };
        \addplot[MVPrestrainBlack, solid] coordinates {
          (0.000,0.01465277778) (0.004,0.01458333333) (0.008,0.01444444444) (0.012,0.01402777778)
          (0.016,0.01388888889) (0.020,0.01340277778) (0.024,0.01368055556) (0.028,0.01354166667)
          (0.032,0.013125) (0.036,0.01298611111) (0.040,0.01277777778) (0.044,0.01270833333)
          (0.048,0.01236111111) (0.052,0.01222222222) (0.056,0.01222222222) (0.060,0.01222222222)
          (0.064,0.01222222222) (0.068,0.01222222222) (0.072,0.01222222222) (0.076,0.01236111111)
          (0.080,0.01236111111) (0.084,0.01270833333) (0.088,0.01284722222) (0.092,0.01284722222)
          (0.096,0.01298611111) (0.100,0.01305555556) (0.104,0.01305555556) (0.108,0.01340277778)
          (0.112,0.01340277778) (0.116,0.01354166667) (0.120,0.01354166667) (0.124,0.01368055556)
          (0.128,0.01368055556) (0.132,0.01361111111) (0.136,0.01388888889) (0.140,0.01388888889)
          (0.144,0.01388888889) (0.148,0.01395833333) (0.152,0.01416666667) (0.156,0.01444444444)
          (0.160,0.01451388889) (0.164,0.01472222222) (0.168,0.015) (0.172,0.01527777778)
          (0.176,0.01555555556) (0.180,0.015625) (0.184,0.01576388889) (0.188,0.01625)
          (0.192,0.01645833333) (0.196,0.01701388889) (0.200,0.01743055556) (0.204,0.01805555556)
          (0.208,0.01826388889) (0.212,0.01881944444) (0.216,0.01930555556) (0.220,0.02041666667)
          (0.224,0.02111111111) (0.228,0.02263888889) (0.232,0.02430555556) (0.236,0.02583333333)
          (0.240,0.02826388889) (0.244,0.03125) (0.248,0.036875) (0.252,0.04645833333)
          (0.256,0.06076388889) (0.260,0.08340277778) (0.264,0.1405555556) (0.268,0.3258333333)
          (0.272,0.7076388889) (0.276,1.089305556) (0.280,1.417777778) (0.284,1.675)
          (0.288,1.886944444) (0.292,2.072083333) (0.296,2.242708333) (0.300,2.406111111)
          (0.304,2.55625) (0.308,2.682986111) (0.312,2.783055556) (0.316,2.85125)
          (0.320,2.884166667) (0.324,2.895347222) (0.328,2.884027778) (0.332,2.859166667)
          (0.336,2.819583333) (0.340,2.776527778) (0.344,2.726875) (0.348,2.672777778)
          (0.352,2.614027778) (0.356,2.551319444) (0.360,2.48625) (0.364,2.421944444)
          (0.368,2.360347222) (0.372,2.298402778) (0.376,2.241666667) (0.380,2.191180556)
          (0.384,2.144236111) (0.388,2.108194444) (0.392,2.080972222) (0.396,2.059236111)
          (0.400,2.043541667) (0.404,2.030972222) (0.408,2.020486111) (0.412,2.011458333)
          (0.416,2.002013889) (0.420,1.995416667) (0.424,1.990138889) (0.428,1.982013889)
          (0.432,1.977569444) (0.436,1.974166667) (0.440,1.970208333) (0.444,1.965833333)
          (0.448,1.962013889) (0.452,1.958819444) (0.456,1.955486111) (0.460,1.952916667)
          (0.464,1.949166667) (0.468,1.946805556) (0.472,1.944444444) (0.476,1.941527778)
          (0.480,1.938541667) (0.484,1.936388889) (0.488,1.9325) (0.492,1.928472222)
          (0.496,1.926875) (0.500,1.925208333) (0.504,1.923194444) (0.508,1.921319444)
          (0.512,1.919791667) (0.516,1.918402778) (0.520,1.917222222) (0.524,1.916666667)
          (0.528,1.915486111) (0.532,1.914027778) (0.536,1.913263889) (0.540,1.911736111)
          (0.544,1.911111111) (0.548,1.911111111) (0.552,1.911111111) (0.556,1.911111111)
          (0.560,1.911111111) (0.564,1.911111111) (0.568,1.911111111) (0.572,1.911388889)
          (0.576,1.911805556) (0.580,1.912152778) (0.584,1.913194444) (0.588,1.914583333)
          (0.592,1.916180556) (0.596,1.917847222) (0.600,1.919166667) (0.604,1.920555556)
          (0.608,1.922152778) (0.612,1.924305556) (0.616,1.931041667) (0.620,1.935763889)
          (0.624,1.946111111) (0.628,1.958819444) (0.632,1.977708333) (0.636,1.9975)
          (0.640,2.018333333) (0.644,2.044027778) (0.648,2.069027778) (0.652,2.093263889)
          (0.656,2.113958333) (0.660,2.132986111) (0.664,2.148819444) (0.668,2.158333333)
          (0.672,2.163402778) (0.676,2.162152778) (0.680,2.153472222) (0.684,2.137916667)
          (0.688,2.117847222) (0.692,2.090902778) (0.696,2.052916667) (0.700,2.010069444)
          (0.704,1.957222222) (0.708,1.875) (0.712,1.690763889) (0.716,1.331527778)
          (0.720,0.8099305556) (0.724,0.2250694444) (0.728,0.073125) (0.732,0.04104166667)
          (0.736,0.03166666667) (0.740,0.02673611111) (0.744,0.02423611111) (0.748,0.02236111111)
          (0.752,0.02104166667) (0.756,0.02006944444) (0.760,0.01895833333) (0.764,0.01798611111)
          (0.768,0.0175) (0.772,0.01625) (0.776,0.01590277778) (0.780,0.01548611111)
          (0.784,0.01555555556) (0.788,0.01569444444) (0.792,0.01520833333) (0.796,0.01527777778)
          (0.800,0.01506944444)
        };
        \addplot[MVPrestrainOrange, dash pattern=on 0.85pt off 1.45pt] coordinates {
          (0.000,0.01805555556) (0.004,0.01805555556) (0.008,0.01736111111) (0.012,0.01729166667)
          (0.016,0.01722222222) (0.020,0.01715277778) (0.024,0.01666666667) (0.028,0.01576388889)
          (0.032,0.015625) (0.036,0.01548611111) (0.040,0.01548611111) (0.044,0.01527777778)
          (0.048,0.01527777778) (0.052,0.01527777778) (0.056,0.01527777778) (0.060,0.01527777778)
          (0.064,0.01527777778) (0.068,0.01527777778) (0.072,0.01527777778) (0.076,0.01527777778)
          (0.080,0.01527777778) (0.084,0.01527777778) (0.088,0.01527777778) (0.092,0.01548611111)
          (0.096,0.01548611111) (0.100,0.01548611111) (0.104,0.015625) (0.108,0.01569444444)
          (0.112,0.01583333333) (0.116,0.01604166667) (0.120,0.01673611111) (0.124,0.01673611111)
          (0.128,0.01680555556) (0.132,0.01715277778) (0.136,0.01715277778) (0.140,0.01736111111)
          (0.144,0.01743055556) (0.148,0.0175) (0.152,0.0175) (0.156,0.01763888889)
          (0.160,0.018125) (0.164,0.018125) (0.168,0.01854166667) (0.172,0.01868055556)
          (0.176,0.01902777778) (0.180,0.01965277778) (0.184,0.02034722222) (0.188,0.02055555556)
          (0.192,0.02076388889) (0.196,0.02152777778) (0.200,0.02180555556) (0.204,0.0225)
          (0.208,0.02340277778) (0.212,0.02430555556) (0.216,0.02513888889) (0.220,0.02645833333)
          (0.224,0.02861111111) (0.228,0.03118055556) (0.232,0.03520833333) (0.236,0.040625)
          (0.240,0.05020833333) (0.244,0.06159722222) (0.248,0.07736111111) (0.252,0.1)
          (0.256,0.135625) (0.260,0.2209722222) (0.264,0.4790277778) (0.268,0.8492361111)
          (0.272,1.252361111) (0.276,1.636388889) (0.280,1.946180556) (0.284,2.17125)
          (0.288,2.341111111) (0.292,2.481458333) (0.296,2.606458333) (0.300,2.720277778)
          (0.304,2.819861111) (0.308,2.902083333) (0.312,2.956111111) (0.316,2.983055556)
          (0.320,2.987638889) (0.324,2.973194444) (0.328,2.940694444) (0.332,2.898263889)
          (0.336,2.851875) (0.340,2.800902778) (0.344,2.745277778) (0.348,2.692569444)
          (0.352,2.639791667) (0.356,2.589375) (0.360,2.54125) (0.364,2.503888889)
          (0.368,2.465) (0.372,2.431944444) (0.376,2.402569444) (0.380,2.376319444)
          (0.384,2.354027778) (0.388,2.335902778) (0.392,2.320763889) (0.396,2.309305556)
          (0.400,2.303055556) (0.404,2.298680556) (0.408,2.294722222) (0.412,2.289166667)
          (0.416,2.285555556) (0.420,2.281527778) (0.424,2.277291667) (0.428,2.275416667)
          (0.432,2.272152778) (0.436,2.268888889) (0.440,2.265416667) (0.444,2.262986111)
          (0.448,2.260138889) (0.452,2.256805556) (0.456,2.253888889) (0.460,2.251666667)
          (0.464,2.248125) (0.468,2.245763889) (0.472,2.244375) (0.476,2.242569444)
          (0.480,2.24125) (0.484,2.239444444) (0.488,2.237222222) (0.492,2.235902778)
          (0.496,2.234583333) (0.500,2.233194444) (0.504,2.231944444) (0.508,2.230277778)
          (0.512,2.228541667) (0.516,2.227291667) (0.520,2.226944444) (0.524,2.226041667)
          (0.528,2.225347222) (0.532,2.225347222) (0.536,2.225347222) (0.540,2.224722222)
          (0.544,2.224513889) (0.548,2.224513889) (0.552,2.224513889) (0.556,2.224513889)
          (0.560,2.224513889) (0.564,2.224513889) (0.568,2.224513889) (0.572,2.224513889)
          (0.576,2.224513889) (0.580,2.224861111) (0.584,2.225347222) (0.588,2.226458333)
          (0.592,2.227708333) (0.596,2.228541667) (0.600,2.230069444) (0.604,2.231319444)
          (0.608,2.233958333) (0.612,2.235555556) (0.616,2.239166667) (0.620,2.245277778)
          (0.624,2.254236111) (0.628,2.268402778) (0.632,2.284791667) (0.636,2.303125)
          (0.640,2.322777778) (0.644,2.343958333) (0.648,2.365347222) (0.652,2.385625)
          (0.656,2.404791667) (0.660,2.417430556) (0.664,2.431180556) (0.668,2.435694444)
          (0.672,2.436319444) (0.676,2.429791667) (0.680,2.419791667) (0.684,2.401736111)
          (0.688,2.380208333) (0.692,2.3525) (0.696,2.317430556) (0.700,2.279444444)
          (0.704,2.229027778) (0.708,2.148055556) (0.712,1.95125) (0.716,1.588055556)
          (0.720,1.079444444) (0.724,0.5281944444) (0.728,0.1534722222) (0.732,0.08444444444)
          (0.736,0.05805555556) (0.740,0.04388888889) (0.744,0.03576388889) (0.748,0.03055555556)
          (0.752,0.02770833333) (0.756,0.02597222222) (0.760,0.02388888889) (0.764,0.02277777778)
          (0.768,0.02125) (0.772,0.02048611111) (0.776,0.02020833333) (0.780,0.02006944444)
          (0.784,0.01916666667) (0.788,0.01895833333) (0.792,0.01881944444) (0.796,0.01861111111)
          (0.800,0.018125)
        };
      \end{axis}
    \end{tikzpicture}
    }
    \phantomsubcaption
    \label{f:mv_dynamics_metrics_opening}
  \end{subfigure}\hfill
  \begin{subfigure}[t]{0.315\linewidth}
    \centering
    \makebox[\linewidth][c]{
    \begin{tikzpicture}[baseline=(current axis.south),
                        trim left=(current axis.west),
                        trim right=(current axis.east)]
      \begin{axis}[
          width=\linewidth,
          height=0.898\linewidth,
          axis lines=box,
          axis line style={black!70},
          tick style={black!70},
          tick label style={font=\small},
          label style={font=\small},
          every axis plot/.append style={line width=0.9pt, mark=none},
          xmin=0, xmax=0.8, ymin=0,
          xtick={0,0.2,0.4,0.6,0.8},
          xticklabel style={/pgf/number format/fixed,
                          /pgf/number format/precision=1},
          yticklabel style={/pgf/number format/fixed},
          scaled ticks=false,
          grid=major,
          grid style={black!10},
          xlabel={Time (s)},
          ymax=0.31771916,
          ytick={0,0.05,0.10,0.15,0.20,0.25,0.30},
          yticklabel style={/pgf/number format/precision=2},
          ylabel={Mean chordal tension (N)},
      ]
        \addplot[MVPrestrainGold, dash pattern=on 3.2pt off 1.5pt] coordinates {
          (0.000,0.1817189901) (0.004,0.1842747944) (0.008,0.1873739659) (0.012,0.1901303632)
          (0.016,0.1928763625) (0.020,0.1954428893) (0.024,0.1978289483) (0.028,0.2000589521)
          (0.032,0.2020781942) (0.036,0.2038090417) (0.040,0.2053322926) (0.044,0.2064970335)
          (0.048,0.2073640289) (0.052,0.2078513806) (0.056,0.2079993855) (0.060,0.2079993855)
          (0.064,0.2077722259) (0.068,0.2074955879) (0.072,0.207305531) (0.076,0.2066220727)
          (0.080,0.2061105486) (0.084,0.2054899852) (0.088,0.2047720923) (0.092,0.2039934707)
          (0.096,0.2031027772) (0.100,0.2021724684) (0.104,0.2011990973) (0.108,0.2001637453)
          (0.112,0.1990822967) (0.116,0.197972354) (0.120,0.1968036673) (0.124,0.1955820612)
          (0.128,0.1943355416) (0.132,0.1930710333) (0.136,0.191798837) (0.140,0.1904872172)
          (0.144,0.1891588982) (0.148,0.1877810656) (0.152,0.1862805562) (0.156,0.1846525242)
          (0.160,0.1828452018) (0.164,0.1808887853) (0.168,0.1787652829) (0.172,0.1764685747)
          (0.176,0.1740046113) (0.180,0.1713600921) (0.184,0.1685327873) (0.188,0.165519011)
          (0.192,0.1623120577) (0.196,0.1589086368) (0.200,0.1552995898) (0.204,0.1514811787)
          (0.208,0.1471910777) (0.212,0.1416306448) (0.216,0.1349287961) (0.220,0.1272245524)
          (0.224,0.1187417594) (0.228,0.1096168179) (0.232,0.1000106575) (0.236,0.0901002458)
          (0.240,0.07996571334) (0.244,0.06993171182) (0.248,0.06010888982) (0.252,0.05058884281)
          (0.256,0.04158295789) (0.260,0.0323600876) (0.264,0.02270774077) (0.268,0.01387478597)
          (0.272,0.007382310818) (0.276,0.003723968371) (0.280,0.002445203107) (0.284,0.002244253)
          (0.288,0.003176884147) (0.292,0.00377788383) (0.296,0.004590730608) (0.300,0.005466007507)
          (0.304,0.006334648206) (0.308,0.007039261177) (0.312,0.00752319593) (0.316,0.007884187464)
          (0.320,0.008195507164) (0.324,0.008467041602) (0.328,0.008404101803) (0.332,0.008307560683)
          (0.336,0.00812065827) (0.340,0.007937730623) (0.344,0.00773090736) (0.348,0.007501230293)
          (0.352,0.00729451517) (0.356,0.007037456668) (0.360,0.006690620316) (0.364,0.006374775199)
          (0.368,0.006028104061) (0.372,0.005660110919) (0.376,0.005308521045) (0.380,0.004926776299)
          (0.384,0.004582111925) (0.388,0.00429720145) (0.392,0.004087806424) (0.396,0.003935813311)
          (0.400,0.003821282344) (0.404,0.003733440046) (0.408,0.003660098085) (0.412,0.003572530335)
          (0.416,0.003471142173) (0.420,0.003389942756) (0.424,0.003318742773) (0.428,0.003236692755)
          (0.432,0.003169850989) (0.436,0.003102703079) (0.440,0.003032054538) (0.444,0.002968801817)
          (0.448,0.00290821039) (0.452,0.002860414117) (0.456,0.002819689855) (0.460,0.002783666894)
          (0.464,0.002746324887) (0.468,0.002710665231) (0.472,0.002680720386) (0.476,0.002655135259)
          (0.480,0.002633829666) (0.484,0.002615999562) (0.488,0.00259963685) (0.492,0.0025875405)
          (0.496,0.002575598328) (0.500,0.00256194173) (0.504,0.002550132268) (0.508,0.002540278531)
          (0.512,0.00253160402) (0.516,0.002524182491) (0.520,0.002517035892) (0.524,0.002511914063)
          (0.528,0.002507325194) (0.532,0.002503458364) (0.536,0.002504748227) (0.540,0.0025100408)
          (0.544,0.002518086081) (0.548,0.002525231038) (0.552,0.002524656254) (0.556,0.002525057299)
          (0.560,0.002525619504) (0.564,0.002526459068) (0.568,0.002528659919) (0.572,0.002531924362)
          (0.576,0.002535194385) (0.580,0.00254010397) (0.584,0.002545883274) (0.588,0.002553486908)
          (0.592,0.002561476023) (0.596,0.002570843256) (0.600,0.002580262726) (0.604,0.00259110788)
          (0.608,0.00260279936) (0.612,0.00261383043) (0.616,0.002625220164) (0.620,0.002639061757)
          (0.624,0.002672948755) (0.628,0.002739935172) (0.632,0.002843049144) (0.636,0.002986952941)
          (0.640,0.003164290149) (0.644,0.003394380006) (0.648,0.00366016751) (0.652,0.003955871922)
          (0.656,0.004298736078) (0.660,0.004663775754) (0.664,0.004997728919) (0.668,0.0052510406)
          (0.672,0.005433947455) (0.676,0.005523997753) (0.680,0.005520514612) (0.684,0.005444575271)
          (0.688,0.005206884969) (0.692,0.004869789261) (0.696,0.004487176534) (0.700,0.004000692142)
          (0.704,0.003517198818) (0.708,0.003070728045) (0.712,0.004293147909) (0.716,0.01282869659)
          (0.720,0.02612275041) (0.724,0.03987433863) (0.728,0.05267181799) (0.732,0.06566706271)
          (0.736,0.07922769817) (0.740,0.09275873071) (0.744,0.1053320417) (0.748,0.1161559838)
          (0.752,0.1258599414) (0.756,0.1354781987) (0.760,0.1447519981) (0.764,0.1532233349)
          (0.768,0.1605038195) (0.772,0.1662275406) (0.776,0.1700871997) (0.780,0.1726070097)
          (0.784,0.174317046) (0.788,0.1755815005) (0.792,0.1768900097) (0.796,0.1787812633)
          (0.800,0.1815065624)
        };
        \addplot[MVPrestrainBlack, solid] coordinates {
          (0.000,0.2153571353) (0.004,0.2181482328) (0.008,0.2214456417) (0.012,0.2244033919)
          (0.016,0.2272842181) (0.020,0.2300158113) (0.024,0.2325690273) (0.028,0.234939103)
          (0.032,0.2370473957) (0.036,0.2389114746) (0.040,0.2404662731) (0.044,0.2417239225)
          (0.048,0.242636316) (0.052,0.2431660074) (0.056,0.2431660074) (0.060,0.2431660074)
          (0.064,0.2431660074) (0.068,0.242873659) (0.072,0.2423183046) (0.076,0.2418536033)
          (0.080,0.2412455911) (0.084,0.2405846123) (0.088,0.2398219817) (0.092,0.2389964565)
          (0.096,0.2380921312) (0.100,0.2371146985) (0.104,0.2360869647) (0.108,0.2349777554)
          (0.112,0.2338303986) (0.116,0.2326320212) (0.120,0.2313909589) (0.124,0.2301081428)
          (0.128,0.2287928213) (0.132,0.2274468469) (0.136,0.2260747207) (0.140,0.2246845535)
          (0.144,0.2232780676) (0.148,0.2218233123) (0.152,0.2202243309) (0.156,0.2184608938)
          (0.160,0.2165407008) (0.164,0.2144419358) (0.168,0.2121627306) (0.172,0.2097005311)
          (0.176,0.2070438926) (0.180,0.2042048985) (0.184,0.2011443608) (0.188,0.1978907194)
          (0.192,0.1944243159) (0.196,0.1907399635) (0.200,0.186828104) (0.204,0.1826817313)
          (0.208,0.177973438) (0.212,0.1718852847) (0.216,0.1645248169) (0.220,0.1560478296)
          (0.224,0.1466509183) (0.228,0.1364233792) (0.232,0.1255850681) (0.236,0.1143047535)
          (0.240,0.1027921928) (0.244,0.09119219528) (0.248,0.0797380773) (0.252,0.06852812374)
          (0.256,0.05790754053) (0.260,0.04655987995) (0.264,0.03438951742) (0.268,0.02306686032)
          (0.272,0.01422181064) (0.276,0.008677071345) (0.280,0.006265964751) (0.284,0.004742165091)
          (0.288,0.003721852417) (0.292,0.002942648407) (0.296,0.002416305241) (0.300,0.002182336314)
          (0.304,0.002174206134) (0.308,0.002298224999) (0.312,0.002456967113) (0.316,0.002582095049)
          (0.320,0.002678004808) (0.324,0.002799020203) (0.328,0.002966652412) (0.332,0.003178230696)
          (0.336,0.003396073055) (0.340,0.003611864983) (0.344,0.003788933291) (0.348,0.00397107042)
          (0.352,0.004133736609) (0.356,0.004319274067) (0.360,0.004521622222) (0.364,0.004741404952)
          (0.368,0.004966771223) (0.372,0.005178137557) (0.376,0.00538540359) (0.380,0.005579772675)
          (0.384,0.005752070835) (0.388,0.005892727704) (0.392,0.005990796518) (0.396,0.006058870162)
          (0.400,0.006118491256) (0.404,0.006169694555) (0.408,0.006217844722) (0.412,0.006263209338)
          (0.416,0.0063085838) (0.420,0.006347828041) (0.424,0.00638608907) (0.428,0.006424314577)
          (0.432,0.006460001189) (0.436,0.006493745485) (0.440,0.006526443144) (0.444,0.006557859387)
          (0.448,0.00658805555) (0.452,0.006616728305) (0.456,0.006644183895) (0.460,0.00667054652)
          (0.464,0.006695985717) (0.468,0.006720043851) (0.472,0.00674319556) (0.476,0.006765375141)
          (0.480,0.006786473224) (0.484,0.006806555281) (0.488,0.006825256721) (0.492,0.006843109544)
          (0.496,0.006859866408) (0.500,0.006875479543) (0.504,0.006889978547) (0.508,0.006903376393)
          (0.512,0.006915802905) (0.516,0.00692686644) (0.520,0.006936785061) (0.524,0.006945623427)
          (0.528,0.006953324587) (0.532,0.006959875621) (0.536,0.00696531044) (0.540,0.006969648809)
          (0.544,0.006972879897) (0.548,0.006972879897) (0.552,0.006972879897) (0.556,0.006972879897)
          (0.560,0.006972879897) (0.564,0.006972879897) (0.568,0.006972879897) (0.572,0.006959501801)
          (0.576,0.006946006174) (0.580,0.006935155916) (0.584,0.006923094001) (0.588,0.006908999713)
          (0.592,0.006893142157) (0.596,0.006875843078) (0.600,0.006857207647) (0.604,0.006837300096)
          (0.608,0.00681600549) (0.612,0.006788610838) (0.616,0.006722386019) (0.620,0.006602558679)
          (0.624,0.006437578066) (0.628,0.006239377379) (0.632,0.006013442246) (0.636,0.005767645573)
          (0.640,0.005523885061) (0.644,0.005286822306) (0.648,0.005071009475) (0.652,0.004884072945)
          (0.656,0.004736276813) (0.660,0.004635572179) (0.664,0.004591393352) (0.668,0.004602346907)
          (0.672,0.004664284738) (0.676,0.004782549457) (0.680,0.004954396852) (0.684,0.005192387286)
          (0.688,0.005516163574) (0.692,0.005920377486) (0.696,0.00638884195) (0.700,0.006956997307)
          (0.704,0.007645717299) (0.708,0.009359497514) (0.712,0.01469770805) (0.716,0.02449591217)
          (0.720,0.03800635434) (0.724,0.0537997023) (0.728,0.06995883731) (0.732,0.08576714805)
          (0.736,0.1017636595) (0.740,0.1172937204) (0.744,0.1316078788) (0.748,0.1438059099)
          (0.752,0.1545559838) (0.756,0.165255843) (0.760,0.1754402779) (0.764,0.1846539905)
          (0.768,0.1925186653) (0.772,0.1987294666) (0.776,0.2028776927) (0.780,0.2055904126)
          (0.784,0.2074280274) (0.788,0.2087863144) (0.792,0.2102059624) (0.796,0.2121972292)
          (0.800,0.2151648957)
        };
        \addplot[MVPrestrainOrange, dash pattern=on 0.85pt off 1.45pt] coordinates {
          (0.000,0.2683509238) (0.004,0.2714746768) (0.008,0.2750937812) (0.012,0.278314453)
          (0.016,0.2814377456) (0.020,0.2844151027) (0.024,0.2871993862) (0.028,0.2897688586)
          (0.032,0.2920474549) (0.036,0.2940702067) (0.040,0.2958002268) (0.044,0.2971306611)
          (0.048,0.2981148699) (0.052,0.2986998897) (0.056,0.2986998897) (0.060,0.2986998897)
          (0.064,0.2986998897) (0.068,0.2982387203) (0.072,0.297777732) (0.076,0.2972432705)
          (0.080,0.2966029908) (0.084,0.2958642852) (0.088,0.2950352562) (0.092,0.2941447455)
          (0.096,0.2931430598) (0.100,0.2921070337) (0.104,0.2909830657) (0.108,0.2897821932)
          (0.112,0.2885184719) (0.116,0.2872248797) (0.120,0.2858774337) (0.124,0.2844820973)
          (0.128,0.2830497847) (0.132,0.2815724808) (0.136,0.280076902) (0.140,0.2785574754)
          (0.144,0.2770203849) (0.148,0.2754324424) (0.152,0.273678604) (0.156,0.2717463956)
          (0.160,0.2696286847) (0.164,0.2673204799) (0.168,0.2648136496) (0.172,0.2621052954)
          (0.176,0.2591856476) (0.180,0.256040904) (0.184,0.2526475315) (0.188,0.249008873)
          (0.192,0.2451240014) (0.196,0.24099436) (0.200,0.2366073633) (0.204,0.2319535791)
          (0.208,0.2266873001) (0.212,0.2198285257) (0.216,0.2114578801) (0.220,0.2018189361)
          (0.224,0.1910945319) (0.228,0.1794222006) (0.232,0.1669956289) (0.236,0.1540879241)
          (0.240,0.1407819628) (0.244,0.1273029261) (0.248,0.1139767997) (0.252,0.1008905189)
          (0.256,0.08825308304) (0.260,0.07464049303) (0.264,0.06056764807) (0.268,0.04792082296)
          (0.272,0.03826960762) (0.276,0.03243238132) (0.280,0.03003431716) (0.284,0.02862153272)
          (0.288,0.02764454699) (0.292,0.02682374636) (0.296,0.02615629386) (0.300,0.02568928927)
          (0.304,0.02542314099) (0.308,0.02538313157) (0.312,0.0255372299) (0.316,0.02577870074)
          (0.320,0.02607125228) (0.324,0.02639394759) (0.328,0.02672373634) (0.332,0.02703703867)
          (0.336,0.02731499075) (0.340,0.02755761694) (0.344,0.02781561507) (0.348,0.02808627177)
          (0.352,0.02837511166) (0.356,0.02868155877) (0.360,0.02898787478) (0.364,0.02928882618)
          (0.368,0.02957810546) (0.372,0.02984776454) (0.376,0.03008841673) (0.380,0.03029368111)
          (0.384,0.03045676807) (0.388,0.03057168015) (0.392,0.03063767934) (0.396,0.03067841048)
          (0.400,0.03071597688) (0.404,0.03075645397) (0.408,0.03079544932) (0.412,0.03083217924)
          (0.416,0.03086840474) (0.420,0.0309042795) (0.424,0.030938455) (0.428,0.03097193136)
          (0.432,0.03100437915) (0.436,0.03103577092) (0.440,0.03106621317) (0.444,0.03109564764)
          (0.448,0.03112409509) (0.452,0.03115151637) (0.456,0.03117787449) (0.460,0.03120319834)
          (0.464,0.03122750067) (0.468,0.03125075172) (0.472,0.03127294375) (0.476,0.03129407992)
          (0.480,0.03131413777) (0.484,0.03133314903) (0.488,0.03135111807) (0.492,0.03136800941)
          (0.496,0.03138380891) (0.500,0.03139852468) (0.504,0.03141215224) (0.508,0.03142468933)
          (0.512,0.03143613186) (0.516,0.03144648195) (0.520,0.03145573628) (0.524,0.03146390072)
          (0.528,0.03147097313) (0.532,0.03147097313) (0.536,0.03147097313) (0.540,0.03148139455)
          (0.544,0.03148808769) (0.548,0.03148808769) (0.552,0.03148808769) (0.556,0.03148808769)
          (0.560,0.03148808769) (0.564,0.03148808769) (0.568,0.03148808769) (0.572,0.03148808769)
          (0.576,0.03146520479) (0.580,0.03144674043) (0.584,0.03143556749) (0.588,0.03142247339)
          (0.592,0.03140720913) (0.596,0.03139073738) (0.600,0.03137301593) (0.604,0.03135394476)
          (0.608,0.03133355151) (0.612,0.03130609498) (0.616,0.03123708148) (0.620,0.03111263618)
          (0.624,0.03094183406) (0.628,0.03073843042) (0.632,0.03051305041) (0.636,0.03027642075)
          (0.640,0.03003935608) (0.644,0.02981261956) (0.648,0.02960655366) (0.652,0.02943177707)
          (0.656,0.02929678302) (0.660,0.02921011636) (0.664,0.02918031059) (0.668,0.02920621996)
          (0.672,0.02928484526) (0.676,0.02941855681) (0.680,0.02961095698) (0.684,0.02986937506)
          (0.688,0.03019408409) (0.692,0.03059472992) (0.696,0.0310736897) (0.700,0.03164276529)
          (0.704,0.03230751825) (0.708,0.03408450576) (0.712,0.03963254559) (0.716,0.05004070811)
          (0.720,0.06487323531) (0.724,0.08229456988) (0.728,0.1006407363) (0.732,0.1202819731)
          (0.736,0.1392058529) (0.740,0.1573686647) (0.744,0.1738002993) (0.748,0.1878839247)
          (0.752,0.2001644591) (0.756,0.2122919655) (0.760,0.2237623673) (0.764,0.2341703305)
          (0.768,0.2430064647) (0.772,0.2499223199) (0.776,0.254532096) (0.780,0.2576396732)
          (0.784,0.2596326075) (0.788,0.2611495042) (0.792,0.2626881849) (0.796,0.2648876976)
          (0.800,0.268125933)
        };
      \end{axis}
    \end{tikzpicture}
    }
    \phantomsubcaption
    \label{f:mv_dynamics_metrics_tension}
  \end{subfigure}\hfill
  \begin{subfigure}[t]{0.315\linewidth}
    \centering
    \makebox[\linewidth][c]{
    \begin{tikzpicture}[baseline=(current axis.south),
                        trim left=(current axis.west),
                        trim right=(current axis.east)]
      \begin{axis}[
          width=\linewidth,
          height=0.898\linewidth,
          axis lines=box,
          axis line style={black!70},
          tick style={black!70},
          tick label style={font=\small},
          label style={font=\small},
          every axis plot/.append style={line width=0.9pt, mark=none},
          xmin=0, xmax=0.8, ymin=0,
          xtick={0,0.2,0.4,0.6,0.8},
          xticklabel style={/pgf/number format/fixed,
                          /pgf/number format/precision=1},
          yticklabel style={/pgf/number format/fixed},
          scaled ticks=false,
          grid=major,
          grid style={black!10},
          xlabel={Time (s)},
          ymax=3,
          ytick={0,0.5,1,1.5,2,2.5,3},
          yticklabel={\phantom{$0$}\kern-0.33mm\pgfmathprintnumber{\tick}},
          yticklabel style={/pgf/number format/precision=1},
          ylabel={Coaptation area ($\mathrm{cm}^{2}$)},
          legend columns=3,
          legend style={at={(1,1.02)}, anchor=south east, draw=none,
                        yshift=2mm, fill=none, font=\small,
                        cells={anchor=west}, inner xsep=0pt, inner ysep=1.5pt,
                        column sep=2pt, column 6/.style={nodes={inner xsep=0pt}}},
          legend image code/.code={\draw[#1] (0cm,0cm) -- (0.43cm,0cm);},
      ]
        \addplot[MVPrestrainGold, dash pattern=on 3.2pt off 1.5pt] coordinates {
          (0.000,2.384872382) (0.004,2.40513050849) (0.008,2.43022775371) (0.012,2.45377589635)
          (0.016,2.47838474476) (0.020,2.49998692561) (0.024,2.51991711841) (0.028,2.53755421666)
          (0.032,2.55512359241) (0.036,2.5687575572) (0.040,2.58194101921) (0.044,2.59211140058)
          (0.048,2.59907048791) (0.052,2.60267960246) (0.056,2.60400182329) (0.060,2.60400182329)
          (0.064,2.60284497492) (0.068,2.60108190663) (0.072,2.59972079722) (0.076,2.59472837318)
          (0.080,2.59084127541) (0.084,2.5858970294) (0.088,2.58038655583) (0.092,2.57430865104)
          (0.096,2.56635121112) (0.100,2.55838811796) (0.104,2.55049681337) (0.108,2.54204508229)
          (0.112,2.53233252454) (0.116,2.52418665878) (0.120,2.5149324584) (0.124,2.50458969478)
          (0.128,2.49420630753) (0.132,2.48362491809) (0.136,2.47326722389) (0.140,2.46219693382)
          (0.144,2.45103009421) (0.148,2.43913689515) (0.152,2.42577100635) (0.156,2.41163175783)
          (0.160,2.39633623893) (0.164,2.37916975424) (0.168,2.36111080459) (0.172,2.34008211276)
          (0.176,2.31789053391) (0.180,2.29413195477) (0.184,2.26784705104) (0.188,2.23909500979)
          (0.192,2.20700856077) (0.196,2.17179486046) (0.200,2.13315447188) (0.204,2.0901389869)
          (0.208,2.03969930839) (0.212,1.96586032477) (0.216,1.85683550976) (0.220,1.72855181409)
          (0.224,1.59090216071) (0.228,1.43232844872) (0.232,1.27892124521) (0.236,1.11516119224)
          (0.240,0.952940090461) (0.244,0.788120883543) (0.248,0.628218400655) (0.252,0.497195716063)
          (0.256,0.358730531132) (0.260,0.189339951196) (0.264,0) (0.268,0)
          (0.272,0) (0.276,0) (0.280,0) (0.284,0)
          (0.288,0) (0.292,0) (0.296,0) (0.300,0)
          (0.304,0) (0.308,0) (0.312,0) (0.316,0)
          (0.320,0) (0.324,0) (0.328,0) (0.332,0)
          (0.336,0) (0.340,0) (0.344,0) (0.348,0)
          (0.352,0) (0.356,0) (0.360,0) (0.364,0)
          (0.368,0) (0.372,0) (0.376,0) (0.380,0)
          (0.384,0) (0.388,0) (0.392,0) (0.396,0)
          (0.400,0) (0.404,0) (0.408,0) (0.412,0)
          (0.416,0) (0.420,0) (0.424,0) (0.428,0)
          (0.432,0) (0.436,0) (0.440,0) (0.444,0)
          (0.448,0) (0.452,0) (0.456,0) (0.460,0)
          (0.464,0) (0.468,0) (0.472,0) (0.476,0)
          (0.480,0) (0.484,0) (0.488,0) (0.492,0)
          (0.496,0) (0.500,0) (0.504,0) (0.508,0)
          (0.512,0) (0.516,0) (0.520,0) (0.524,0)
          (0.528,0) (0.532,0) (0.536,0) (0.540,0)
          (0.544,0) (0.548,0) (0.552,0) (0.556,0)
          (0.560,0) (0.564,0) (0.568,0) (0.572,0)
          (0.576,0) (0.580,0) (0.584,0) (0.588,0)
          (0.592,0) (0.596,0) (0.600,0) (0.604,0)
          (0.608,0) (0.612,0) (0.616,0) (0.620,0)
          (0.624,0) (0.628,0) (0.632,0) (0.636,0)
          (0.640,0) (0.644,0) (0.648,0) (0.652,0)
          (0.656,0) (0.660,0) (0.664,0) (0.668,0)
          (0.672,0) (0.676,0) (0.680,0) (0.684,0)
          (0.688,0) (0.692,0) (0.696,0) (0.700,0)
          (0.704,0) (0.708,0) (0.712,0) (0.716,0)
          (0.720,0) (0.724,0) (0.728,0.38759030556) (0.732,0.634039586964)
          (0.736,0.873591988135) (0.740,1.09563497727) (0.744,1.31288774175) (0.748,1.50027347061)
          (0.752,1.6730497334) (0.756,1.83021559094) (0.760,1.98109895769) (0.764,2.09405078445)
          (0.768,2.17833801312) (0.772,2.23798085001) (0.776,2.27658036604) (0.780,2.30013305654)
          (0.784,2.31610374286) (0.788,2.32834372655) (0.792,2.34029472546) (0.796,2.35742847921)
          (0.800,2.38105412592)
        };
        \addplot[MVPrestrainBlack, solid] coordinates {
          (0.000,2.27203387) (0.004,2.29308750302) (0.008,2.3194263665) (0.012,2.34606488648)
          (0.016,2.37002524657) (0.020,2.39283279063) (0.024,2.41430324115) (0.028,2.43518232415)
          (0.032,2.45205466392) (0.036,2.46854723635) (0.040,2.48133472823) (0.044,2.49280061408)
          (0.048,2.50024072494) (0.052,2.50509764256) (0.056,2.50509764256) (0.060,2.50509764256)
          (0.064,2.50509764256) (0.068,2.50377956464) (0.072,2.49978393996) (0.076,2.49533280851)
          (0.080,2.49061529719) (0.084,2.48464836123) (0.088,2.47851578143) (0.092,2.47131339781)
          (0.096,2.46420863839) (0.100,2.45587899841) (0.104,2.44681076272) (0.108,2.43757689302)
          (0.112,2.42809442801) (0.116,2.4181530723) (0.120,2.40768462915) (0.124,2.39708046253)
          (0.128,2.38617921291) (0.132,2.37490157495) (0.136,2.36350534578) (0.140,2.35183788984)
          (0.144,2.34022410324) (0.148,2.32804871782) (0.152,2.31474469626) (0.156,2.29981273799)
          (0.160,2.2842495098) (0.164,2.26663079038) (0.168,2.24693153118) (0.172,2.22519471423)
          (0.176,2.20076272933) (0.180,2.17510706938) (0.184,2.14478968902) (0.188,2.11380175846)
          (0.192,2.07897665521) (0.196,2.04111258874) (0.200,1.99927956043) (0.204,1.95248687086)
          (0.208,1.89409578966) (0.212,1.80169499931) (0.216,1.67919833131) (0.220,1.53474136067)
          (0.224,1.3759738514) (0.228,1.23424804959) (0.232,1.07610386991) (0.236,0.917615987866)
          (0.240,0.756367345957) (0.244,0.596709709369) (0.248,0.469762078228) (0.252,0.350787523246)
          (0.256,0.228984827307) (0.260,0) (0.264,0) (0.268,0)
          (0.272,0) (0.276,0) (0.280,0) (0.284,0)
          (0.288,0) (0.292,0) (0.296,0) (0.300,0)
          (0.304,0) (0.308,0) (0.312,0) (0.316,0)
          (0.320,0) (0.324,0) (0.328,0) (0.332,0)
          (0.336,0) (0.340,0) (0.344,0) (0.348,0)
          (0.352,0) (0.356,0) (0.360,0) (0.364,0)
          (0.368,0) (0.372,0) (0.376,0) (0.380,0)
          (0.384,0) (0.388,0) (0.392,0) (0.396,0)
          (0.400,0) (0.404,0) (0.408,0) (0.412,0)
          (0.416,0) (0.420,0) (0.424,0) (0.428,0)
          (0.432,0) (0.436,0) (0.440,0) (0.444,0)
          (0.448,0) (0.452,0) (0.456,0) (0.460,0)
          (0.464,0) (0.468,0) (0.472,0) (0.476,0)
          (0.480,0) (0.484,0) (0.488,0) (0.492,0)
          (0.496,0) (0.500,0) (0.504,0) (0.508,0)
          (0.512,0) (0.516,0) (0.520,0) (0.524,0)
          (0.528,0) (0.532,0) (0.536,0) (0.540,0)
          (0.544,0) (0.548,0) (0.552,0) (0.556,0)
          (0.560,0) (0.564,0) (0.568,0) (0.572,0)
          (0.576,0) (0.580,0) (0.584,0) (0.588,0)
          (0.592,0) (0.596,0) (0.600,0) (0.604,0)
          (0.608,0) (0.612,0) (0.616,0) (0.620,0)
          (0.624,0) (0.628,0) (0.632,0) (0.636,0)
          (0.640,0) (0.644,0) (0.648,0) (0.652,0)
          (0.656,0) (0.660,0) (0.664,0) (0.668,0)
          (0.672,0) (0.676,0) (0.680,0) (0.684,0)
          (0.688,0) (0.692,0) (0.696,0) (0.700,0)
          (0.704,0) (0.708,0) (0.712,0) (0.716,0)
          (0.720,0) (0.724,0) (0.728,0.197625806427) (0.732,0.473728667581)
          (0.736,0.666696535916) (0.740,0.902493634761) (0.744,1.10305190306) (0.748,1.29426246572)
          (0.752,1.45939646547) (0.756,1.64875161105) (0.760,1.82657139448) (0.764,1.96160845188)
          (0.768,2.04817756778) (0.772,2.11237200598) (0.776,2.15567144057) (0.780,2.18088387453)
          (0.784,2.19843929816) (0.788,2.21186623603) (0.792,2.22585631028) (0.796,2.24286940552)
          (0.800,2.26823003461)
        };
        \addplot[MVPrestrainOrange, dash pattern=on 0.85pt off 1.45pt] coordinates {
          (0.000,1.833754836) (0.004,1.86378828661) (0.008,1.90546789234) (0.012,1.93753009116)
          (0.016,1.96637792566) (0.020,1.99329526534) (0.024,2.01866694822) (0.028,2.03982684656)
          (0.032,2.05979850474) (0.036,2.07703694863) (0.040,2.08997914747) (0.044,2.10168732776)
          (0.048,2.11056882819) (0.052,2.11574444394) (0.056,2.11574444394) (0.060,2.11574444394)
          (0.064,2.11574444394) (0.068,2.11337014371) (0.072,2.10995599811) (0.076,2.10546282388)
          (0.080,2.10083194317) (0.084,2.09556099453) (0.088,2.08959894506) (0.092,2.08136910122)
          (0.096,2.07317692384) (0.100,2.06414874057) (0.104,2.05437281914) (0.108,2.04387856334)
          (0.112,2.03412289909) (0.116,2.023050426) (0.120,2.01114934488) (0.124,1.99896306795)
          (0.128,1.98633876004) (0.132,1.97246141753) (0.136,1.9589681559) (0.140,1.9445068004)
          (0.144,1.92977863353) (0.148,1.9143073752) (0.152,1.89655614737) (0.156,1.87610989901)
          (0.160,1.85239060828) (0.164,1.82499805714) (0.168,1.79330196162) (0.172,1.75475732153)
          (0.176,1.71485682935) (0.180,1.67133237494) (0.184,1.62097502752) (0.188,1.56432495541)
          (0.192,1.50792320284) (0.196,1.4503143567) (0.200,1.39384219841) (0.204,1.33663576911)
          (0.208,1.27510445063) (0.212,1.19849226165) (0.216,1.10938246797) (0.220,1.00961714161)
          (0.224,0.884834850505) (0.228,0.758423065737) (0.232,0.626715733653) (0.236,0.507188895988)
          (0.240,0.412161158416) (0.244,0.322889580677) (0.248,0.219057258782) (0.252,0)
          (0.256,0) (0.260,0) (0.264,0) (0.268,0)
          (0.272,0) (0.276,0) (0.280,0) (0.284,0)
          (0.288,0) (0.292,0) (0.296,0) (0.300,0)
          (0.304,0) (0.308,0) (0.312,0) (0.316,0)
          (0.320,0) (0.324,0) (0.328,0) (0.332,0)
          (0.336,0) (0.340,0) (0.344,0) (0.348,0)
          (0.352,0) (0.356,0) (0.360,0) (0.364,0)
          (0.368,0) (0.372,0) (0.376,0) (0.380,0)
          (0.384,0) (0.388,0) (0.392,0) (0.396,0)
          (0.400,0) (0.404,0) (0.408,0) (0.412,0)
          (0.416,0) (0.420,0) (0.424,0) (0.428,0)
          (0.432,0) (0.436,0) (0.440,0) (0.444,0)
          (0.448,0) (0.452,0) (0.456,0) (0.460,0)
          (0.464,0) (0.468,0) (0.472,0) (0.476,0)
          (0.480,0) (0.484,0) (0.488,0) (0.492,0)
          (0.496,0) (0.500,0) (0.504,0) (0.508,0)
          (0.512,0) (0.516,0) (0.520,0) (0.524,0)
          (0.528,0) (0.532,0) (0.536,0) (0.540,0)
          (0.544,0) (0.548,0) (0.552,0) (0.556,0)
          (0.560,0) (0.564,0) (0.568,0) (0.572,0)
          (0.576,0) (0.580,0) (0.584,0) (0.588,0)
          (0.592,0) (0.596,0) (0.600,0) (0.604,0)
          (0.608,0) (0.612,0) (0.616,0) (0.620,0)
          (0.624,0) (0.628,0) (0.632,0) (0.636,0)
          (0.640,0) (0.644,0) (0.648,0) (0.652,0)
          (0.656,0) (0.660,0) (0.664,0) (0.668,0)
          (0.672,0) (0.676,0) (0.680,0) (0.684,0)
          (0.688,0) (0.692,0) (0.696,0) (0.700,0)
          (0.704,0) (0.708,0) (0.712,0) (0.716,0)
          (0.720,0) (0.724,0) (0.728,0) (0.732,0.165070043881)
          (0.736,0.372579546656) (0.740,0.498637771631) (0.744,0.65165340745) (0.748,0.808980150067)
          (0.752,0.951264739564) (0.756,1.09061667225) (0.760,1.21593448353) (0.764,1.33891768233)
          (0.768,1.45321925977) (0.772,1.55521220312) (0.776,1.6327846828) (0.780,1.68121112518)
          (0.784,1.7117503558) (0.788,1.73043105088) (0.792,1.75188297817) (0.796,1.78192967279)
          (0.800,1.82280796197)
        };
      \legend{$\lambda_{\mathrm{pre}}=0.9$, $\lambda_{\mathrm{pre}}=1$, $\lambda_{\mathrm{pre}}=1.1$}
      \end{axis}
    \end{tikzpicture}
    }
    \phantomsubcaption
    \label{f:mv_dynamics_metrics_coaptation}
  \end{subfigure}
  }
  \hss
  }\par
  \caption{Time histories of projected valve opening area, mean chordal tension, and leaflet coaptation area during the entire cardiac cycle for chordal prestrain values $\lambda_{\mathrm{pre}}=0.9$, $1$, and $1.1$. The mass-proportional damping coefficient is $2 \times 10^3\,\mathrm{s}^{-1}$ for both the leaflets and the CTs.}
  \label{f:mv_dynamics_metrics}
\end{figure} 

\begin{figure}[!t]\centering
    \includegraphics[width=\textwidth]{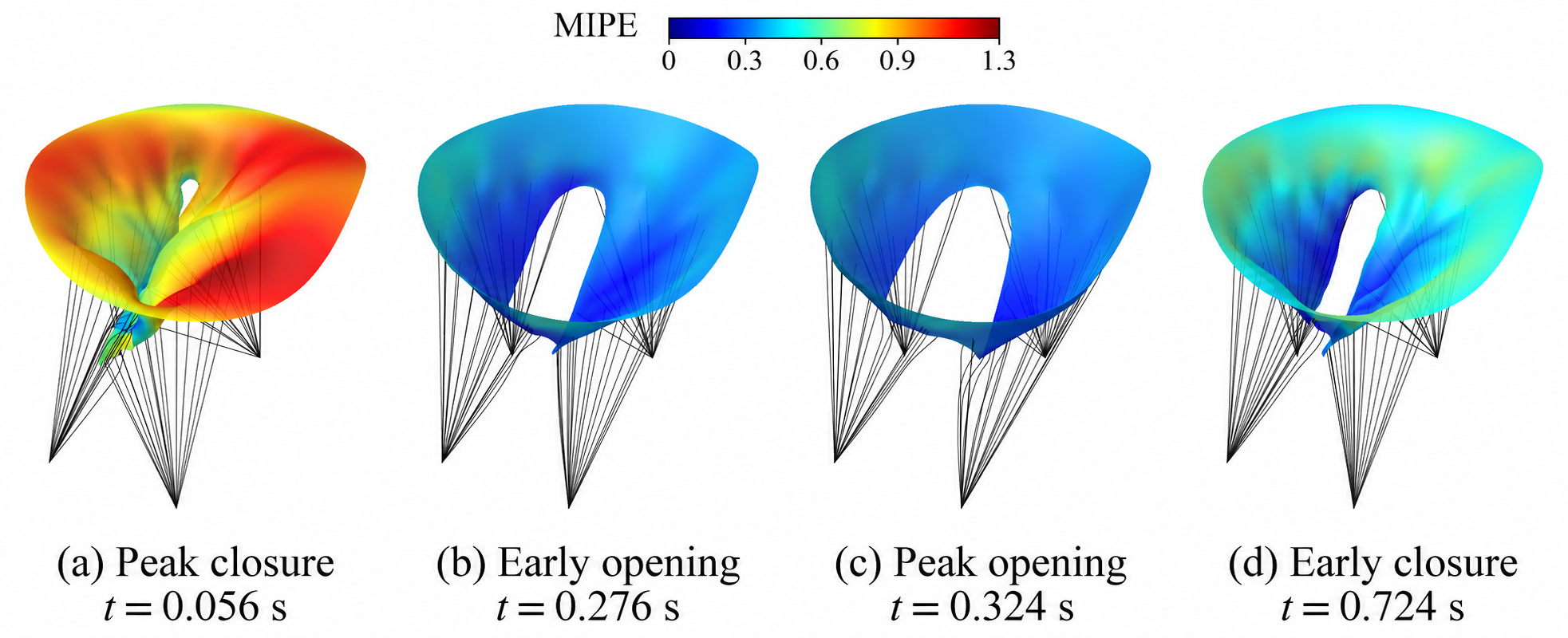}
  \caption{MV dynamic behavior obtained with the Ogden cable model with a chordal prestrain of $\lambda_{\mathrm{pre}}=1.1$. The colormap shows the maximum in-plane principal Green--Lagrange strain (MIPE) on the leaflet surface.}
  \label{f:mv_dynamics_MIPE}
\end{figure}

\subsection{Full cardiac cycle}

To further investigate the dynamic responses of the MV with prestrained CTs during the entire cardiac cycle, we perform fully dynamic simulations from the closed equilibrium configurations achieved by the valve closure simulations.
We apply the physiological pressure waveform shown in Figure~\ref{f:mv_pressure_waveform} to the MV leaflets to represent the pressure difference across the valve in the left heart.
The mass-proportional damping coefficient is set to $2 \times 10^3\,\mathrm{s}^{-1}$ for both the leaflets and the CTs to approximate the viscous resistance of the fluid surrounding the MV~\cite{Hsu15fb,Kamensky15ch,Kim2008}.
Figure~\ref{f:mv_dynamics} shows the leaflet configurations and corresponding vertical slices at four representative phases of the cardiac cycle for $\lambda_{\mathrm{pre}}=0.9$, $1$, and $1.1$. 
All three cases follow the same sequence of closure, opening, and reclosure, and the vertical slices show differences in leaflet shape during the dynamics. 
Figure~\ref{f:mv_dynamics_metrics} further illustrates the effect of chordal prestrain on valve dynamics by comparing the time histories of projected valve opening area, mean chordal tension, and leaflet coaptation area over one cardiac cycle.
As $\lambda_{\mathrm{pre}}$ increases, the peak projected opening area and peak mean chordal tension increase, while the coaptation area at peak closure decreases.
For $\lambda_{\mathrm{pre}}=1.1$, Figure~\ref{f:mv_dynamics_MIPE} shows the predicted maximum in-plane principal Green--Lagrange strain (MIPE) at each cardiac phase.
We compute MIPE as the largest in-plane eigenvalue of $\frac{1}{2}(\mathbf{F}_{\mathrm{eff}}^{\top}\mathbf{F}_{\mathrm{eff}}-\mathbf{I})$ measured relative to the leaflets' stress-free configuration.
The effective deformation gradient is  $\mathbf{F}_{\mathrm{eff}}=\mathbf{F}\mathbf{F}_{\mathrm{pre}}$, where $\mathbf{F}_{\mathrm{pre}}$ is the prescribed prestrain tensor from the stress-free to the analysis reference configuration and $\mathbf{F}$ is the deformation gradient tensor from the reference to the current configuration~\cite{kim2026immersogeometric}.
At peak closure, the highest MIPE is localized on the annular side of the leaflets.
The sensitivity of both valve opening and closure to chordal prestrain highlights the importance of estimating this parameter in simulations of MV dynamics.

\section{Conclusions}\label{s:conclusions}
This paper develops a hyperelastic IGA cable formulation for prestretched slender structures undergoing large deformation.
The formulation expresses the SVK model and the uniaxial reductions of the incompressible neo-Hookean and Ogden models in a common energy, stress, and material-tangent framework.
The tension-only form represents cables with negligible compressive resistance, and a multiplicative prestrain method distinguishes the analysis reference configuration from the stress-free configuration.  
The resulting formulation accounts for hyperelastic material behavior and initial cable tension without modifying the constructed centerline.

We assess the proposed formulation using uniaxial-extension, large-deformation V-cable, elastic-catenary, uniaxial-prestrain, and transverse-vibration benchmarks.
Our IGA simulations agree with the corresponding analytical and exact equilibrium solutions for each material model.  
The static and dynamic benchmarks further show that, for the axial response considered here, prescribed prestrain reproduces the response of an initially shorter stress-free cable stretched to the same current configuration. 
The elastic-catenary and transverse-vibration benchmarks exhibit the expected spatial convergence rate of $O(h^{p+1})$ in the $L^2$ norm for NURBS of degree $p$, and the transverse-vibration benchmark also shows second-order temporal convergence with the generalized-$\alpha$ method.
We then apply the tension-only Ogden cable model to the CTs of a population-averaged MV model.  
In the closure simulations, increasing $\lambda_{\mathrm{pre}}$ reduces leaflet displacement and redistributes chordal loading while maintaining a comparable effective cable strain.  
Over the full cardiac cycle, it also increases the peak projected opening area and the peak mean chordal tension and decreases the coaptation area at peak closure.
This application demonstrates the ability of the formulation to represent the influence of initial chordal tension on valve-scale mechanics.

The present formulation neglects bending and torsion as a modeling choice for the tension-dominated CTs, and several steps remain before it can support predictive patient-specific valve simulations.
The chordal material parameters and prestrain used in the valve application are representative rather than patient-specific, and the valve simulations are driven by a prescribed transvalvular pressure rather than coupled blood flow.
In addition, determining optimal chordal prestrain values that best reproduce physiological valve motion would require comparing the simulated leaflet deformation with in-vivo measurements across the cardiac cycle.
Further work should calibrate these properties from experimental or patient-specific data, validate the predicted leaflet deformation and coaptation against in-vivo measurements~\cite{liu2023computational}, and extend the application to fully coupled fluid--structure interaction~\cite{kim2026immersogeometric}. 
With these extensions, the proposed formulation provides a basis for investigating how nonlinear chordal mechanics and prestrain influence valve dynamics under coupled blood flow.

\section*{Acknowledgments}
This work was supported in part by the National Heart, Lung, and Blood Institute of the National Institutes of Health under award number R01HL184128 and by the National Science Foundation under award number DMS-2436623. 
K.H.~Kim acknowledges research support through the American Heart Association Postdoctoral Fellowship 25POST1366103.
This support is gratefully acknowledged. 
We also thank the Texas Advanced Computing Center (TACC) at The University of Texas at Austin for providing computational resources that have contributed to the research results reported within this paper.

\footnotesize
\bibliographystyle{unsrtnat}

\bibliography{ref}
\end{document}